\documentclass{article}
\usepackage{microtype}
\usepackage{graphicx}
\usepackage{booktabs,array}
\usepackage{hyperref}

\usepackage[preprint]{icml2027}
\makeatletter\renewcommand{\Notice@String}{\textit{Preprint. December 2026.}}\makeatother
\usepackage{amsmath,amssymb,mathtools,amsthm}
\usepackage{tikz}
\newcommand{\R}{\mathbb{R}}
\newcommand{\E}{\mathbb{E}}
\renewcommand{\P}{\mathbb{P}}
\newcommand{\sgn}{\operatorname{sgn}}
\newcommand{\Bin}{\operatorname{Bin}}
\newcommand{\Hyp}{\operatorname{Hypergeometric}}
\newcommand{\G}{\mathcal{G}_{\beta,L}}
\newcommand{\risk}{\mathcal{R}}
\newcommand{\Rdec}{\mathcal{R}^{\mathrm{dec}}}
\newcommand{\Rabs}{\mathcal{R}^{\mathrm{abs}}}
\newcommand{\ind}{\mathbf{1}}
\newcommand{\Ploc}{P_{\mathrm{loc}}}
\newcommand{\PJ}[1]{P^{\mathrm{J}}_{#1}}
\newcommand{\Var}{\operatorname{Var}}
\newtheorem{theorem}{Theorem}[section]
\newtheorem{lemma}[theorem]{Lemma}
\newtheorem{proposition}[theorem]{Proposition}
\newtheorem{corollary}[theorem]{Corollary}
\theoremstyle{definition}

\theoremstyle{remark}
\newtheorem{remark}[theorem]{Remark}
\newcommand{\Cheb}{\mathsf{T}}  
\newcommand{\Us}{\mathsf{U}}    
\newcommand{\Win}{\mathcal{W}} 
\newcommand{\Acc}{\operatorname{Acc}}


\icmltitlerunning{Minimax Rates for Threshold Metrics from Few Answers}
\hypersetup{pdfsubject={Preprint}}
\begin{document}
\twocolumn[
  \icmltitle{Estimating Majority-Vote Accuracy and Other Threshold Metrics\\ from Few Answers: Minimax Rates}
  \begin{icmlauthorlist}
  \icmlauthor{Wencong Lin}{cityu}
  \icmlauthor{Ruiqi He}{cityu}
  \icmlauthor{Pengchen Liang}{neusoft}
  \icmlauthor{Jianguo Chen}{sysu}
\end{icmlauthorlist}
\icmlaffiliation{cityu}{City University of Macau, Taipa, Macau, China}
\icmlaffiliation{neusoft}{Institute of Research and Clinical Innovations, Neusoft Medical Systems Co., Ltd., Shanghai, China}
\icmlaffiliation{sysu}{School of Software Engineering, Sun Yat-sen University}
\icmlcorrespondingauthor{Wencong Lin}{D24092110673@cityu.edu.mo}
  \icmlkeywords{threshold metrics, model evaluation, test-time scaling, majority voting, binomial mixtures, minimax estimation, polynomial approximation}
  \vskip 0.3in
]
\printAffiliationsAndNotice{}
\begin{abstract}
Many metrics report the share of questions on which a model's success probability $p$ exceeds a threshold; for two possible answers, the limiting accuracy of majority voting is the case $p>1/2$. We determine how accurately such metrics can be estimated from $Q$ questions with $n$ answers each. In the worst case, deciding question by question resolves $p$ to order $n^{-1/2}$. Pooling questions improves this worst-case resolution to order $(n\log(eQ))^{-1/2}$, but never beyond order $1/n$. If, for every $t$, at most a fraction of order $t^\beta$ of questions lies within $t$ of the threshold, the minimax error has order $\max\{Q^{-1/2},\varepsilon^\beta\}$, where $\varepsilon$ is the pooled resolution. This holds for all $n$, $Q$ and $\beta>0$ and closes the gaps left by \citet{anchor} for majority voting. Under such conditions at its breakpoints, the same resolution, with another power, governs the mean of a fixed piecewise polynomial in $p$. One estimator attains the rate without knowing $\beta$. For majority voting, we give confidence intervals valid for every distribution of $p$. On public question pools with four answers per question, an estimator designed for the worst case beats counting majorities in $12$ of $17$ groups of pools, both for a smoothed distribution of $p$ and with recorded majorities as the truth.
\end{abstract}

\section{Introduction}\label{sec:intro}

Sampling a language model several times and returning the most frequent answer is a standard way to improve accuracy at test time \citep{wang2023selfconsistency,brown2024monkeys}. With two possible answers and many samples, this majority vote is correct if the model's success probability $p$ on the question exceeds $1/2$, and wrong if $p<1/2$. The limiting accuracy over the questions is $\Acc_\infty=\P(p>1/2)$, the target of the best-of-$\infty$ approach of \citet{komiyama2026boinf}. Other reports use other thresholds. \citet{meincke2025a,meincke2025b} count the questions that a model answers correctly in at least $90\%$ of the attempts. \citet{albalak2025} sort the problems of Big-Math into five tiers by success rate, and \citet{luo2026autodatabench} report the share of tasks with a pass rate in $[0.125,0.75]$. We call the share of questions with $p$ above a threshold, or between two thresholds, a \emph{threshold metric}. Such a metric has to be estimated from $Q$ questions with $n$ sampled answers each. How accurate can the estimate be?

There are two sources of error. The questions are a sample, which adds an error of order $Q^{-1/2}$. For each question, the $n$ answers determine $p$ only up to an error of order $n^{-1/2}$ in the worst case, so questions near the threshold may be counted on the wrong side. Counting question by question keeps this second error however large $Q$ is. Pooling the counts of all questions reduces it. We show that the best possible resolution in $p$ is, up to constants and in the worst case,
\begin{equation}\label{eq:h}
 h_{Q,n}:=(n\min\{\log(eQ),n\})^{-1/2}.
\end{equation}
Suppose that, for every $t$, at most a fraction of order $t^\beta$ of the questions has $p$ within $t$ of the threshold. This is the margin condition of classification \citep{audibert2007}. Then the smallest worst-case error for majority voting is of order
\begin{equation}\label{eq:intro}
 \max\bigl\{Q^{-1/2},\ h_{Q,n}^{\,\beta}\bigr\}\qquad\text{for all }n,Q\ge1\text{ and }\beta>0.
\end{equation}
The second term is the largest share of questions within $h_{Q,n}$ of the threshold. In the worst case, more answers per question sharpen the resolution, whereas more questions sharpen it only logarithmically and never beyond order $1/n$. Table~\ref{tab:advice} shows which of the two numbers limits the error for a given $\beta$.

\begin{figure}[t]\centering
\includegraphics[width=\columnwidth]{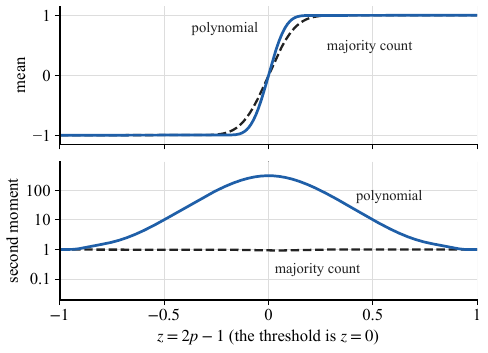}
\caption{Why pooling sharpens the resolution, for $n=100$. A pooled estimator averages a score of the count of each question. The panels show the mean (top) and the second moment (bottom, logarithmic) of the score of a question with $z=2p-1$. Dashed: the sign of the majority. Solid: the unbiased estimate of a polynomial of degree at most $50$ that approximates the sign. Its mean crosses the threshold more steeply. The price is a large second moment near the threshold, where the margin condition limits the share of questions.}\label{fig:mech}
\end{figure}

Figure~\ref{fig:mech} shows why pooling helps and why it stops helping. Counting majorities averages the signs $\sgn(2S_j-n)$, where $S_j$ is the number of correct answers to question $j$. The mean of this sign changes slowly as $p$ crosses the threshold. A polynomial of $p$ can change faster, and it can be estimated without bias from the counts. The unbiased estimate has to undo the smoothing by the binomial noise, and this inflates its second moment. At degrees small compared with $n$, the inflation is concentrated near the threshold. The margin condition says that few questions lie there. For degree $d$ the inflation grows exponentially in $d^2/n$, so $Q$ questions pay for a degree of order $(n\log Q)^{1/2}$. Such a polynomial can cross the threshold within a distance of order $1/d$, as in \eqref{eq:h}. Additional questions thus sharpen the resolution only logarithmically. This sharpening ends at $d=n$, because no polynomial of a higher degree has an unbiased estimate from $n$ answers.

\paragraph{Contributions.}
\begin{enumerate}
\item \emph{The complete rate for voting accuracy} (Theorem~\ref{m:main}, Corollary~\ref{m:pool}). The rate \eqref{eq:intro} holds for estimating the accuracy and for deciding between two models whose success probabilities add up to one on every question. Counting majorities is rate-optimal for $Q\le n^\beta$. For larger $Q$, pooling reduces the worst-case error by a factor of up to order $(\log(eQ))^{\beta/2}$.
\item \emph{The rate for other metrics} (Theorem~\ref{m:K}). For the mean of a fixed piecewise polynomial function of $p$, the power $\beta$ in \eqref{eq:intro} is replaced by the sum of the margin exponent and the order of the singularity at the breakpoint ($0$ for a jump, $1$ for a kink). If there are several breakpoints, the smallest sum counts. One lower-bound construction covers all breakpoints and all exponents.
\item \emph{Estimators for voting accuracy} (Corollary~\ref{m:adapt}, Proposition~\ref{m:designed}). One estimator attains the rate without knowing $\beta$. A second, linear estimator is designed for given constants of the margin condition. Its worst-case root mean squared error (RMSE) is within a factor $5.3$ of the smallest possible one, for all $n$ and $Q$.
\item \emph{Confidence intervals for voting accuracy} (Theorems~\ref{m:CI} and~\ref{m:exact}). The counts do not reveal whether the margin condition holds. We therefore construct intervals that are valid for every distribution of $p$. The expected length of the first attains the rate \eqref{eq:intro} for every $\beta$. The second is calibrated exactly for given $n$ and $Q$. It is shorter on average than each of five valid intervals from known constructions in all $60$ settings of Section~\ref{sec:exp}.
\end{enumerate}
On public question pools with four answers per question, the designed estimator is more accurate than counting majorities in $14$ of $17$ groups of pools if the questions are drawn from a smoothed version of the distribution of the recorded shares of correct answers. In $12$ of these it is also more accurate if the truth is defined by the majority of the recorded answers to each question.

\paragraph{Relation to \citet{anchor}.} They introduced this model of majority voting with its margin condition and the decision between two models. The lower bounds $Q^{-1/2}$ and $n^{-\beta}$ for all $\beta$ are theirs, and so is the lower bound with the logarithm for $\beta\le1$. They also have matching upper bounds in part of the range of $Q$. For $\beta>1$ their bounds differ by a power of $n$, and between about $n^\beta$ and $n^{\beta+1}$ questions the rate was open for every $\beta$. We close both gaps, and our estimator does not need $\beta$. They conjecture that a formula based on the singular values of the binomial noise gives the rate. We show that this formula is too large, but only in a short range above $Q=n^\beta$ (Section~\ref{sec:conj}). It exceeds the rate there by a factor that is unbounded but at most a power of $\log(en)$.

\paragraph{Known ingredients.} Approximating a nonsmooth function by a polynomial only near its singularity is a technique of \citet{cailow2011}, \citet{wuyang2016} and \citet{jiao2018l1}. The duality behind the designed estimator is due to \citet{donoholiu1991} and \citet{polyanskiywu2019}. In deconvolution, too, the order of a singularity and a smoothness exponent add up in the rate \citep[Theorem~5]{pensky2017}.

\section{Setting}\label{sec:setup}

\paragraph{Model.} Question $j\in\{1,\dots,Q\}$ has an unobserved success probability $p_j=(1+Z_j)/2$, where $Z_j\in[-1,1]$ is drawn independently from a law $G$, the mixing law. Given $Z_j$, the number of correct answers among $n$ sampled answers is $S_j\sim\Bin(n,p_j)$. We observe $S_1,\dots,S_Q$. The target is $\int f\,dG$ for a known function $f$ on $[-1,1]$. For majority voting it is
\[
 \theta(G):=\int\sgn(z)\,dG(z)=\P(Z>0)-\P(Z<0),
\]
which equals $2{\Acc_\infty}-1$ if there are two possible answers and ties have probability zero. With more possible answers, $p_j>1/2$ is sufficient but not necessary for the correct answer to win (Section~\ref{sec:ens}).

\paragraph{Margin condition.} A threshold $\tau$ for $p$ is the point $c=2\tau-1$ for $z$. For $\beta>0$ and $L\ge1$ we require
\begin{equation}\label{eq:margin}
 G([c-t,c+t])\le Lt^\beta\qquad\text{for all }0<t\le1 .
\end{equation}
A large $\beta$ means that few questions are close to the threshold, and an atom at $c$ is excluded. For majority voting $c=0$, and we write $\G$ for the set of laws on $[-1,1]$ with \eqref{eq:margin}. This is the class of \citet[eq.~(40)]{anchor}.

\paragraph{Risks.} The minimax risk for estimating $\theta$ is
\[
 \Rabs_{Q,n}:=\inf_{\hat\theta}\sup_{G\in\G}\E_G|\hat\theta-\theta(G)| .
\]
\citet{anchor} also study the decision between two models whose success probabilities add up to one on every question; $n$ then counts the answers of both. One guesses the sign of $\theta(G)$ and pays $|\theta(G)|$ for a wrong guess:
\[
 \Rdec_{Q,n}:=\inf_{\hat\sigma\in\{-1,1\}}\sup_{G\in\G}\E_G\bigl[|\theta(G)|\,\ind\{\hat\sigma\,\theta(G)<0\}\bigr].
\]
Guessing by the sign of an estimate shows that $\Rdec_{Q,n}\le\Rabs_{Q,n}$. We write $\asymp$ for equality up to constants that depend only on $(\beta,L)$. Logarithms are natural. Appendices~\ref{app:A}--\ref{app:G} and \ref{app:I}--\ref{app:K} contain the proofs, Appendix~\ref{app:H} the details of the experiments and Appendix~\ref{app:related} further related work.

\section{The minimax rate}\label{sec:main}

\subsection{Voting accuracy}\label{sec:voting}

\begin{theorem}\label{m:main}
For every $\beta>0$ and $L\ge1$ there are constants $0<c\le C$, depending only on $(\beta,L)$, such that for all $n\ge1$ and $Q\ge1$
\[
 c\,\risk_{Q,n}\le\Rdec_{Q,n}\le\Rabs_{Q,n}\le C\,\risk_{Q,n},
\]
where $\risk_{Q,n}:=\max\bigl\{Q^{-1/2},\,h_{Q,n}^{\,\beta}\bigr\}$ and $h_{Q,n}$ is given by \eqref{eq:h}.
\end{theorem}

The statement is nonasymptotic. As long as $Q\le(n\log(eQ))^\beta$, the number of questions is the bottleneck and the rate is $Q^{-1/2}$. For larger $Q$ with $\log(eQ)\le n$ it is $(n\log(eQ))^{-\beta/2}$. For $\log(eQ)\ge n$ it is $n^{-\beta}$, and further questions do not help. The reason is that the law of a count depends on $G$ only through its first $n$ moments, and laws with the same $n$ moments may differ in $\theta$ by an amount of this order \citep[Theorem~4.2]{anchor}. The upper bound is Corollary~\ref{m:adapt}. Figure~\ref{fig:regimes} in Appendix~\ref{app:A} shows the origin of each bound.

\begin{table}[t]\centering\small\setlength{\tabcolsep}{4pt}
\caption{What the rate says about $Q$ questions with $n$ answers each. ``Raise'': the number whose increase reduces the minimax risk by more than logarithmic factors. ``Gain'': the largest factor by which pooling reduces the worst-case error of the majority count (Corollary~\ref{m:pool}). Each range starts where the previous one ends. All entries are up to constants.}\label{tab:advice}
\begin{tabular}{@{}lccl@{}}\toprule
Range of $Q$ & Rate & Raise & Gain\\\midrule
up to $n^\beta$ & $Q^{-1/2}$ & $Q$ & $1$\\
up to $(n\log(eQ))^\beta$ & $Q^{-1/2}$ & $Q$ & $(Q/n^\beta)^{1/2}$\\
up to $e^{n-1}$ & $(n\log(eQ))^{-\beta/2}$ & $n$ & $(\log(eQ))^{\beta/2}$\\
above $e^{n-1}$ & $n^{-\beta}$ & $n$ & $n^{\beta/2}$\\\bottomrule
\end{tabular}
\end{table}

\paragraph{The value of pooling.} The plug-in estimator of \citet[Section~5.1]{anchor} counts majorities question by question, with $\sgn(0)=0$. We call it the \emph{majority count}. Its worst-case error is of order $Q^{-1/2}+n^{-\beta/2}$; the upper bound is theirs, and Appendix~\ref{app:A:count} shows that it cannot be improved. Dividing this error by the rate gives the largest possible gain of any other estimator.

\begin{corollary}\label{m:pool}
Let $W_{Q,n}$ be the largest risk of the majority count over $\G$, and let $\ell:=\min\{\log(eQ),n\}$. For every $\beta>0$ and $L\ge1$ and all $n,Q\ge1$,
\[
 \frac{W_{Q,n}}{\Rabs_{Q,n}}\asymp\max\bigl\{1,\ \min\{(Q/n^\beta)^{1/2},\,\ell^{\beta/2}\}\bigr\}.
\]
\end{corollary}

Table~\ref{tab:advice} lists the resulting ranges. In the second one, additional questions reduce the worst-case error only if the counts are pooled.

\paragraph{Allocating a budget.} Suppose that a total of $B=nQ$ answers can be collected. As long as $\log Q$ is small compared with $n$, the rate is $\max\{(n/B)^{1/2},n^{-\beta/2}\}$ up to logarithmic factors. It is smallest for $n$ of order $B^{1/(1+\beta)}$, so few answers per question suffice if $\beta$ is large.

\subsection{Other metrics}\label{sec:general}

The same resolution governs other metrics. What changes is the power, which depends on how singular the metric is at its breakpoints.

\begin{theorem}\label{m:K}
Let $M\ge1$, let $f$ be piecewise polynomial on $[-1,1]$ with breakpoints $c_1,\dots,c_M\in(-1,1)$, and let $a_i$ be the lowest order of a derivative of $f$ that jumps at $c_i$, so $a_i=0$ for a jump and $a_i=1$ for a kink. Let $L\ge1$ and $\beta_i\ge0$ with $a_i+\beta_i>0$, let $f$ be continuous at $c_i$ if $\beta_i=0$, and let $\mathcal G_f$ be the set of laws with $G([c_i-t,c_i+t])\le Lt^{\beta_i}$ for all $0<t\le1$ and all $i$. Put $\alpha:=\min_i(a_i+\beta_i)$. Then for all $n,Q\ge1$ the minimax risk for estimating $\int f\,dG$ over $\mathcal G_f$ is of order
\[
 \max\{Q^{-1/2},\,h_{Q,n}^{\,\alpha}\}.
\]
The upper bound is attained by one estimator that depends only on $f$, $n$, $Q$ and the counts. For $M\ge2$ the lower bound assumes that, for some $L_0<L$, there is a law with $G([c_i-t,c_i+t])\le L_0t^{\beta_i}$ for all $0<t<1$ and all $i$ with $\beta_i>0$.
\end{theorem}

The constants depend on $f$, $(\beta_i)$ and $L$, and those of the lower bound also on $L_0$. There is no condition at $c_i$ if $\beta_i=0$. The sum $a_i+\beta_i$ has a simple reason. If $p$ is known only up to $h$, the metric is uncertain at the questions within $h$ of $c_i$. Their share is of order $h^{\beta_i}$, and a singularity of order $a_i$ causes an error of order $h^{a_i}$ at each of them. The estimator of the upper bound treats the singular terms at the breakpoints one by one. For each term it combines a polynomial near the breakpoint with an unbiased estimate away from it, as in Section~\ref{sec:loc}. For a kink without any condition, the rate agrees with the known rates for estimating $G$ in the Wasserstein distance $W_1$, in the ranges covered there (Remark~\ref{rem:K:slack}). Table~\ref{tab:metrics} lists examples.

\begin{table}[t]\centering\small\setlength{\tabcolsep}{3pt}
\caption{Metrics and the power $\alpha$ in the rate $\max\{Q^{-1/2},h_{Q,n}^\alpha\}$, for a margin exponent $\beta$ at each breakpoint. The first four rows follow from Theorem~\ref{m:K}. The last metric has no breakpoint, so the theorem does not apply; its rate is $Q^{-1/2}$.}\label{tab:metrics}
\begin{tabular}{@{}>{\raggedright\arraybackslash}p{0.47\columnwidth}ll@{}}\toprule
Metric & Function & $\alpha$\\\midrule
Share of questions above $\tau$ & $\ind\{p>\tau\}$ & $\beta$\\
Share of questions in an interval; exponents $\beta_1$, $\beta_2$ at its ends & $\ind\{\tau_1<p<\tau_2\}$ & $\min\{\beta_1,\beta_2\}$\\
Mean distance to $\tau$, mean excess over $\tau$ & $|p-\tau|$, $(p-\tau)_+$ & $1+\beta$\\
Two answers: mean probability that an answer agrees with the model's majority answer & $\max\{p,1-p\}$ & $1+\beta$\\
Mean success probability & $p$ & --\\\bottomrule
\end{tabular}
\end{table}

\subsection{Lower bound and spectral formula}\label{sec:conj}

\paragraph{Idea of the lower bound} (Appendix~\ref{app:K:lower}). Following \citet{anchor}, we compare two laws whose difference is a signed measure that integrates every polynomial of degree at most $d\asymp\min\{(n\log(eQ))^{1/2},n\}$ to zero. The binomial counts then hardly distinguish the two laws. Our signed measure is concentrated near one breakpoint and decays like a power of the distance from it, so the margin conditions hold at all breakpoints. The second new part is a background law under which every count has a probability of at least a power of $1/n$, for every exponent. \citet{anchor} show this for their reference law, but only for $\beta\le1$.

\paragraph{The spectral formula.} Let $\kappa_{d,n}:=\bigl[\prod_{i=0}^{d-1}\frac{n+i+2}{n-i}\bigr]^{1/2}$, the largest factor by which inverting the binomial noise amplifies a polynomial of degree $d$ in $L^2$. \citet[Conjecture~6.4]{anchor} conjecture that
\[
 \Rdec_{Q,n}\asymp\Psi_\beta(Q,n):=\inf_{1\le d\le n}\Bigl\{d^{-\beta}+\frac{\kappa_{d,n}}{\sqrt Q}\Bigr\}.
\]
Up to constants, the formula is an upper bound for all $n$ and $Q$, and it is sharp for $Q\le n^\beta$ and for $Q\ge n^{\beta+\eta}$ with fixed $\eta>0$. In between it can be too large, because it does not use that few questions lie where the amplification is large. If $u:=\log(Q/n^\beta)$ tends to infinity more slowly than $\log n$, the ratio $\Psi_\beta/\Rdec$ is at least of order $\min\{u^{-\beta/2}e^{u/2},(\log n/u)^{\beta/2}\}$ and thus unbounded (Corollary~\ref{cor:conj}). It is never larger than order $(\log(en))^{\beta/2}$ (Proposition~\ref{prop:psi:upper}).

\section{Estimators}\label{sec:upper}

\subsection{A localized estimator}\label{sec:loc}

A polynomial estimator replaces $\sgn$ by a polynomial $P$ and averages unbiased estimates of $P(Z_j)$. Its variance is hard to control because the coefficients of $P$ grow exponentially with the degree. We therefore use the polynomial only in a window $|z|\lesssim\delta\asymp\sqrt{\log Q/n}$. Outside the window, the sign of the empirical mean is correct except with a probability polynomially small in $Q$.

\paragraph{The estimator.} Let $n\ge10$ and $Q\le e^{2n}$, and let $r$ be an integer with $2r-1>\beta$. If $Q<e^{8r}$ let $\hat\theta:=0$. Otherwise let $\delta:=\sqrt{3\log Q/(2n)}$ and $K:=\lceil\frac18\log Q\rceil$.
\begin{enumerate}
\item Split the $n$ answers of question $j$ at random into two halves of sizes $\lfloor n/2\rfloor$ and $\lceil n/2\rceil$. Let $\hat Z_j^1$ be the mean of the first half, with correct answers coded as $+1$ and wrong ones as $-1$.
\item If $|\hat Z_j^1|>2\delta$, let $T_j:=\sgn(\hat Z_j^1)$.
\item If $|\hat Z_j^1|\le2\delta$, let $T_j$ be the unbiased estimate of $\PJ K(Z_j/(4\delta))$ from the second half. Here $\PJ K$ is an odd Jackson polynomial of degree at most $K$ with $|\PJ K(x)-\sgn x|\le C_r(1+K|x|)^{-(2r-1)}$ on $[-1,1]$, where $C_r$ depends only on $r$. The powers $z^k$ in it are estimated by averages of the products of $k$ distinct answers.
\end{enumerate}
The estimator is $\hat\theta:=Q^{-1}\sum_jT_j$. It needs only the counts, and averaging over the split does not increase the risk.

\begin{theorem}\label{m:S}
Let $\beta>0$, $L\ge1$ and $2r-1>\beta$. For $n\ge10$, $e^{8r}\le Q\le e^{2n}$ and every $G\in\G$,
\begin{align*}
 \E|\hat\theta-\theta(G)|\le{}&A_1(n\log Q)^{-\beta/2}+14.5\,Q^{-1/2}\\
 &+A_3\max\{Q^{-1/2},(n\log Q)^{-\beta/2}\}
\end{align*}
with explicit $A_1$ and $A_3$ that depend only on $(\beta,L,r)$.
\end{theorem}

\paragraph{Proof idea} (Appendix~\ref{app:S}). \emph{Bias.} In the window the polynomial errs by at most $C_r(1+|z|/h)^{-(2r-1)}$ with $h=4\delta/K$, which is of order $h_{Q,n}$. By \eqref{eq:margin}, a shell $|z|\asymp2^ih$ has mass at most of order $(2^ih)^\beta$. Since $2r-1>\beta$, the sum over the shells is of order $h^\beta$. The degree $K\asymp\log Q$ thus makes the resolution finer than the window by a factor of order $\log Q$.

\emph{Variance.} In the window the second moment of $T_j$ is at most $CQ^\gamma$ with $\gamma=0.223$; outside it is bounded. By \eqref{eq:margin} the window has mass at most $L(4\delta)^\beta$, so
\[
 \Var(\hat\theta)\le\frac CQ\bigl(1+L(4\delta)^\beta Q^\gamma\bigr).
\]
Because $\gamma<1/2$, the square root is at most a constant times the rate.

\subsection{One estimator for every margin exponent}\label{sec:adapt}

The estimator above depends on $\beta$ only through the requirement $2r-1>\beta$. One polynomial satisfies the error bound for every $r$ at once (Lemma~\ref{lem:allr}), which removes this dependence.

\begin{corollary}\label{m:adapt}
There is an estimator that depends only on $(n,Q)$ and has the following property. For every $\beta>0$ and $L\ge1$ there is a constant $C(\beta,L)$ such that for all $n,Q\ge1$ and all $G\in\G$ its risk is at most $C(\beta,L)\max\{Q^{-1/2},h_{Q,n}^{\,\beta}\}$.
\end{corollary}

The polynomial estimator of \citet{anchor}, which does not split the answers, also attains the rate for $2\le Q\le e^n$ if its degree is suitable and $n$ exceeds a constant (Theorem~\ref{thm:margin}).

\subsection{An estimator designed for the worst case}\label{sec:designed}

The estimators above attain the order of the minimax risk, but their constants are not chosen for given $n$ and $Q$. If $(\beta,L)$ is given, one can directly optimize the \emph{score}, that is, the function $\phi$ in an estimator $Q^{-1}\sum_j\phi(S_j)$.

\begin{proposition}\label{m:designed}
Let $\beta>0$ and $L\ge1$, and let $\phi$ minimize
\[
 \sup_{G\in\G}|\E_G\phi(S)-\theta(G)|+\Bigl(\sup_{G\in\G}\E_G\phi(S)^2/Q\Bigr)^{1/2}
\]
over all odd scores, that is, $\phi(n-s)=-\phi(s)$, where $S$ is the count of one question. Then for all $n,Q\ge1$ the largest RMSE of $Q^{-1}\sum_j\phi(S_j)$ over $\G$ is at most $2(1+\sqrt e)<5.3$ times the smallest one that any estimator can achieve.
\end{proposition}

The proof verifies the conditions of a duality theorem of \citet{polyanskiywu2019} (Appendix~\ref{app:A:designed}). In particular, this \emph{designed estimator} attains the rate of Theorem~\ref{m:main}. It requires an assumed $(\beta,L)$, whereas the estimator of Corollary~\ref{m:adapt} does not. In Section~\ref{sec:exp} we compute its score on a fine grid (Appendix~\ref{app:H:lin}). Proposition~\ref{m:designed}, Theorem~\ref{m:exact} and the numbers in Section~\ref{sec:exp} concern the threshold $1/2$.

\section{Confidence intervals and extensions}\label{sec:further}

\subsection{Confidence intervals without a margin condition}\label{sec:CI}

The counts do not reveal whether \eqref{eq:margin} holds (Appendix~\ref{app:C}). A confidence interval should therefore be valid for every mixing law. The next theorem shows that this costs only a constant factor in the expected length, for all $(\beta,L)$ at once. \citet{cailow2004} study this form of adaptation in Gaussian models.

\begin{theorem}\label{m:CI}
Let $0<\alpha<1/2$. There is an interval $\mathcal C_\alpha$, computable from $n$, $Q$, $\alpha$ and the counts, with the following properties for all $n,Q\ge1$.

(a) $\P_G(\theta(G)\in\mathcal C_\alpha)\ge1-\alpha$ for every law $G$ on $[-1,1]$.

(b) For every $\beta>0$ and $L\ge1$, the largest expected length of $\mathcal C_\alpha$ over $\G$ is at most a constant $C(\beta,L,\alpha)$ times the rate \eqref{eq:intro}. Every interval with coverage at least $1-\alpha$ on this one class has a largest expected length of at least $c(\beta,L,\alpha)>0$ times the rate.
\end{theorem}

\emph{Proof idea} (Appendix~\ref{app:I}). The polynomial $P$ behind Corollary~\ref{m:adapt} satisfies $0\le P(x)\sgn x\le1$ (Lemma~\ref{lem:sandwich}). Hence
\[
 P-(1-P^2)\le\sgn\le P+(1-P^2),
\]
and $1-P^2\le2|P-\sgn|$ away from $0$. So the bracket is as narrow as the error of $P$, up to a constant. Both sides are polynomials, and the localized estimator applies to them. The variance depends on the share of questions in the window, which is estimated from the first half of the answers. No step uses $\beta$ or $L$. The same construction works at every threshold $\tau\in(0,1)$ (Proposition~\ref{prop:K:CI}). Its constants serve to establish the order; for $n\le9$ or $Q<e^8$ the interval is $[-1,1]$.

For concrete sizes we calibrate an interval exactly. Call a question a \emph{near tie} if $|2S_j-n|\le\sqrt n$, and otherwise a clear loss or a clear win. Let $\rho$ be the ratio of the probabilities of a clear loss and of a near tie for $p=\frac12$. If $Z_j\ge0$, a clear loss is at most $\rho$ times as likely as a near tie. So the number of clear losses minus $\rho$ times the number of near ties has a mean of at most $Q\,\P(Z<0)$. An excess of clear losses over this correction is thus evidence for a positive $\P(Z<0)$. We turn it into a lower confidence limit $\ell_-$ for $\P(Z<0)$ by inverting tests at level $\alpha/2$ (Appendix~\ref{app:J:constr}). Exchanging losses and wins gives a limit $\ell_+$ for $\P(Z>0)$, and the interval is $\mathcal C^{\mathrm e}_\alpha=[2\ell_+-1,\,1-2\ell_-]$.

\begin{theorem}\label{m:exact}
Let $n\ge2$, $Q\ge1$ and $0<\alpha<1$. The interval $\mathcal C^{\mathrm e}_\alpha$ has the following properties.

(a) $\P_G(\theta(G)\in\mathcal C^{\mathrm e}_\alpha)\ge1-\alpha$ for every law $G$ on $[-1,1]$.

(b) Always $\rho\le\frac12$. For every law $G$, with $C_\alpha$ depending only on $\alpha$,
\[
 \E_G|\mathcal C^{\mathrm e}_\alpha|\le2(1+2\rho)\,\P_G(|2S_1-n|\le\sqrt n)+C_\alpha Q^{-1/2}.
\]
Over $\G$ this is at most $C(\beta,L,\alpha)(n^{-\beta/2}+Q^{-1/2})$.
\end{theorem}

\emph{Proof idea} (Appendix~\ref{app:J}). Among all laws with a given $\P(Z<0)$, the least favorable one, which makes a large value of the limit most likely, has atoms only at $-1$, $0$ and $1$. One unknown number remains, the mass at $0$, so the tests for all values of $\P(Z<0)$ can be computed and inverted numerically. By (b), the share of near ties bounds the length for large $Q$, and the interval attains the rate for $Q\le n^\beta$.

\subsection{Several models, more than two possible answers}\label{sec:ens}

The rate also holds for weighted plurality votes. Several models answer questions with one correct and at most $H$ listed wrong answers, and $n$ is now the number of answers per question and model. For fixed weights $w$, let $M(w)$ be the smallest difference, over the wrong answers, between the weighted probability of the correct answer and that of the wrong one. The limiting vote is correct if and only if $M(w)>0$. If $\P(|M(w)|\le t)\le Lt^\beta$ for $0<t\le1$, the accuracy of the limiting vote can be estimated with an error of order $\max\{Q^{-1/2},(n\log(eQ))^{-\beta/2}\}$ for $n\ge\max\{10,2H\}$ and $Q\le e^n$ (Theorem~\ref{thm:G1}). The constant depends only on $(H,\beta,L)$, and the order cannot be improved (Corollary~\ref{cor:G:lower}). Theorem~\ref{thm:G2} treats weights chosen from the same data. It assumes that the margin condition holds uniformly over the candidate weights, and Appendix~\ref{app:G} discusses this condition and compares the result with \citet[Theorem~2.2]{anchor}.

\section{Related work}\label{sec:related}

\paragraph{Learning populations of parameters.} Our data are the binomial mixtures of \citet{tian2017} and \citet{vinayak2019}, who estimate the mixing law $G$ in the Wasserstein distance $W_1$. If $n$ lies between a multiple of $\log Q$ and a small power of $Q$, the optimal error is of order $(n\log Q)^{-1/2}$ \citep{vinayak2019,musco2025}. This does not determine the rate for $\theta$. An error $\varepsilon$ in $W_1$ allows an error of order $\varepsilon^{\beta/(1+\beta)}$ in $\theta$: moving a mass of $Lt^\beta$ from $-t$ to $t$ costs $2Lt^{1+\beta}$ in $W_1$ and changes $\theta$ by $2Lt^\beta$. This route yields at best $(n\log Q)^{-\beta/(2(1+\beta))}$. \citet{leevaliant2021} estimate the fraction of coins with bias above a threshold. In their setting a known gap separates the biases from the threshold, and the number of tosses per coin is chosen adaptively. In concurrent work, \citet{bourarach2026} find three sampling regimes for Wasserstein barycenters and quantile covariance kernels. They too use polynomials of a degree limited by the noise, but have no fixed threshold and no margin condition. Appendix~\ref{app:related} compares further results for binomial counts and related functionals.

\paragraph{Evaluation from repeated samples.} \citet{zwc2026} study $\mathrm{pass}@N=1-\E(1-p)^N$ from binomial counts. Consistent estimation is possible if and only if $N$ is of smaller order than $n\min\{n,\log Q\}$, which is $h_{Q,n}^{-2}$ up to constants. \citet{ye2026} gives confidence regions, but no minimax rates, for linear functionals of a fixed benchmark. One of these is the share of questions with $p\ge1/2$. \citet{liu2026twocalls} shows what $n=2$ answers per question identify about the vote accuracy. \citet{ushio2026} estimate the Bayes error, the mean of $\min\{p,1-p\}$, from several labels per instance, and bound the bias of the plug-in estimator. For a fixed list of questions, \citet{sarkar2026} derive, up to logarithmic factors, the minimax cost of confidence bands for accuracy as a function of a finite number of samples.

\paragraph{Confidence intervals.} One way to an interval that is valid for every mixing law starts from a uniform confidence band for the distribution of the counts and optimizes the target over the compatible mixing laws \citep{ignatiadis2022,dewasurendra2026}. \citet{brennan2020} bound the share of effects above a threshold from below in this way. For $\theta$ such an interval has expected length of the order \eqref{eq:intro} for $Q\le n^\beta$ and for $n^{\beta+4}\le Q\le e^n$, and up to a factor $(\log(eQ))^{\beta/2}$ in between (Proposition~\ref{prop:band}). A second way uses one or a few tail counts, as do some of the exact tests for the distribution function of $G$ in \citet{basu2026} and the two-tail intervals of \citet{ye2026}. A third way is to bracket the target between two functions that can be estimated without bias \citep{pakelweidner2026,zwc2026,ye2026}. For Theorem~\ref{m:CI} we localize such a bracket of the sign, which gives the order of the length for all $n$ and $Q$. For Theorem~\ref{m:exact} we calibrate three groups of counts jointly by the method of \citet{buehler1957}; Appendix~\ref{app:J} lists further precedents.

\paragraph{Polynomial approximation in functional estimation.} Estimating nonsmooth functionals through trigonometric or polynomial approximation goes back to \citet{lepski1999} and \citet{cailow2011}. Like \citet{wuyang2016} for the entropy and \citet{jiao2018l1} for the $L_1$ distance, we use the polynomial only in a neighborhood of the singularity, selected on an independent half of the sample. \citet{han2018lmm} instead match moments locally on a partition of the whole domain. For linear functionals in deconvolution, \citet{pensky2017} derives minimax rates in which the singularity of the functional and the smoothness of the density enter through a sum. Our Theorem~\ref{m:K} has this feature too, with the margin exponent in the place of the smoothness.

The reduction of minimax risks for linear functionals to a modulus of continuity goes back to \citet{donoholiu1991} and \citet{donoho1994}; see also \citet{juditsky2009} and \citet{polyanskiywu2019}. \citet[Theorem~4.1]{anchor} use it for $\theta$ and evaluate the modulus in part of the range of $(n,Q)$. The rate of Theorem~\ref{m:main} also holds for the RMSE, because our upper bounds control bias and standard deviation.

\section{Numerical results}\label{sec:exp}

\begin{figure}[t]\centering
\includegraphics[width=\columnwidth]{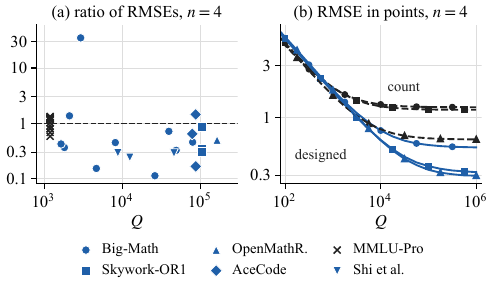}
\caption{Public question pools under the smooth law, with $n=4$ answers per question. (a) RMSE of the designed estimator divided by that of the majority count, for $35$ pools of $Q$ questions. (b) RMSE for $\Acc_\infty$ in percentage points with $Q$ questions drawn from orca\_math (Big-Math), R1-Distill-Qwen-7B (Skywork-OR1) or OpenMathReasoning. Dashed line in (a): equal errors. In (b), dashed: majority count; solid: designed estimator.}\label{fig:pools}
\end{figure}

\paragraph{The worst case.} We compute the score of the designed estimator (Proposition~\ref{m:designed}) by convex optimization (Appendix~\ref{app:H:lin}) and bound its worst-case RMSE from above (Appendix~\ref{app:H:worst}). This estimator has a smaller worst-case error than the majority count in $78$ of the $80$ cases that we computed. For $n=40$, $\beta=L=1$ and $Q=198$ the reduction is at least $15\%$, and no estimator can reach more than $22\%$ (Table~\ref{tab:H5}). For $Q=10^6$ it is at least $46\%$. For $\beta=L=1$ and $n\in\{10,40\}$ the minimax RMSE is between $1.3$ and $1.8$ times the rate \eqref{eq:intro} at each of ten values of $Q$ from $10^2$ to $10^6$.

\paragraph{Large question pools.} By Corollary~\ref{m:pool}, pooling can pay off in the worst case once $Q$ is large compared with $n^\beta$. We examine it on $35$ public pools with $1{,}196$ to $163{,}551$ questions and graded answers of language models \citep{albalak2025,he2025,moshkov2025,zeng2025,zhou2026,shi2025}. The pools of several models on one data set form a group, and every other pool is its own group. This gives $17$ groups, ten of them the sources of one data set. Some groups share questions. We draw the questions from a \emph{smooth law}, a smoothed version of the distribution of the recorded shares of correct answers. For every pool this law satisfies \eqref{eq:margin} with $\beta=L=1$, and the designed estimator uses these values (Appendix~\ref{app:H:pools}). We call an estimator better in a group if its RMSE is more than $2\%$ smaller in more than half of the group's pools.

With $n=4$ the designed estimator is better than the majority count in $14$ of the $17$ groups, among them all $12$ with more than $4{,}000$ questions. The median ratio of the RMSEs is $0.42$ (Figure~\ref{fig:pools}a), and Figure~\ref{fig:pools}b shows how the errors change with $Q$ for three pools. In $12$ of the $14$ it is also better if recorded answers are resampled and the recorded majorities define the truth. We chose $n=4$ after a pilot on seven of the groups. In the other ten the designed estimator is better in $7$, and in $5$ under both definitions of the truth. Two standard ways of pooling, a beta-binomial fit and the $g$-model of \citet{efron2016}, are better than the majority count in $8$ and $10$ groups. The localized estimator and a global polynomial estimator (Appendix~\ref{app:H:est}) are each better than the majority count in one group.

With $n=16$, at the sizes of these pools, the majority count is better in most groups. Suppose that $100{,}000$ answers can be collected, and use the best $n$ for each estimator under the smooth law. The median of the best $n$ over the groups is $4$ for the designed estimator and $13$ for the majority count if questions can be added freely, and $9$ and $21$ if the pool limits their number. Appendix~\ref{app:H:pools} gives the errors and the results for other $n$ and $Q$.

\paragraph{Small benchmarks.} We use samples of five models each for $128$ MATH questions \citep{brown2024monkeys} and for the $198$ questions of GPQA-Diamond \citep{komiyama2026boinf}. The fraction $\hat p_j$ of correct stored answers serves as the success probability of question $j$. We draw counts from $\Bin(n,\hat p_j)$ for $n\in\{10,20,40\}$ and estimate $\hat\theta_\infty=Q^{-1}\sum_j\sgn(2\hat p_j-1)$ (Appendix~\ref{app:H:llm}). The risk of the majority count for $\hat\theta_\infty$ is at most $0.051$ with $n=10$ and $0.036$ with $n=40$. The standard deviation from sampling the questions, about $((1-\hat\theta_\infty^2)/Q)^{1/2}$, exceeds this risk in $29$ of the $30$ cases. So for the majority count, additional questions are worth more on these benchmarks than additional answers. No other estimator improves consistently on it here, and the designed one is almost always worse (Appendix~\ref{app:H}).

\paragraph{Confidence intervals.} We compare the interval of Theorem~\ref{m:exact} at level $95\%$ with five others that are valid for every mixing law and rest on confidence limits for tail probabilities of the counts (Appendix~\ref{app:J:cmp}). The $Q$ questions are now drawn from the empirical distribution of the $\hat p_j$ of a model, with $Q$ as above, or from one of five synthetic laws, with $Q\in\{198,1000\}$. With the same $n$ this gives $60$ settings. The new interval is on average shorter than each of the five in every setting. Its mean length is $0.79$ to $0.96$ times that of the shortest of the five for the ten models (median $0.88$, Table~\ref{tab:ciu}) and $0.77$ to $0.98$ times for the synthetic laws (median $0.86$). It covers $\theta$ in at least $96.9\%$ of the draws in every setting. The majority count $\pm1.96$ standard errors is shorter but has no guarantee for $\theta$. Its coverage falls to $83\%$ for one model and to almost $0$ for one synthetic law.

\section{Discussion}\label{sec:limits}

For a margin exponent $\beta$ that one is willing to assume, Table~\ref{tab:advice} tells whether $Q$ or $n$ limits the worst-case error. On the two small benchmarks of Section~\ref{sec:exp}, additional questions improve the majority count more than additional answers, and the designed estimator is less accurate. On most of the large pools with four answers per question, the designed estimator is more accurate.

Two questions remain open. What are the sharp constants, for the risk and for the interval length? Can the upper bound of Theorem~\ref{m:K} be extended to functions that are smooth but not polynomial between the breakpoints? The lower bound already covers such functions (Remark~\ref{rem:K:local}).

\section*{Impact Statement}
This paper presents work whose goal is to advance the understanding of statistical evaluation in machine learning. There are many potential societal consequences of our work, none of which we feel must be specifically highlighted here.

\section*{AI Disclosure Statement}
During manuscript preparation, the author(s) used Claude (Anthropic; through Claude Code) for language editing, sentence and structure revision, and literature organization. During research, the same tools assisted with inspection and summarization of analysis outputs and discussion of interpretations; they were not used for research design, method selection, code, or the submitted figures. The authors verified all AI-assisted content and retain full responsibility for the final publication.

\bibliography{refs}

\begin{thebibliography}{68}
\providecommand{\natexlab}[1]{#1}
\providecommand{\url}[1]{\texttt{#1}}
\expandafter\ifx\csname urlstyle\endcsname\relax
  \providecommand{\doi}[1]{doi: #1}\else
  \providecommand{\doi}{doi: \begingroup \urlstyle{rm}\Url}\fi

\bibitem[Albalak et~al.(2025)Albalak, Phung, Lile, Rafailov, Gandhi,
  Castricato, Singh, Blagden, Xiang, Mahan, and Haber]{albalak2025}
Albalak, A., Phung, D., Lile, N., Rafailov, R., Gandhi, K., Castricato, L.,
  Singh, A., Blagden, C., Xiang, V., Mahan, D., and Haber, N.
\newblock {Big-Math}: A large-scale, high-quality math dataset for
  reinforcement learning in language models.
\newblock \emph{arXiv preprint arXiv:2502.17387}, 2025.

\bibitem[Audibert \& Tsybakov(2007)Audibert and Tsybakov]{audibert2007}
Audibert, J.-Y. and Tsybakov, A.~B.
\newblock Fast learning rates for plug-in classifiers.
\newblock \emph{The Annals of Statistics}, 35\penalty0 (2):\penalty0 608--633,
  2007.
\newblock \doi{10.1214/009053606000001217}.

\bibitem[Basu et~al.(2026)Basu, Brill, and Yekutieli]{basu2026}
Basu, P., Brill, B., and Yekutieli, D.
\newblock Exact confidence intervals for the mixing distribution from binomial
  mixture distribution samples.
\newblock \emph{Journal of Computational and Graphical Statistics}, 35\penalty0
  (2):\penalty0 880--890, 2026.
\newblock \doi{10.1080/10618600.2025.2573147}.

\bibitem[Berk \& Jones(1979)Berk and Jones]{berkjones1979}
Berk, R.~H. and Jones, D.~H.
\newblock Goodness-of-fit test statistics that dominate the {K}olmogorov
  statistics.
\newblock \emph{Zeitschrift f{\"u}r Wahrscheinlichkeitstheorie und Verwandte
  Gebiete}, 47\penalty0 (1):\penalty0 47--59, 1979.
\newblock \doi{10.1007/BF00533250}.

\bibitem[Borwein \& Erd{\'e}lyi(1995)Borwein and Erd{\'e}lyi]{borwein1995}
Borwein, P. and Erd{\'e}lyi, T.
\newblock \emph{Polynomials and Polynomial Inequalities}, volume 161 of
  \emph{Graduate Texts in Mathematics}.
\newblock Springer, New York, 1995.
\newblock \doi{10.1007/978-1-4612-0793-1}.

\bibitem[Bourarach et~al.(2026)Bourarach, Heck, and Patilea]{bourarach2026}
Bourarach, N., Heck, G., and Patilea, V.
\newblock Minimax rates for {W}asserstein barycenters and quantile covariance
  kernels: Three sampling regimes.
\newblock \emph{arXiv preprint arXiv:2612.35086}, 2026.

\bibitem[Brennan et~al.(2020)Brennan, Vinayak, and Jamieson]{brennan2020}
Brennan, J., Vinayak, R.~K., and Jamieson, K.
\newblock Estimating the number and effect sizes of non-null hypotheses.
\newblock In \emph{Proceedings of the 37th International Conference on Machine
  Learning}, volume 119 of \emph{Proceedings of Machine Learning Research},
  pp.\  1123--1133, 2020.

\bibitem[Brown et~al.(2024)Brown, Juravsky, Ehrlich, Clark, Le, R{\'e}, and
  Mirhoseini]{brown2024monkeys}
Brown, B., Juravsky, J., Ehrlich, R., Clark, R., Le, Q.~V., R{\'e}, C., and
  Mirhoseini, A.
\newblock Large language monkeys: Scaling inference compute with repeated
  sampling.
\newblock \emph{arXiv preprint arXiv:2407.21787}, 2024.

\bibitem[Buehler(1957)]{buehler1957}
Buehler, R.~J.
\newblock Confidence intervals for the product of two binomial parameters.
\newblock \emph{Journal of the American Statistical Association}, 52\penalty0
  (280):\penalty0 482--493, 1957.
\newblock \doi{10.1080/01621459.1957.10501404}.

\bibitem[Butzer et~al.(1972)Butzer, Nessel, and Trebels]{butzer1972}
Butzer, P.~L., Nessel, R.~J., and Trebels, W.
\newblock On summation processes of {F}ourier expansions in {B}anach spaces,
  {I}. {C}omparison theorems.
\newblock \emph{Tohoku Mathematical Journal}, 24\penalty0 (2):\penalty0
  127--140, 1972.
\newblock \doi{10.2748/tmj/1178241525}.

\bibitem[Cai \& Low(2004)Cai and Low]{cailow2004}
Cai, T.~T. and Low, M.~G.
\newblock An adaptation theory for nonparametric confidence intervals.
\newblock \emph{The Annals of Statistics}, 32\penalty0 (5):\penalty0
  1805--1840, 2004.
\newblock \doi{10.1214/009053604000000049}.

\bibitem[Cai \& Low(2011)Cai and Low]{cailow2011}
Cai, T.~T. and Low, M.~G.
\newblock Testing composite hypotheses, {H}ermite polynomials and optimal
  estimation of a nonsmooth functional.
\newblock \emph{The Annals of Statistics}, 39\penalty0 (2):\penalty0
  1012--1041, 2011.
\newblock \doi{10.1214/10-AOS849}.

\bibitem[Clopper \& Pearson(1934)Clopper and Pearson]{clopperpearson1934}
Clopper, C.~J. and Pearson, E.~S.
\newblock The use of confidence or fiducial limits illustrated in the case of
  the binomial.
\newblock \emph{Biometrika}, 26\penalty0 (4):\penalty0 404--413, 1934.
\newblock \doi{10.1093/biomet/26.4.404}.

\bibitem[Cobbe et~al.(2021)Cobbe, Kosaraju, Bavarian, Chen, Jun, Kaiser,
  Plappert, Tworek, Hilton, Nakano, Hesse, and Schulman]{cobbe2021}
Cobbe, K., Kosaraju, V., Bavarian, M., Chen, M., Jun, H., Kaiser, L., Plappert,
  M., Tworek, J., Hilton, J., Nakano, R., Hesse, C., and Schulman, J.
\newblock Training verifiers to solve math word problems.
\newblock \emph{arXiv preprint arXiv:2110.14168}, 2021.

\bibitem[Collier \& Comminges(2019)Collier and Comminges]{collier2019}
Collier, O. and Comminges, L.
\newblock Minimax optimal estimators for general additive functional
  estimation.
\newblock \emph{arXiv preprint arXiv:1908.11070}, 2019.

\bibitem[Dattner \& Reiser(2013)Dattner and Reiser]{dattner2013}
Dattner, I. and Reiser, B.
\newblock Estimation of distribution functions in measurement error models.
\newblock \emph{Journal of Statistical Planning and Inference}, 143\penalty0
  (3):\penalty0 479--493, 2013.
\newblock \doi{10.1016/j.jspi.2012.09.004}.

\bibitem[Dattner et~al.(2011)Dattner, Goldenshluger, and Juditsky]{dattner2011}
Dattner, I., Goldenshluger, A., and Juditsky, A.
\newblock On deconvolution of distribution functions.
\newblock \emph{The Annals of Statistics}, 39\penalty0 (5):\penalty0
  2477--2501, 2011.
\newblock \doi{10.1214/11-AOS907}.

\bibitem[Derriennic(1981)]{derriennic1981}
Derriennic, M.~M.
\newblock Sur l'approximation de fonctions int{\'e}grables sur $[0,1]$ par des
  polyn{\^o}mes de {B}ernstein modifi{\'e}s.
\newblock \emph{Journal of Approximation Theory}, 31\penalty0 (4):\penalty0
  325--343, 1981.
\newblock \doi{10.1016/0021-9045(81)90101-5}.

\bibitem[Dette(1995)]{dette1995}
Dette, H.
\newblock New bounds for {H}ahn and {K}rawtchouk polynomials.
\newblock \emph{SIAM Journal on Mathematical Analysis}, 26\penalty0
  (6):\penalty0 1647--1659, 1995.
\newblock \doi{10.1137/S0036141093255661}.

\bibitem[Dewasurendra(2026)]{dewasurendra2026}
Dewasurendra, P.
\newblock Extrapolation is an assumption: Sharp limits for pass@k forecasting.
\newblock Zenodo preprint, 2026.
\newblock \doi{10.5281/zenodo.21698609}.

\bibitem[{DLMF}(2026)]{dlmf}
{DLMF}.
\newblock {NIST Digital Library of Mathematical Functions}.
\newblock \url{https://dlmf.nist.gov/}, 2026.
\newblock Release 1.2.9 of 2026-12-15.

\bibitem[Donoho(1994)]{donoho1994}
Donoho, D.~L.
\newblock Statistical estimation and optimal recovery.
\newblock \emph{The Annals of Statistics}, 22\penalty0 (1):\penalty0 238--270,
  1994.
\newblock \doi{10.1214/aos/1176325367}.

\bibitem[Donoho \& Liu(1991)Donoho and Liu]{donoholiu1991}
Donoho, D.~L. and Liu, R.~C.
\newblock Geometrizing rates of convergence, {II}.
\newblock \emph{The Annals of Statistics}, 19\penalty0 (2):\penalty0 633--667,
  1991.
\newblock \doi{10.1214/aos/1176348114}.

\bibitem[Efron(2016)]{efron2016}
Efron, B.
\newblock Empirical {B}ayes deconvolution estimates.
\newblock \emph{Biometrika}, 103\penalty0 (1):\penalty0 1--20, 2016.
\newblock \doi{10.1093/biomet/asv068}.

\bibitem[Ellis et~al.(2020)Ellis, Pecanka, and Goeman]{ellis2020}
Ellis, J.~L., Pecanka, J., and Goeman, J.~J.
\newblock Gaining power in multiple testing of interval hypotheses via
  conditionalization.
\newblock \emph{Biostatistics}, 21\penalty0 (2):\penalty0 e65--e79, 2020.
\newblock \doi{10.1093/biostatistics/kxy042}.

\bibitem[Fej{\'e}r(1970)]{fejer1970}
Fej{\'e}r, L.
\newblock Sur le d{\'e}veloppement d'une fonction arbitraire suivant les
  fonctions de {L}aplace.
\newblock In Tur{\'a}n, P. (ed.), \emph{{Leopold Fej{\'e}r Gesammelte Arbeiten
  I}}, pp.\  319--322. Birkh{\"a}user, Basel, 1970.
\newblock \doi{10.1007/978-3-0348-5902-8_26}.

\bibitem[Fukuchi \& Sakuma(2018)Fukuchi and Sakuma]{fukuchi2018}
Fukuchi, K. and Sakuma, J.
\newblock Minimax optimal additive functional estimation with discrete
  distribution.
\newblock \emph{arXiv preprint arXiv:1812.00001}, 2018.

\bibitem[Gasper(1977)]{gasper1977}
Gasper, G.
\newblock Positive sums of the classical orthogonal polynomials.
\newblock \emph{SIAM Journal on Mathematical Analysis}, 8\penalty0
  (3):\penalty0 423--447, 1977.
\newblock \doi{10.1137/0508032}.

\bibitem[Han et~al.(2018)Han, Jiao, and Weissman]{han2018lmm}
Han, Y., Jiao, J., and Weissman, T.
\newblock Local moment matching: A unified methodology for symmetric functional
  estimation and distribution estimation under {W}asserstein distance.
\newblock In \emph{Proceedings of the 31st Conference on Learning Theory},
  volume~75 of \emph{PMLR}, pp.\  3189--3221, 2018.

\bibitem[He et~al.(2025)He, Liu, Liu, Yan, Wang, Cheng, Zhang, Zhang, Xu, Shen,
  Li, Zeng, Wei, Cheng, An, Liu, and Zhou]{he2025}
He, J., Liu, J., Liu, C.~Y., Yan, R., Wang, C., Cheng, P., Zhang, X., Zhang,
  F., Xu, J., Shen, W., Li, S., Zeng, L., Wei, T., Cheng, C., An, B., Liu, Y.,
  and Zhou, Y.
\newblock {Skywork Open Reasoner 1} technical report.
\newblock \emph{arXiv preprint arXiv:2505.22312}, 2025.

\bibitem[Hendrycks et~al.(2021)Hendrycks, Burns, Kadavath, Arora, Basart, Tang,
  Song, and Steinhardt]{hendrycks2021}
Hendrycks, D., Burns, C., Kadavath, S., Arora, A., Basart, S., Tang, E., Song,
  D., and Steinhardt, J.
\newblock Measuring mathematical problem solving with the {MATH} dataset.
\newblock In \emph{Proceedings of the Neural Information Processing Systems
  Track on Datasets and Benchmarks}, 2021.

\bibitem[Hu et~al.(2025)Hu, Zhang, Han, Jiang, Zhang, and Shum]{hu2025}
Hu, J., Zhang, Y., Han, Q., Jiang, D., Zhang, X., and Shum, H.-Y.
\newblock {Open-Reasoner-Zero}: An open source approach to scaling up
  reinforcement learning on the base model.
\newblock In \emph{Advances in Neural Information Processing Systems},
  volume~38, pp.\  180122--180145, 2025.
\newblock \doi{10.52202/085713-5418}.

\bibitem[Ignatiadis \& Wager(2022)Ignatiadis and Wager]{ignatiadis2022}
Ignatiadis, N. and Wager, S.
\newblock Confidence intervals for nonparametric empirical {B}ayes analysis.
\newblock \emph{Journal of the American Statistical Association}, 117\penalty0
  (539):\penalty0 1149--1166, 2022.
\newblock \doi{10.1080/01621459.2021.2008403}.

\bibitem[Jiao et~al.(2018)Jiao, Han, and Weissman]{jiao2018l1}
Jiao, J., Han, Y., and Weissman, T.
\newblock Minimax estimation of the {$L_1$} distance.
\newblock \emph{IEEE Transactions on Information Theory}, 64\penalty0
  (10):\penalty0 6672--6706, 2018.
\newblock \doi{10.1109/TIT.2018.2846245}.

\bibitem[Juditsky \& Nemirovski(2009)Juditsky and Nemirovski]{juditsky2009}
Juditsky, A.~B. and Nemirovski, A.~S.
\newblock Nonparametric estimation by convex programming.
\newblock \emph{The Annals of Statistics}, 37\penalty0 (5A):\penalty0
  2278--2300, 2009.
\newblock \doi{10.1214/08-AOS654}.

\bibitem[Keller \& Klein(2022)Keller and Klein]{kellerklein2022}
Keller, N. and Klein, O.
\newblock Proof of {T}omaszewski's conjecture on randomly signed sums.
\newblock \emph{Advances in Mathematics}, 407:\penalty0 108558, 2022.
\newblock \doi{10.1016/j.aim.2022.108558}.

\bibitem[Komiyama et~al.(2026)Komiyama, Oba, and Oyamada]{komiyama2026boinf}
Komiyama, J., Oba, D., and Oyamada, M.
\newblock Best-of-{$\infty$}: Asymptotic performance of test-time {LLM}
  ensembling.
\newblock In \emph{International Conference on Learning Representations}, 2026.

\bibitem[Lee \& Kennedy(2026)Lee and Kennedy]{leekennedy2026}
Lee, J. and Kennedy, E.~H.
\newblock Minimax rates for learning smooth populations of parameters.
\newblock \emph{arXiv preprint arXiv:2610.04135}, 2026.

\bibitem[Lee \& Valiant(2021)Lee and Valiant]{leevaliant2021}
Lee, J. C.~H. and Valiant, P.
\newblock Uncertainty about uncertainty: Optimal adaptive algorithms for
  estimating mixtures of unknown coins.
\newblock In \emph{Proceedings of the 2021 ACM-SIAM Symposium on Discrete
  Algorithms (SODA)}, pp.\  414--433, 2021.
\newblock \doi{10.1137/1.9781611976465.25}.

\bibitem[Lepski et~al.(1999)Lepski, Nemirovski, and Spokoiny]{lepski1999}
Lepski, O., Nemirovski, A., and Spokoiny, V.
\newblock On estimation of the {$L_r$} norm of a regression function.
\newblock \emph{Probability Theory and Related Fields}, 113\penalty0
  (2):\penalty0 221--253, 1999.
\newblock \doi{10.1007/s004409970006}.

\bibitem[Liu(2026)]{liu2026twocalls}
Liu, Y.
\newblock Two calls, two moments, and the vote-accuracy curve of repeated {LLM}
  inference.
\newblock \emph{arXiv preprint arXiv:2605.03379}, 2026.

\bibitem[Lloyd \& Kabaila(2003)Lloyd and Kabaila]{lloydkabaila2003}
Lloyd, C.~J. and Kabaila, P.
\newblock On the optimality and limitations of {B}uehler bounds.
\newblock \emph{Australian \& New Zealand Journal of Statistics}, 45\penalty0
  (2):\penalty0 167--174, 2003.
\newblock \doi{10.1111/1467-842X.00272}.

\bibitem[Luo et~al.(2026)Luo, Wang, Qin, Yao, Wang, Tian, Wang, and
  Jia]{luo2026autodatabench}
Luo, H., Wang, H., Qin, Z., Yao, H., Wang, Y., Tian, Z., Wang, S., and Jia, J.
\newblock {AutoDataBench}: Can agents write the data that feeds the
  self-improvement loop?
\newblock \emph{arXiv preprint arXiv:2609.35025}, 2026.

\bibitem[Meincke et~al.(2025{\natexlab{a}})Meincke, Mollick, Mollick, and
  Shapiro]{meincke2025a}
Meincke, L., Mollick, E., Mollick, L., and Shapiro, D.
\newblock Prompting science report 1: Prompt engineering is complicated and
  contingent.
\newblock \emph{arXiv preprint arXiv:2503.04818}, 2025{\natexlab{a}}.

\bibitem[Meincke et~al.(2025{\natexlab{b}})Meincke, Mollick, Mollick, and
  Shapiro]{meincke2025b}
Meincke, L., Mollick, E., Mollick, L., and Shapiro, D.
\newblock Prompting science report 2: The decreasing value of chain of thought
  in prompting.
\newblock \emph{arXiv preprint arXiv:2506.07142}, 2025{\natexlab{b}}.

\bibitem[Moshkov et~al.(2025)Moshkov, Hanley, Sorokin, Toshniwal, Henkel,
  Schifferer, Du, and Gitman]{moshkov2025}
Moshkov, I., Hanley, D., Sorokin, I., Toshniwal, S., Henkel, C., Schifferer,
  B., Du, W., and Gitman, I.
\newblock {AIMO-2} winning solution: Building state-of-the-art mathematical
  reasoning models with {OpenMathReasoning} dataset.
\newblock \emph{arXiv preprint arXiv:2504.16891}, 2025.

\bibitem[Musco et~al.(2025)Musco, Musco, Rosenblatt, and Singh]{musco2025}
Musco, C., Musco, C., Rosenblatt, L., and Singh, A.~V.
\newblock Sharper bounds for {C}hebyshev moment matching, with applications.
\newblock In \emph{Proceedings of the 38th Conference on Learning Theory},
  volume 291 of \emph{PMLR}, pp.\  4309--4358, 2025.

\bibitem[Narasimhan \& Efron(2020)Narasimhan and Efron]{narasimhan2020}
Narasimhan, B. and Efron, B.
\newblock {deconvolveR}: A g-modeling program for deconvolution and empirical
  {B}ayes estimation.
\newblock \emph{Journal of Statistical Software}, 94\penalty0 (11):\penalty0
  1--20, 2020.
\newblock \doi{10.18637/jss.v094.i11}.

\bibitem[Narcowich et~al.(2006)Narcowich, Petrushev, and Ward]{npw2006}
Narcowich, F.~J., Petrushev, P., and Ward, J.~D.
\newblock Localized tight frames on spheres.
\newblock \emph{SIAM Journal on Mathematical Analysis}, 38\penalty0
  (2):\penalty0 574--594, 2006.
\newblock \doi{10.1137/040614359}.

\bibitem[Pakel \& Weidner(2026)Pakel and Weidner]{pakelweidner2026}
Pakel, C. and Weidner, M.
\newblock Bounds on average effects in discrete choice panel data models.
\newblock \emph{Review of Economics and Statistics}, pp.\  1--45, 2026.
\newblock \doi{10.1162/rest.a.1904}.
\newblock Advance online publication, arXiv:2309.09299.

\bibitem[Pensky(2017)]{pensky2017}
Pensky, M.
\newblock Minimax theory of estimation of linear functionals of the
  deconvolution density with or without sparsity.
\newblock \emph{The Annals of Statistics}, 45\penalty0 (4):\penalty0
  1516--1541, 2017.
\newblock \doi{10.1214/16-AOS1498}.

\bibitem[Polyanskiy \& Wu(2026)Polyanskiy and Wu]{polyanskiywu2019}
Polyanskiy, Y. and Wu, Y.
\newblock Dualizing {L}e {C}am's method for functional estimation {I}: General
  theory.
\newblock \emph{The Annals of Statistics}, 54\penalty0 (1):\penalty0 1--24,
  2026.
\newblock \doi{10.1214/25-AOS2498}.
\newblock arXiv:1902.05616.

\bibitem[Sarkar \& Baichoo(2026)Sarkar and Baichoo]{sarkar2026}
Sarkar, S. and Baichoo, S.
\newblock Cheap to draw, expensive to trust: Certifying test-time scaling
  curves.
\newblock \emph{arXiv preprint arXiv:2609.40190}, 2026.

\bibitem[Shi et~al.(2026)Shi, Wu, Song, Zhou, and Zhao]{shi2025}
Shi, T., Wu, Y., Song, L., Zhou, T., and Zhao, J.
\newblock Efficient reinforcement finetuning via adaptive curriculum learning.
\newblock \emph{Transactions on Machine Learning Research}, 2026.
\newblock arXiv:2504.05520.

\bibitem[Tian \& Ramdas(2019)Tian and Ramdas]{tianramdas2019}
Tian, J. and Ramdas, A.
\newblock {ADDIS}: an adaptive discarding algorithm for online {FDR} control
  with conservative nulls.
\newblock In \emph{Advances in Neural Information Processing Systems},
  volume~32, 2019.

\bibitem[Tian et~al.(2017)Tian, Kong, and Valiant]{tian2017}
Tian, K., Kong, W., and Valiant, G.
\newblock Learning populations of parameters.
\newblock In \emph{Advances in Neural Information Processing Systems},
  volume~30, 2017.

\bibitem[Ushio et~al.(2026)Ushio, Ishida, and Sugiyama]{ushio2026}
Ushio, R., Ishida, T., and Sugiyama, M.
\newblock Practical estimation of the optimal classification error with soft
  labels and calibration.
\newblock In \emph{International Conference on Learning Representations}, 2026.

\bibitem[Utkin \& Destercke(2009)Utkin and Destercke]{utkin2009}
Utkin, L. and Destercke, S.
\newblock Computing expectations with continuous p-boxes: Univariate case.
\newblock \emph{International Journal of Approximate Reasoning}, 50\penalty0
  (5):\penalty0 778--798, 2009.
\newblock \doi{10.1016/j.ijar.2009.02.004}.

\bibitem[Vinayak et~al.(2019)Vinayak, Kong, Valiant, and Kakade]{vinayak2019}
Vinayak, R.~K., Kong, W., Valiant, G., and Kakade, S.~M.
\newblock Maximum likelihood estimation for learning populations of parameters.
\newblock In \emph{Proceedings of the 36th International Conference on Machine
  Learning}, volume~97 of \emph{PMLR}, pp.\  6448--6457, 2019.

\bibitem[Wang et~al.(2023)Wang, Wei, Schuurmans, Le, Chi, Narang, Chowdhery,
  and Zhou]{wang2023selfconsistency}
Wang, X., Wei, J., Schuurmans, D., Le, Q., Chi, E., Narang, S., Chowdhery, A.,
  and Zhou, D.
\newblock Self-consistency improves chain of thought reasoning in language
  models.
\newblock In \emph{International Conference on Learning Representations}, 2023.

\bibitem[Wang et~al.(2024)Wang, Ma, Zhang, Ni, Chandra, Guo, Ren, Arulraj, He,
  Jiang, Li, Ku, Wang, Zhuang, Fan, Yue, and Chen]{wang2024mmlupro}
Wang, Y., Ma, X., Zhang, G., Ni, Y., Chandra, A., Guo, S., Ren, W., Arulraj,
  A., He, X., Jiang, Z., Li, T., Ku, M., Wang, K., Zhuang, A., Fan, R., Yue,
  X., and Chen, W.
\newblock {MMLU-Pro}: A more robust and challenging multi-task language
  understanding benchmark.
\newblock In \emph{Advances in Neural Information Processing Systems},
  volume~37, pp.\  95266--95290, 2024.
\newblock \doi{10.52202/079017-3018}.

\bibitem[Wu \& Yang(2016)Wu and Yang]{wuyang2016}
Wu, Y. and Yang, P.
\newblock Minimax rates of entropy estimation on large alphabets via best
  polynomial approximation.
\newblock \emph{IEEE Transactions on Information Theory}, 62\penalty0
  (6):\penalty0 3702--3720, 2016.
\newblock \doi{10.1109/TIT.2016.2548468}.

\bibitem[Ye(2026)]{ye2026}
Ye, K.
\newblock Variance-adaptive confidence regions for fixed-benchmark binomial
  mixtures, with application to {LLM} evaluation.
\newblock \emph{arXiv preprint arXiv:2611.21266}, 2026.

\bibitem[Zeng et~al.(2025)Zeng, Jiang, Wang, Nie, Chen, and Chen]{zeng2025}
Zeng, H., Jiang, D., Wang, H., Nie, P., Chen, X., and Chen, W.
\newblock {ACECODER}: Acing coder {RL} via automated test-case synthesis.
\newblock In \emph{Proceedings of the 63rd Annual Meeting of the Association
  for Computational Linguistics (Volume 1: Long Papers)}, pp.\  12023--12040,
  2025.
\newblock \doi{10.18653/v1/2025.acl-long.587}.

\bibitem[Zhang et~al.(2026)Zhang, Wen, and Chen]{zwc2026}
Zhang, J., Wen, X., and Chen, Y.
\newblock Statistical limits and adaptive estimation of pass@{$N$}.
\newblock \emph{arXiv preprint arXiv:2612.08876}, 2026.

\bibitem[Zhang \& Amini(2026)Zhang and Amini]{anchor}
Zhang, Z. and Amini, A.~A.
\newblock Two sample sizes in test-time {LLM} ensembling: Buffered {ERM} and
  minimax theory.
\newblock \emph{arXiv preprint arXiv:2610.21363}, 2026.

\bibitem[Zhao et~al.(2019)Zhao, Small, and Su]{zhao2019}
Zhao, Q., Small, D.~S., and Su, W.
\newblock Multiple testing when many $p$-values are uniformly conservative,
  with application to testing qualitative interaction in educational
  interventions.
\newblock \emph{Journal of the American Statistical Association}, 114\penalty0
  (527):\penalty0 1291--1304, 2019.
\newblock \doi{10.1080/01621459.2018.1497499}.

\bibitem[Zhou et~al.(2026)Zhou, Xu, Zhou, Singh, Gui, and Joty]{zhou2026}
Zhou, Y., Xu, A., Zhou, Y., Singh, J., Gui, J., and Joty, S.
\newblock Variation in verification: Understanding verification dynamics in
  large language models.
\newblock In \emph{International Conference on Learning Representations}, 2026.

\end{thebibliography}
\bibliographystyle{icml2027}
\newpage\appendix\onecolumn
\section{Proof of the main theorem}\label{app:A}

Recall the two minimax risks over $\G$, based on the counts $S_1,\dots,S_Q$ only:
\[
 \Rdec_{Q,n}:=\inf_{\hat\sigma\in\{-1,1\}}\sup_{G\in\G}\E_G\bigl[|\theta(G)|\,\ind\{\hat\sigma\,\theta(G)<0\}\bigr],\qquad
 \Rabs_{Q,n}:=\inf_{\hat\theta}\sup_{G\in\G}\E_G|\hat\theta-\theta(G)|,
\]
and put
\begin{equation*}
 T_{Q,n}:=\bigl(n\min\{\log(eQ),n\}\bigr)^{-\beta/2},\qquad \risk_{Q,n}:=\max\{Q^{-1/2},T_{Q,n}\}.
\end{equation*}

\begin{theorem}\label{thm:main}
For every $\beta>0$ and $L\ge1$ there are constants $0<c\le C<\infty$, depending only on $(\beta,L)$, such that for all $n\ge1$ and $Q\ge1$,
\[
 c\,\risk_{Q,n}\le\Rdec_{Q,n}\le\Rabs_{Q,n}\le C\,\risk_{Q,n}.
\]
\end{theorem}

\paragraph{Upper bound.}
Corollary~\ref{cor:adapt} with $\bar\beta=\beta$ gives $\Rabs_{Q,n}\le C\risk_{Q,n}$ for all $n,Q\ge1$. Given any $\hat\theta$, let $\hat\sigma:=1$ if $\hat\theta\ge0$ and $\hat\sigma:=-1$ otherwise. If $\hat\sigma\theta(G)<0$, then $\hat\theta$ is $0$ or has the sign opposite to that of $\theta(G)$, so $|\hat\theta-\theta(G)|\ge|\theta(G)|$. Hence $\Rdec_{Q,n}\le\Rabs_{Q,n}$.

\paragraph{Lower bound.}
Apply Proposition~\ref{prop:K:dec}(b) with $f=\sgn$. This function has the single breakpoint $c_1=0$, with $a_1=0$, and with $\beta_1=\beta$ the class $\mathcal G_f$ is $\G$. Take $G^\pm:=\delta_{\pm1}$ and $L_0:=0$. Indeed $G^\pm([-t,t])=0$ for $0<t<1$, and $\theta(G^\pm)=\pm1$. The proposition gives $\Rdec_{Q,n}\ge c\,\risk_{Q,n}$ for all $n,Q\ge1$, with $c>0$ depending only on $(\beta,L)$. \qed

\begin{figure*}[t]
\centering
\begin{tikzpicture}[x=0.94cm,y=1cm,font=\small,>=stealth,line width=0.5pt]
\def\w{15.6}
\draw[->] (0,0)--(\w+0.5,0) node[right]{$\log Q$};
\foreach \x/\l in {3.0/{$Q=n^\beta$},5.2/{$Q=(n\log(eQ))^\beta$},8.2/{$Q=n^{\beta+1+\eta}$},12.6/{$\log(eQ)=n$}} {\draw (\x,0.1)--(\x,-0.1) node[below,font=\footnotesize]{\l};}
\node[left] at (0,0.75) {rate};
\draw (0.05,0.45) rectangle (5.15,1.05); \node at (2.6,0.75) {$Q^{-1/2}$};
\draw (5.2,0.45) rectangle (12.55,1.05); \node at (8.9,0.75) {$(n\log(eQ))^{-\beta/2}$};
\draw (12.6,0.45) rectangle (\w,1.05); \node at (14.1,0.75) {$n^{-\beta}$};
\node[left] at (0,1.55) {upper};
\draw[fill=black!12] (0.05,1.25) rectangle (\w,1.85); \node at (7.8,1.55) {Corollary~\ref{cor:adapt}; for $Q>e^{2n}$ a subsample of $\lfloor e^{2n}\rfloor$ questions};
\node[left] at (0,2.35) {lower};
\draw (0.05,2.05) rectangle (5.15,2.65); \node at (2.6,2.35) {ZA, Prop.~4.3};
\draw (5.2,2.37) rectangle (12.55,2.65); \node[font=\scriptsize] at (8.9,2.51) {for $\beta\le1$: ZA, Prop.~6.2(a)};
\draw[fill=black!12] (5.2,2.05) rectangle (12.55,2.33); \node[font=\scriptsize] at (8.9,2.19) {for $\beta>1$: Prop.~\ref{prop:K:dec}(b)};
\draw (12.6,2.05) rectangle (\w,2.65); \node at (14.1,2.35) {ZA, Thm.~4.2};
\end{tikzpicture}
\caption{The three regimes of Theorem~\ref{thm:main} and the source of the bounds; not to scale. ZA is \citet{anchor}, and shaded boxes contain results of this paper. The boundaries hold up to constants; $\eta>0$ is arbitrary and $c>0$ is a constant. The upper bound is also in ZA for $Q$ at most of order $n^\beta$, for $n^{\beta+1+\eta}\le Q\le e^{cn}$ and for $Q\ge e^{cn}$.}
\label{fig:regimes}
\end{figure*}
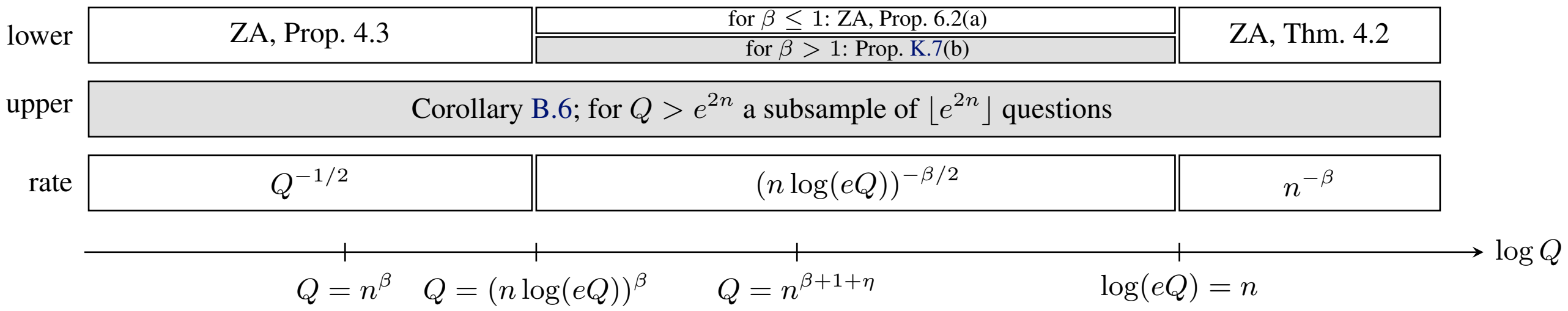

\paragraph{Which bounds were known.} Figure~\ref{fig:regimes} shows the source of each bound. All references in this paragraph are to \citet{anchor}.
\begin{itemize}
\item \emph{Lower bounds.} For all $\beta>0$ and all $n,Q\ge1$, the terms $Q^{-1/2}$ and $n^{-\beta}$ are lower bounds by their Proposition~4.3 and Theorem~4.2. For $\beta\le1$ their Proposition~6.2(a) gives the lower bound $(n\log(e(n+1)\sqrt Q))^{-\beta/2}$ if $n\ge n_0$ and the logarithm is at most $c_0n$, with $n_0$ and $c_0$ depending only on $(\beta,L)$. For $Q\le n^\beta$ the term $Q^{-1/2}$ is of the claimed order. For $Q>n^\beta$ this logarithm is at most a constant times $\log(eQ)$. If $n<n_0$ or the logarithm exceeds $c_0n$, then $n^{-\beta}$ is of the claimed order. So for $\beta\le1$ their results imply the lower bound of Theorem~\ref{thm:main}. For $\beta>1$ the lower bound $(n\log(eQ))^{-\beta/2}$ is new.
\item \emph{Upper bounds.} For $Q$ at most of order $n^\beta$ the majority count attains the rate (Section~5.1). For $n^{\beta+1+\eta}\le Q\le e^{cn}$ with $\eta>0$ the upper bound is their Proposition~6.2(b). For $Q\ge e^{cn}$ it follows from this, because additional questions do not increase the risk. In the range between $n^\beta$ and $n^{\beta+1+\eta}$ the upper bound is new for every $\beta>0$: for every fixed $A$ the majority count covers $Q\le An^\beta$, but with a constant that depends on $A$, and their explicit bounds are not of this order uniformly in $Q/n^\beta$.
\end{itemize}
The proof in Appendix~\ref{app:K} covers all $\beta>0$ in one step and does not use their lower bounds.

\subsection{The worst-case error of the majority count}\label{app:A:count}
Let $\hat\theta:=Q^{-1}\sum_j\sgn(2S_j-n)$. By \citet[Section~5.1]{anchor}, $\sup_{G\in\G}\E|\hat\theta-\theta(G)|\le C(Q^{-1/2}+n^{-\beta/2})$. Up to the constant this cannot be improved. The term $Q^{-1/2}$ is a lower bound for every estimator by (L1) in Section~\ref{app:D:known}. For the other term let $z_0:=1/(2\sqrt n)$ and let $G$ have mass $z_0^\beta$ at $z_0$ and the remaining mass in equal parts at $\pm1$. Then $G\in\G$. The atoms at $\pm1$ cause no bias, so
\[
 \theta(G)-\E\hat\theta=z_0^\beta\bigl(1-\E[\sgn(2S-n)\mid Z=z_0]\bigr)\ge z_0^\beta\,\P(S\le n/2\mid Z=z_0).
\]
Write $\P_z$ for the law of $S$ given $Z=z$. Symmetry gives $\P_0(S\le n/2)\ge\frac12$, and the Cauchy--Schwarz inequality gives
\[
 \tfrac14\le\P_0(S\le n/2)^2\le\P_{z_0}(S\le n/2)\sum_k\frac{\P_0(S=k)^2}{\P_{z_0}(S=k)}=\P_{z_0}(S\le n/2)\,(1-z_0^2)^{-n}\le\tfrac43\,\P_{z_0}(S\le n/2),
\]
because $(1-\frac1{4n})^n\ge\frac34$. Hence $\E|\hat\theta-\theta(G)|\ge\frac3{16}\,2^{-\beta}n^{-\beta/2}$.

\emph{Proof of Corollary~\ref{m:pool}.} Let $a:=Q^{-1/2}$ and $b:=n^{-\beta/2}$, and note that $\ell\ge1$. By the above and Theorem~\ref{m:main} the ratio is of the order of $\max\{a,b\}/\max\{a,b\,\ell^{-\beta/2}\}$. If $a\ge b$, this equals $1$, and $\min\{b/a,\ell^{\beta/2}\}\le1$. If $a<b$, it equals $\min\{b/a,\ell^{\beta/2}\}\ge1$. In both cases it is the right-hand side of the corollary, because $b/a=Q^{1/2}n^{-\beta/2}$. \qed

\subsection{Comparison with the spectral formula}\label{app:A:conj}
For $0\le d\le n$ let $\kappa_{d,n}:=\bigl[\prod_{i=0}^{d-1}\frac{n+i+2}{n-i}\bigr]^{1/2}$, so that $\kappa_{0,n}=1$, and
\[
 \Psi_\beta(Q,n):=\inf_{1\le d\le n}\Bigl\{d^{-\beta}+\frac{\kappa_{d,n}}{\sqrt Q}\Bigr\}.
\]
Conjecture~6.4 of \citet{anchor} states that $\Rdec_{Q,n}\asymp_{\beta,L}\Psi_\beta(Q,n)$. Theorem~\ref{thm:main} shows that this fails just above $Q=n^\beta$.

\begin{corollary}\label{cor:conj}
Fix $\beta>0$ and $L\ge1$. Let $Q=Q_n$ be integers such that $u=u_n:=\log(Q_n/n^\beta)$ satisfies $u_n\to\infty$ and $u_n=o(\log n)$ as $n\to\infty$. Then, for all large $n$, $\Psi_\beta(Q,n)\ge(2^{1/2}+1)^{-\beta}(nu)^{-\beta/2}$ and
\[
 \frac{\Psi_\beta(Q,n)}{\Rdec_{Q,n}}\ge c_{\beta,L}\min\Bigl\{u^{-\beta/2}e^{u/2},\Bigl(\frac{\log n}{u}\Bigr)^{\beta/2}\Bigr\}\longrightarrow\infty .
\]
\end{corollary}

\begin{proof}
For $1\le d\le n-1$, the inequality $\log(1+x)\ge x/(1+x)$ gives
\[
 \log\kappa_{d,n}=\frac12\sum_{i=0}^{d-1}\log\Bigl(1+\frac{2i+2}{n-i}\Bigr)\ge\sum_{i=0}^{d-1}\frac{i+1}{n+i+2}\ge\frac{d(d+1)}{2(n+d+1)}\ge\frac{d^2}{4n},
\]
and $\kappa_{d,n}$ increases with $d$. Let $d_0:=\lceil\sqrt{2nu}\rceil$. Then $d_0\le\sqrt{2nu}+1\le(2^{1/2}+1)\sqrt{nu}$. Since $u=o(\log n)$, also $d_0\le n-1$ for large $n$. If $d\le d_0$, then $d^{-\beta}\ge(2^{1/2}+1)^{-\beta}(nu)^{-\beta/2}$. If $d>d_0$, then
$\kappa_{d,n}Q^{-1/2}\ge e^{d_0^2/(4n)}n^{-\beta/2}e^{-u/2}\ge n^{-\beta/2}\ge(nu)^{-\beta/2}$ once $u\ge1$. This proves the first claim.

By Theorem~\ref{thm:main}, $\Rdec_{Q,n}\le C\max\{Q^{-1/2},(n\min\{\log(eQ),n\})^{-\beta/2}\}$. For large $n$, $\beta\log n\le\log(eQ)\le n$, so $\Rdec_{Q,n}\le C\max\{n^{-\beta/2}e^{-u/2},(\beta n\log n)^{-\beta/2}\}$. Dividing gives the second claim.
\end{proof}

The next proposition shows that the ratio in Corollary~\ref{cor:conj} is never larger than a power of a logarithm, and that it is bounded outside a short range above $Q=n^\beta$.

\begin{proposition}\label{prop:psi:upper}
Let $\beta>0$ and $L\ge1$. There is a constant $C$ depending only on $(\beta,L)$, and for every $\eta>0$ a constant $C_\eta$ depending only on $(\beta,L,\eta)$, such that for all $n,Q\ge1$:

(a) $\Psi_\beta(Q,n)\le C\,\Rdec_{Q,n}$ if $Q\le n^\beta$;

(b) $\Psi_\beta(Q,n)\le C_\eta\,\Rdec_{Q,n}$ if $Q\ge n^{\beta+\eta}$;

(c) $\Psi_\beta(Q,n)\le C\,(\log(en))^{\beta/2}\,\Rdec_{Q,n}$ in all cases.

Conversely, $\Rdec_{Q,n}\le C\,\Psi_\beta(Q,n)$ for all $n,Q\ge1$.
\end{proposition}
\begin{proof}
The last claim is Proposition~\ref{prop:stab} together with $\Rdec_{Q,n}\le\Rabs_{Q,n}$. For $1\le d\le n$, $\log(1+x)\le x$ gives
\begin{equation}\label{eq:kappa:up}
 \log\kappa_{d,n}\le\sum_{i=0}^{d-1}\frac{i+1}{n-i}\le\frac{d(d+1)}{2(n-d+1)} .
\end{equation}
If $n\ge4$ and $d\le\lceil\sqrt n\,\rceil$, then $d(d+1)\le(\sqrt n+1)(\sqrt n+2)\le6n$ and $n-d+1\ge n-\sqrt n\ge n/2$, so $\kappa_{d,n}\le e^6$. For $n\le3$ there are only finitely many values. Hence there is an absolute constant $C_1$ with $\kappa_{d,n}\le C_1$ for all $n\ge1$ and $1\le d\le\lceil\sqrt n\,\rceil$. Note that $\lceil\sqrt n\,\rceil\le n$.

\emph{(a).} Let $d:=\lceil Q^{1/(2\beta)}\rceil$. As $Q\le n^\beta$, $1\le d\le\lceil\sqrt n\,\rceil$. Hence $\Psi_\beta(Q,n)\le d^{-\beta}+C_1Q^{-1/2}\le(1+C_1)Q^{-1/2}$, and (L1) in Section~\ref{app:D:known} gives the claim.

\emph{(b).} By Theorem~\ref{thm:main} it suffices to show $\Psi_\beta(Q,n)\le C_\eta(n\ell)^{-\beta/2}$ with $\ell:=\min\{\log(eQ),n\}$. Let $\varepsilon:=\min\{\frac14,\frac{\eta}{8(\beta+\eta)}\}$ and $d:=\lfloor(\varepsilon n\ell)^{1/2}\rfloor$. If $d=0$, then $n\ell<1/\varepsilon$, and the choice of degree $1$ gives $\Psi_\beta(Q,n)\le1+\kappa_{1,n}\le1+\sqrt3$. If $d\ge1$, then $d\le n/2$, and \eqref{eq:kappa:up} gives $\log\kappa_{d,n}\le2d^2/n\le2\varepsilon\log(eQ)$. So $\kappa_{d,n}Q^{-1/2}\le e^{1/2}Q^{-1/2+2\varepsilon}$. As $n\le Q^{1/(\beta+\eta)}$,
\[
 (n\ell)^{\beta/2}\kappa_{d,n}Q^{-1/2}\le e^{1/2}(\log(eQ))^{\beta/2}Q^{2\varepsilon-\frac{\eta}{2(\beta+\eta)}}\le e^{1/2}(\log(eQ))^{\beta/2}Q^{-2\varepsilon}\le C_\eta .
\]
Together with $d^{-\beta}\le2^\beta(\varepsilon n\ell)^{-\beta/2}$ this proves (b).

\emph{(c).} Since $\log(en)\ge1$, (a) covers $Q\le n^\beta$, and (b) with $\eta=1$ covers $Q\ge n^{\beta+1}$. Let $n^\beta<Q<n^{\beta+1}$ and $d:=\lceil\sqrt n\,\rceil$. Then $\Psi_\beta(Q,n)\le n^{-\beta/2}+C_1Q^{-1/2}\le(1+C_1)n^{-\beta/2}$. Theorem~\ref{thm:main} gives $\Rdec_{Q,n}\ge c\,(n\log(eQ))^{-\beta/2}$, and $\log(eQ)\le(\beta+1)\log(en)$. Hence the ratio is at most $C(\log(en))^{\beta/2}$.
\end{proof}

\subsection{The designed estimator}\label{app:A:designed}

For $\phi:\{0,\dots,n\}\to\R$ and $G\in\G$ write $\E_G\phi$ and $\Var_G\phi$ for the mean and the variance of $\phi(S)$ under $G$. Put
\begin{align*}
 V(\phi)&:=\sup_{G\in\G}|\E_G\phi-\theta(G)|+\Bigl(\sup_{G\in\G}\E_G\phi^2/Q\Bigr)^{1/2},\\
 W(\phi)&:=\sup_{G\in\G}\bigl\{|\E_G\phi-\theta(G)|+(\Var_G\phi/Q)^{1/2}\bigr\}.
\end{align*}
We call $\phi$ odd if $\phi(n-s)=-\phi(s)$ for all $s$. Let
\[
 \risk^{(2)}_{Q,n}:=\inf_{\hat\theta}\sup_{G\in\G}\bigl(\E_G|\hat\theta-\theta(G)|^2\bigr)^{1/2}
\]
be the minimax root mean squared error, where the infimum is over all estimators based on the counts.

\begin{proposition}\label{prop:designed}
Let $\beta>0$, $L\ge1$ and $n,Q\ge1$. The function $V$ has a minimizer $\phi^*$ over the odd scores, and
\[
 \sup_{G\in\G}\Bigl(\E_G\Bigl|\frac1Q\sum_{j=1}^Q\phi^*(S_j)-\theta(G)\Bigr|^2\Bigr)^{1/2}\le V(\phi^*)\le2(1+\sqrt e)\,\risk^{(2)}_{Q,n} .
\]
Moreover $\risk^{(2)}_{Q,n}\le C\,\risk_{Q,n}$ with $C$ depending only on $(\beta,L)$, so the designed estimator attains the rate of Theorem~\ref{thm:main}.
\end{proposition}
\begin{proof}
\emph{Existence.} $V$ is finite and convex on the finite-dimensional space of odd scores, hence continuous. For small $m>0$ the law $(1-m)(\frac12\delta_{-1}+\frac12\delta_1)+m\delta_{1/2}$ belongs to $\G$ and gives every count a positive probability. So $V(\phi)\to\infty$ as $\max_s|\phi(s)|\to\infty$, and a minimizer exists.

\emph{First inequality.} The mean squared error is $|\E_G\phi^*-\theta(G)|^2+\Var_G\phi^*/Q\le V(\phi^*)^2$.

\emph{The bound of Polyanskiy and Wu.} We verify the assumptions A1--A4 of \citet[Theorem~1]{polyanskiywu2019} for the class $\G$, the functional $\theta$, and the channel from $z$ to the count. The functional is affine and the class is convex. The count takes finitely many values, so the space of all functions of the count can be used in A3. For A4 take the weak topology on the laws on $[-1,1]$. If $G_k\in\G$ converge weakly to $G$, then for $0<t<s\le1$
\[
 G([-t,t])\le G((-s,s))\le\liminf_kG_k((-s,s))\le Ls^\beta .
\]
Letting $s\downarrow t$ gives the margin condition for $t<1$; for $t=1$ it holds because $L\ge1$. So $\G$ is weakly closed and hence compact. For every function $\phi$ of the count, $\E[\phi(S)\mid z]$ and $\E[\phi(S)^2\mid z]$ are polynomials in $z$, so $\E_G\phi$ and $\E_G\phi^2$ are weakly continuous. As $G(\{0\})=0$ for every $G\in\G$, the bounded function $\sgn$ is continuous $G$-almost everywhere, and $\theta$ is weakly continuous on $\G$. Their risk is the mean squared error, and their Theorem~1 and Proposition~4 give, for the whole class $\G$,
\[
 \inf_\phi W(\phi)\le(1+\sqrt e)\,\risk^{(2)}_{Q,n},
\]
where the infimum is over all scores.

\emph{Odd scores.} For $G\in\G$ let $G^-$ be its reflection, the law of $-Z$, which is also in $\G$. Under $G^-$ the count has the law of $n-S$ under $G$, and $\theta(G^-)=-\theta(G)$. For $\phi^-(s):=-\phi(n-s)$ we get $\E_G\phi^--\theta(G)=-(\E_{G^-}\phi-\theta(G^-))$ and $\Var_G\phi^-=\Var_{G^-}\phi$. Hence $W(\phi^-)=W(\phi)$. As $W$ is convex, the odd score $\frac12(\phi+\phi^-)$ satisfies $W(\frac12(\phi+\phi^-))\le W(\phi)$. The infimum of $W$ is therefore the same over the odd scores.

\emph{The factor two.} Let $\phi$ be odd. For $G\in\G$ the law $\bar G:=\frac12(G+G^-)$ is in $\G$, with $\E_{\bar G}\phi=0$ and $\E_{\bar G}\phi^2=\E_G\phi^2$. So $\sup_G\E_G\phi^2=\sup_G\Var_G\phi$. Both terms of $V(\phi)$ are then at most $W(\phi)$, and $V(\phi)\le2W(\phi)$. Taking the infimum over the odd scores gives $V(\phi^*)\le2\inf_\phi W(\phi)$ and the second inequality.

\emph{Rate.} The proof of Theorem~\ref{thm:S} bounds the bias and the standard deviation of the estimator separately, so its bound holds for the root mean squared error as well. In the trivial cases of the proof of Corollary~\ref{cor:adapt} the estimator is $0$ and its error is at most $1$ for every sample. Hence \eqref{eq:adapt} holds for the root mean squared error, and with $\bar\beta=\beta$ it gives $\risk^{(2)}_{Q,n}\le C\risk_{Q,n}$.
\end{proof}

The proposition concerns the exact minimizer for known $(\beta,L)$. It uses the reflection symmetry of $\G$ and hence the threshold $1/2$.

\section{The localized upper bound}\label{app:S}

\paragraph{Setting.} Question $j$ has an unobserved mean $Z_j\sim G$, i.i.d.\ over $j=1,\dots,Q$, and $S_j\mid Z_j\sim\Bin(n,(1+Z_j)/2)$. The class is
$\G=\{G\text{ on }[-1,1]:\ G([-t,t])\le Lt^\beta\ \text{ for all }0<t\le1\}$ with $\beta>0$, $L\ge1$, and the target is $\theta(G)=\int\sgn\,dG$. Since $L\ge1$, the margin inequality also holds for $t>1$. Logarithms are natural.

\subsection{A Jackson polynomial for the sign function}

For $\beta>0$ put
\begin{equation}\label{eq:rbeta}
 r(\beta):=\lfloor(\beta+1)/2\rfloor+1,\qquad\text{so that } 2r(\beta)-1>\beta .
\end{equation}

The next lemma is \citet[Lemma~E.1]{anchor} with explicit constants and with the oddness of the polynomial recorded. They call the polynomial a localized Jackson polynomial, because its error is concentrated near $0$. We include the proof for completeness.

\begin{lemma}\label{lem:jackson}
Let $r\ge1$ and $m\ge r$ be integers, and
\[
 C_r:=2^{2r}\max\Bigl\{1,\ \frac{\pi^{4r-1}r^{2r-1}}{2^{2r}(2r-1)}\Bigr\}.
\]
There is an odd polynomial $\PJ m$ of degree at most $m$ with $|\PJ m|\le1$ on $[-1,1]$ and
\begin{equation}\label{eq:jacktail}
 |\PJ m(x)-\sgn x|\le C_r(1+m|x|)^{-(2r-1)},\qquad x\in[-1,1].
\end{equation}
\end{lemma}

\begin{proof}
Let $q:=1+\lfloor m/r\rfloor\ge2$, $K_0(u):=\bigl(\sin(qu/2)/\sin(u/2)\bigr)^{2r}$ and $J:=cK_0$ with $c>0$ such that $\frac1{2\pi}\int_{-\pi}^{\pi}J=1$. As $q^{-1}(\sin(qu/2)/\sin(u/2))^2$ is the Fej\'er kernel of degree $q-1$, $J$ is a nonnegative even trigonometric polynomial of degree $r(q-1)\le m$. Let $f(\vartheta):=\sgn(\cos\vartheta)$ and $T:=f*J=\frac1{2\pi}\int f(\vartheta-u)J(u)\,du$. Then $T$ is even, $T(\pi-\vartheta)=-T(\vartheta)$ and $|T|\le1$, so $T(\vartheta)=\sum_{k\text{ odd}\le m}\alpha_k\cos k\vartheta$. Put $\PJ m:=\sum_k\alpha_k\Cheb_k$, with $\Cheb_k$ the Chebyshev polynomials. This polynomial is odd, has degree at most $m$, and is bounded by $1$ on $[-1,1]$.

\emph{Normalization.} For $|u|\le\pi/q$, $|\sin(qu/2)|\ge q|u|/\pi$ and $|\sin(u/2)|\le|u|/2$, so $K_0\ge(2q/\pi)^{2r}$ there and $c\le(\pi/2)^{2r}q^{-(2r-1)}$.

\emph{Tail.} For $a\le|u|\le\pi$, $|\sin(u/2)|\ge|u|/\pi$ gives $K_0(u)\le(\pi/|u|)^{2r}$, hence
\[
 \frac1{2\pi}\int_{a\le|u|\le\pi}J\le\frac{\pi^{4r-1}}{2^{2r}(2r-1)}(qa)^{-(2r-1)} .
\]
Let $x=\cos\vartheta\ne0$, $\vartheta\in[0,\pi]$, and $a:=|\vartheta-\pi/2|$. If $|u|<a$ then $f(\vartheta-u)=f(\vartheta)$, so $|T(\vartheta)-f(\vartheta)|\le2\min\{1,\frac{\pi^{4r-1}}{2^{2r}(2r-1)}(qa)^{-(2r-1)}\}$. Since $|x|=\sin a\le a$ and $q>m/r$, $qa\ge m|x|/r$. If $m|x|\le1$, the error is at most $2\le2^{2r}(1+m|x|)^{-(2r-1)}$. If $m|x|>1$, then $1+m|x|<2m|x|$ and the error is at most
$2\cdot2^{2r-1}\frac{\pi^{4r-1}r^{2r-1}}{2^{2r}(2r-1)}(1+m|x|)^{-(2r-1)}\le C_r(1+m|x|)^{-(2r-1)}$. At $x=0$ both the polynomial and $\sgn$ vanish.
\end{proof}

\subsection{The estimator}\label{app:S:est}

Let $n\ge10$ and $1\le Q\le e^{2n}$; the other cases are treated in Corollary~\ref{cor:adapt}. Fix $c_1:=3/2$, $c_2:=1/8$, an integer $r\ge1$, and $Q_0:=e^{r/c_2}=e^{8r}$. If $Q<Q_0$, let $\hat\theta:=0$. If $Q\ge Q_0$:
\begin{enumerate}
\item \emph{Split.} Let $n':=\lfloor n/2\rfloor$ and $N:=n-n'$. Given $S_j$, and independently over $j$, draw $S^1_j\sim\Hyp(n,S_j,n')$ and put $S^2_j:=S_j-S^1_j$. Here $S^1_j$ is the number of successes in a uniformly random $n'$-subset of the $n$ trials (the answers to question $j$). By exchangeability, given $Z_j=z$ the counts $S^1_j$ and $S^2_j$ are independent with laws $\Bin(n',(1+z)/2)$ and $\Bin(N,(1+z)/2)$.
\item \emph{Localize.} Let $\delta:=\sqrt{c_1\log Q/n}$, $\hat Z^1_j:=2S^1_j/n'-1$ and $\Win_j:=\{|\hat Z^1_j|\le2\delta\}$.
\item \emph{Polynomial.} Let $K:=\lceil c_2\log Q\rceil$. As $c_2\log Q\ge r\ge1$, $r\le K\le2c_2\log Q$. As $\log Q\le2n$ and $n\ge4$, also $K\le c_2\log Q+1\le n/4+1\le\lceil n/2\rceil=N$. Write $\PJ K(x)=\sum_{k\le K}a_kx^k=\sum_{\ell\text{ odd}\le K}\alpha_\ell\Cheb_\ell(x)$ and $\Ploc(z):=\PJ K(z/(4\delta))$.
\item \emph{Unbiased evaluation.} Let $\xi\in\{\pm1\}^N$ be the vector of second-half trials, coded as $+1$ for a correct and $-1$ for a wrong answer. Let $\Us_k:=e_k(\xi)/\binom Nk$ with $e_k$ the elementary symmetric polynomial; it is a function of $S^2$. Let $U:=\sum_{k\le K}a_k(4\delta)^{-k}\Us_k$, and write $U_j$ for its value on question $j$. Then $\E[\Us_k\mid z]=z^k$, so $\E[U\mid z]=\Ploc(z)$ for every $z\in[-1,1]$.
\item \emph{Combine.} $T_j:=\ind_{\Win_j}U_j+\ind_{\Win_j^c}\sgn(\hat Z^1_j)$ and $\hat\theta:=Q^{-1}\sum_jT_j$.
\end{enumerate}
The estimator uses $n$, $Q$ and $r$ only; it does not use $L$. The derandomized version is $\bar\theta:=\E[\hat\theta\mid S_1,\dots,S_Q]=Q^{-1}\sum_j\phi(S_j)$ with $\phi(s)=\E[T_1\mid S_1=s]$. By conditional Jensen its risk is no larger than that of $\hat\theta$.

\begin{theorem}[localized upper bound]\label{thm:S}
Let $\beta>0$, $L\ge1$, and let $r\ge1$ be any integer with $2r-1>\beta$, for instance $r=r(\beta)$. For all $n\ge10$, $1\le Q\le e^{2n}$ and $G\in\G$: if $Q<Q_0$ then $\E|\hat\theta-\theta(G)|\le e^{4r}Q^{-1/2}$, and if $Q\ge Q_0$ then
\[
 \E|\hat\theta-\theta(G)|\le A_1(n\log Q)^{-\beta/2}+A_2Q^{-1/2}+A_3\max\{Q^{-1/2},(n\log Q)^{-\beta/2}\},
\]
where
\begin{align*}
 A_1&=L\Bigl(2+\frac{C_r2^\beta}{1-2^{-(2r-1-\beta)}}\Bigr)\Bigl(\frac{4\sqrt{c_1}}{c_2}\Bigr)^{\beta},\qquad A_2=14.5,\\
 A_3&=\sqrt{8.7L}\;2^\beta(3/2)^{\beta/4}\max\{(1.992\beta)^{3\beta/4},(0.664\beta)^{\beta/4}\}.
\end{align*}
\end{theorem}

\subsection{Three lemmas}

\begin{lemma}\label{lem:ustat}
For all $0\le k\le N$ and $z\in[-1,1]$, $\E[\Us_k^2\mid z]\le\min\{1,(z^2+k/N)^k\}$.
\end{lemma}
\begin{proof}
$\Us_k$ is an average of products of signs, so $|\Us_k|\le1$. Let $A,B$ be independent uniform $k$-subsets of $[N]$ and $J:=|A\cap B|$. Since $\xi_t^2=1$, $\E[\prod_A\xi\prod_B\xi\mid z]=z^{|A\triangle B|}=z^{2(k-J)}$, so $\E[\Us_k^2\mid z]=\E\,w^{k-J}$ with $w=z^2\in[0,1]$. A union bound over the $j$-subsets of $A$ gives $\P(J\ge j)\le\binom kj\frac{k(k-1)\cdots(k-j+1)}{N(N-1)\cdots(N-j+1)}\le\binom kj(k/N)^j$. The map $j\mapsto w^{k-j}$ is nondecreasing, so summation by parts yields
\[
 \E w^{k-J}=w^k+\sum_{j=1}^k\P(J\ge j)w^{k-j}(1-w)\le\sum_{j=0}^k\binom kj(k/N)^jw^{k-j}=(w+k/N)^k.\qedhere
\]
\end{proof}

\begin{lemma}\label{lem:coef}
For $\rho>0$ let $\lambda(\rho):=\rho+\sqrt{\rho^2+1}$ and $\bar\rho:=\max\{\rho,1\}$. Then $\sum_k|a_k|\rho^k\le\frac{1+\sqrt2}2\lambda(\bar\rho)^K$.
\end{lemma}
\begin{proof}
The nonzero coefficients of $\Cheb_\ell$ alternate in sign, so $\sum_k|[x^k]\Cheb_\ell|\rho^k=|\Cheb_\ell(i\rho)|\le\lambda(\rho)^\ell/2$ for odd $\ell$. Also $|\alpha_\ell|=|\frac1\pi\int_{-\pi}^{\pi}\PJ K(\cos\vartheta)\cos(\ell\vartheta)\,d\vartheta|\le2$. Hence $\sum_k|a_k|\rho^k\le\sum_{\ell\text{ odd}\le K}\lambda(\rho)^\ell$. The left side is nondecreasing in $\rho$, so $\rho$ may be replaced by $\bar\rho$ on the right. Since $\lambda(\bar\rho)\ge1+\sqrt2$, the geometric series is at most $\lambda(\bar\rho)^K/(1-(1+\sqrt2)^{-2})=\frac{1+\sqrt2}2\lambda(\bar\rho)^K$.
\end{proof}

By Minkowski's inequality in $L^2$, Lemma~\ref{lem:ustat} with $k\le K\le N$, and Lemma~\ref{lem:coef},
\begin{equation}\label{eq:star}
 \sqrt{\E[U^2\mid z]}\le\frac{1+\sqrt2}2\,\lambda(\bar\rho_z)^K,\qquad \rho_z^2:=\frac{z^2+K/N}{16\delta^2},\quad\bar\rho_z:=\max\{\rho_z,1\}.
\end{equation}
The factor $(4\delta)^{-k}$ in the coefficients of $\Ploc$, which is of order $(n/\log Q)^{k/2}$, is cancelled by the second moment of $\Us_k$.

\begin{lemma}\label{lem:loc}
Let $n\ge10$, $Q\ge Q_0$ and $\pi(z):=\P(\Win_1\mid Z_1=z)$. Then
(a) $\pi(z)\le2Q^{-0.9c_1y}$ with $y:=z^2/(16\delta^2)$, whenever $|z|>4\delta$; and
(b) $\P(\Win_1^c,\ \sgn\hat Z_1^1\ne\sgn z\mid Z_1=z)\le2Q^{-0.9c_1}$ for every $z\neq0$.
\end{lemma}
\begin{proof}
Hoeffding's inequality for the mean of $n'$ independent signs gives $\P(|\hat Z^1-z|\ge t)\le2e^{-n't^2/2}$, and $n'\ge0.45n$ for $n\ge10$, so $n'\delta^2\ge0.45c_1\log Q$. In (a) the event forces $|\hat Z^1-z|\ge|z|/2$, of probability at most $2e^{-n'z^2/8}=2e^{-2n'\delta^2y}$. In (b) it forces $|\hat Z^1-z|>2\delta$, of probability at most $2e^{-2n'\delta^2}$.
\end{proof}

\paragraph{Constants.} Put $u:=K/(16N\delta^2)$. As $N\ge n/2$ and $K\le2c_2\log Q$, $u\le c_2/(4c_1)=1/48$. Let
\begin{equation*}
 \gamma:=c_2\bigl[2\log(1+\sqrt2)+\log(1+1/48)\bigr]\le0.22293 .
\end{equation*}
Then $\gamma<1/2$ and $0.9c_1=1.35\ge\max\{2c_2,1+\gamma\}$.

\subsection{Proof of Theorem~\ref{thm:S}}

\emph{Range.} Recall $r\le K\le N$ from Section~\ref{app:S:est}. If $4\delta>1$, every $z$ lies in the window $|z|\le4\delta$ and the bounds below hold with the off-window parts empty.

If $Q<Q_0$, the risk is $|\theta(G)|\le1\le Q_0^{1/2}Q^{-1/2}=e^{4r}Q^{-1/2}$. Let $Q\ge Q_0$, and write $T,\hat Z^1,\Win,U$ for the quantities of a single question with mean $Z$. Note that $G(\{0\})=0$.

\emph{Step 1 (second moment of $U$).} In the window, $\bar\rho_z^2\le1+u$, and $\lambda(\bar\rho_z)\le(1+\sqrt2)\sqrt{1+u}$. By \eqref{eq:star} and $K\le c_2\log Q+1$,
\begin{equation}\label{eq:inwin}
 \E[U^2\mid z]\le\Bigl(\frac{1+\sqrt2}2\Bigr)^2(1+\sqrt2)^2(1+u)\,Q^\gamma\le8.7\,Q^\gamma,\qquad|z|\le4\delta .
\end{equation}
Off the window, $\rho_z\ge1$, $\rho_z^2\le y(1+u)$ and $\lambda(\rho_z)\le(1+\sqrt2)\rho_z$, so with Lemma~\ref{lem:loc}(a), and $y^K\le y\cdot y^{c_2\log Q}\le y^{2c_2\log Q}$,
\begin{equation}\label{eq:offwin}
 \pi(z)\E[U^2\mid z]\le17.4\,Q^{\gamma}\exp\bigl(\log Q\,[-1.35y+2c_2\log y]\bigr)\le17.4\,Q^{\gamma-1.35},\qquad|z|>4\delta,
\end{equation}
because the bracket is decreasing on $y\ge1$.

\emph{Step 2 (bias).} Since the two halves are independent given $Z=z$,
\[
 \E[T\mid z]-\sgn z=\pi(z)(\Ploc(z)-\sgn z)+\E[(\sgn\hat Z^1-\sgn z)\ind_{\Win^c}\mid z].
\]
\emph{In the window} we sum over dyadic shells as in \citet[Lemma~E.2]{anchor}. Let $h:=4\delta/K$. By \eqref{eq:jacktail} with $m=K$ and $x=z/(4\delta)$, $|\Ploc(z)-\sgn z|\le C_r(1+|z|/h)^{-(2r-1)}$. On $|z|\le h$ the error is at most $2$ and the mass at most $Lh^\beta$. On $2^ih<|z|\le2^{i+1}h$, $i\ge0$, the error is at most $C_r2^{-i(2r-1)}$ and the mass at most $L2^{(i+1)\beta}h^\beta$. As $2r-1>\beta$, the total is at most $L(2+C_r2^\beta/(1-2^{-(2r-1-\beta)}))h^\beta$, and $h\le\frac{4\sqrt{c_1}}{c_2}(n\log Q)^{-1/2}$. This is $A_1(n\log Q)^{-\beta/2}$.
\emph{Off the window.} $\pi|\Ploc|\le\sqrt{\pi\,\E[U^2\mid z]}\le4.18\,Q^{(\gamma-1.35)/2}$ and $\pi\le2Q^{-1.35}$.
\emph{Misclassification.} By Lemma~\ref{lem:loc}(b) this is at most $4Q^{-1.35}$.
Since $\gamma-1.35\le-1$, the last two parts are at most $10.2\,Q^{-1/2}$.

\emph{Step 3 (variance).} By \eqref{eq:inwin}, \eqref{eq:offwin} and the margin condition,
\[
 \E T^2\le1+\int\pi(z)\E[U^2\mid z]\,dG\le18.4+8.7L(4\delta)^\beta Q^\gamma .
\]
The $T_j$ are i.i.d., so $\E|\hat\theta-\E\hat\theta|\le\sqrt{\E T^2/Q}\le4.29\,Q^{-1/2}+V$ with
\[
 V:=\sqrt{8.7L}\;2^\beta(3/2)^{\beta/4}(\log Q/n)^{\beta/4}Q^{-(1-\gamma)/2}.
\]
Write $\eta:=(1/2-\gamma)/2\ge0.13853$, so $Q^{-(1-\gamma)/2}=Q^{-1/4-\eta}$, and recall $\sup_{x>0}x^pe^{-\eta x}=(p/(e\eta))^p$.
If $Q\ge n^\beta$, then
\[
 \frac{(\log Q/n)^{\beta/4}Q^{-(1-\gamma)/2}}{(n\log Q)^{-\beta/2}}=(\log Q)^{3\beta/4}n^{\beta/4}Q^{-1/4-\eta}\le(\log Q)^{3\beta/4}Q^{-\eta}\le(1.992\beta)^{3\beta/4}.
\]
If $Q<n^\beta$, then $n^{-\beta/4}<Q^{-1/4}$ and
\[
 (\log Q/n)^{\beta/4}Q^{-(1-\gamma)/2}\le Q^{-1/2}(\log Q)^{\beta/4}Q^{-\eta}\le(0.664\beta)^{\beta/4}Q^{-1/2}.
\]
Hence $V\le A_3\max\{Q^{-1/2},(n\log Q)^{-\beta/2}\}$. Adding Steps 2 and 3, with $10.2+4.29\le14.5$, gives the claim. \qed

\subsection{Adaptation to the margin exponent, and all \texorpdfstring{$n,Q\ge1$}{n, Q}}

\begin{corollary}\label{cor:adapt}
Fix $\bar\beta>0$, let $r:=r(\bar\beta)$ and $g:=2r-1-\bar\beta\in(0,2]$. Let $\hat\theta_{\bar\beta}:=0$ if $n\le9$, and otherwise let $\hat\theta_{\bar\beta}$ be the estimator of Section~\ref{app:S:est} with this $r$, applied to the first $\min\{Q,\lfloor e^{2n}\rfloor\}$ questions. It depends only on $n$, $Q$ and $\bar\beta$. There is a constant $C(\bar\beta,L)$ such that for all $n,Q\ge1$, all $\beta\in(0,\bar\beta]$ and all $G\in\G$,
\begin{equation}\label{eq:adapt}
 \E|\hat\theta_{\bar\beta}-\theta(G)|\le C(\bar\beta,L)\max\bigl\{Q^{-1/2},\,(n\min\{\log(eQ),n\})^{-\beta/2}\bigr\}.
\end{equation}
For $Q\le e^{2n}$ one may take $C=1.14(\bar A_1+\bar A_3)+14.5$ with
\[
 \bar A_1:=39.2^{\bar\beta}L\Bigl(2+\frac{C_r2^{\bar\beta}}{1-2^{-g}}\Bigr),\qquad
 \bar A_3:=2.95\sqrt L\;2^{\bar\beta}(3/2)^{\bar\beta/4}\max\bigl\{1,(1.992\bar\beta)^{3\bar\beta/4}\bigr\},
\]
and for $Q>e^{2n}$ the same constant times $\sqrt e\max\{1,(\bar\beta/e)^{\bar\beta}\}$.
\end{corollary}

\begin{proof}
Let $\beta\in(0,\bar\beta]$; then $2r-1>\bar\beta\ge\beta$. Assume first $Q\le e^{2n}$ and write
\[
 R_\beta:=\max\{Q^{-1/2},(n\log(eQ))^{-\beta/2}\},
\]
which is at most the maximum in \eqref{eq:adapt}.

\emph{Main case: $n\ge10$ and $Q\ge Q_0=e^{8r}$.} Theorem~\ref{thm:S} applies with this $r$, which does not depend on $\beta$. We bound its constants uniformly. Since $2^{-(2r-1-\beta)}\le2^{-g}$ and $x^\beta\le x^{\bar\beta}$ for $x\ge1$, $A_1\le\bar A_1$. For $a,b>0$ the function $\beta\mapsto b\beta\log(a\beta)$ is convex and tends to $0$ as $\beta\downarrow0$, so $(a\beta)^{b\beta}\le\max\{1,(a\bar\beta)^{b\bar\beta}\}$; moreover $(0.664\bar\beta)^{\bar\beta/4}\le\max\{1,(1.992\bar\beta)^{3\bar\beta/4}\}$. Hence $A_3\le\bar A_3$. Finally $\log Q\ge8r$ and $\beta<2r$ give
$(n\log Q)^{-\beta/2}\le(1+\tfrac1{8r})^{\beta/2}(n\log(eQ))^{-\beta/2}\le e^{1/8}(n\log(eQ))^{-\beta/2}$, and $e^{1/8}<1.14$.

\emph{Trivial cases: $n\le9$ or $Q<Q_0$.} The estimator is $0$ and the risk is at most $1$. If $Q<Q_0$, then $1\le e^{4r}Q^{-1/2}$, and it remains to check $e^{4r}\le\bar A_1$. For $r=1$ we have $\bar\beta<1$, $C_r=\pi^3>31$ and $2^{\bar\beta}/(1-2^{\bar\beta-1})\ge2$, so $\bar A_1\ge64>e^4$. For $r\ge2$ we have $r^{2r-1}/(2r-1)\ge8/3$, so $\bar A_1\ge C_r\ge\frac8{3\pi}\pi^{4r}\ge e^{4r}$. If $n\le9$, then $n\log(eQ)\le n(1+2n)\le171$, so $1\le171^{\bar\beta/2}R_\beta\le\bar A_1R_\beta$.

\emph{Large $Q$.} Let $Q>e^{2n}$ and $Q':=\lfloor e^{2n}\rfloor\ge e^{2n-1}$. The case already proved gives the bound $C\max\{Q'^{-1/2},(n\log(eQ'))^{-\beta/2}\}$. Here $\log(eQ')\ge2n\ge n=\min\{\log(eQ),n\}$ and $Q'^{-1/2}\le\sqrt e\,e^{-n}\le\sqrt e(\beta/e)^\beta n^{-\beta}$, with $(\beta/e)^\beta\le\max\{1,(\bar\beta/e)^{\bar\beta}\}$.
\end{proof}

\begin{remark}\label{rem:adapt}
(i) No lower cutoff on $\beta$ and no upper bound on $L$ is needed: $C(\bar\beta,L)\le L\,C(\bar\beta,1)$. (ii) $C(\bar\beta,L)$ is finite for every $\bar\beta$ but diverges as $\bar\beta$ increases to an odd integer, where $g\downarrow0$. The choice $r=\lceil\bar\beta/2\rceil+1$ gives $g\ge1$ and a constant that is locally bounded in $\bar\beta$.
\end{remark}

\subsection{One estimator for every \texorpdfstring{$\beta$ and $L$}{beta and L}}\label{app:S:free}

The estimator of Corollary~\ref{cor:adapt} needs an upper bound on $\beta$, because the error of the Jackson polynomial decays with the fixed power $2r-1$. Convolving the sign with a product of Fej\'er kernels of decreasing degrees gives one polynomial whose error decays faster than every power.

\begin{lemma}\label{lem:allr}
For every integer $K\ge1$ there is an odd polynomial $P^*_K$ of degree at most $K$ with $|P^*_K|\le1$ on $[-1,1]$ such that, for all integers $s\ge1$ at once,
\[
 |P^*_K(x)-\sgn x|\le C^*_s(1+K|x|)^{-(2s-1)},\quad x\in[-1,1],\qquad C^*_s:=2^{2s}\max\Bigl\{1,\frac{10\,(2\pi)^{2s}(s!)^4}{9(2s-1)}\Bigr\}.
\]
\end{lemma}
\begin{proof}
For $i\ge1$ let $q_i:=1+\lfloor K/(2i^2)\rfloor$ and $D_i(u):=\sin(q_iu/2)/(q_i\sin(u/2))$, and let $J_0:=\prod_{i\ge1}D_i^2$. Only finitely many $q_i$ exceed $1$, and $D_i=1$ for the others. Each $q_iD_i^2$ is the Fej\'er kernel of degree $q_i-1$, so $J_0$ is a nonnegative even trigonometric polynomial of degree at most $\sum_iK/(2i^2)=\pi^2K/12<K$. Let $J:=cJ_0$ with $\frac1{2\pi}\int_{-\pi}^{\pi}J=1$, and define $T:=f*J$ and the polynomial $P^*_K$ as in the proof of Lemma~\ref{lem:jackson}. That proof shows that $P^*_K$ is odd, has degree at most $K$ and is bounded by $1$.

\emph{Normalization.} Let $|u|\le1/K$. If $q_i>1$, then $q_i\le K/i^2$ and $q_i|u|\le i^{-2}$. Since $\sin x\ge x-x^3/6$ for $x\ge0$, $D_i(u)\ge1-\frac{(q_iu)^2}{24}\ge1-\frac1{24i^4}$. Hence $J_0(u)\ge1-\sum_i\frac1{12i^4}\ge0.9$ and $\int_{-\pi}^{\pi}J_0\ge1.8/K$.

\emph{Tail.} For $0<|u|\le\pi$, $|\sin(u/2)|\ge|u|/\pi$ and $q_i\ge K/(2i^2)$ give $|D_i(u)|\le\min\{1,2\pi i^2/(K|u|)\}$. We use the second bound for $i\le s$ and the first for $i>s$. This gives $J_0(u)\le(2\pi/(K|u|))^{2s}(s!)^4$, and therefore, for $0<a\le\pi$,
\[
 \frac1{2\pi}\int_{a\le|u|\le\pi}J\le\frac{K}{1.8}\cdot\frac{2(2\pi)^{2s}(s!)^4}{(2s-1)K^{2s}a^{2s-1}}=\frac{10\,(2\pi)^{2s}(s!)^4}{9(2s-1)}(Ka)^{-(2s-1)} .
\]
Let $x=\cos\vartheta\ne0$ and $a:=|\vartheta-\pi/2|\ge|x|$. As in the proof of Lemma~\ref{lem:jackson}, the error at $x$ is at most twice the minimum of $1$ and this tail. If $K|x|\le1$, it is at most $2\le2^{2s}(1+K|x|)^{-(2s-1)}$. If $K|x|>1$, then $1+K|x|<2K|x|$, and the claim follows. At $x=0$ both functions vanish.
\end{proof}

\begin{corollary}\label{cor:free}
Let $\hat\theta^*:=0$ if $n\le9$ or $Q<e^8$. Otherwise let $\hat\theta^*$ be the estimator of Section~\ref{app:S:est} with $P^*_K$ in place of $\PJ K$, applied to the first $\min\{Q,\lfloor e^{2n}\rfloor\}$ questions. It depends only on $n$ and $Q$. For every $\beta>0$ and $L\ge1$ there is a constant $C(\beta,L)$ such that for all $n,Q\ge1$ and all $G\in\G$,
\[
 \E|\hat\theta^*-\theta(G)|\le C(\beta,L)\max\bigl\{Q^{-1/2},\,(n\min\{\log(eQ),n\})^{-\beta/2}\bigr\}.
\]
\end{corollary}
\begin{proof}
Let first $n\ge10$ and $e^8\le Q\le e^{2n}$. Then $c_2\log Q\ge1$, so $1\le K\le2c_2\log Q$, and $K\le N$ as before. The proof of Theorem~\ref{thm:S} uses only four properties of $\PJ K$: it is odd, its degree is at most $K$, it is bounded by $1$, and its error satisfies \eqref{eq:jacktail} with $m=K$ for an $r$ with $2r-1>\beta$. The integer $r$ enters the estimator only through $\PJ K$ and $Q_0$. By Lemma~\ref{lem:allr} the polynomial $P^*_K$ has these properties with $r=r(\beta)$ and $C^*_r$ in place of $C_r$. The bound of Theorem~\ref{thm:S} therefore holds with this change in $A_1$. Since $\log(eQ)\le\frac98\log Q$, replacing $\log Q$ by $\log(eQ)$ costs at most the factor $(9/8)^{\beta/2}$.

If $Q<e^8$, the risk is at most $1\le e^4Q^{-1/2}$. If $n\le9$, it is at most $1\le81^{\beta/2}(n\min\{\log(eQ),n\})^{-\beta/2}$. For $n\ge10$ and $Q>e^{2n}$ the last step of the proof of Corollary~\ref{cor:adapt} applies with $\bar\beta=\beta$, because $\lfloor e^{2n}\rfloor\ge e^8$.
\end{proof}

\subsection{Other choices of the two constants}\label{app:S:const}

The values $c_1=3/2$ and $c_2=1/8$ are convenient and not special. For $c_1,c_2>0$ put
\begin{gather*}
 u:=\frac{c_2}{4c_1},\qquad \gamma:=c_2\bigl[2\log(1+\sqrt2)+\log(1+u)\bigr],\qquad B:=\frac{(1+\sqrt2)^4}4(1+u),\qquad \eta:=\tfrac12\bigl(\tfrac12-\gamma\bigr),
\end{gather*}
and call $(c_1,c_2)$ \emph{admissible} if
\begin{equation}\label{eq:admissible}
 \gamma<\tfrac12\qquad\text{and}\qquad0.9c_1\ge1+\gamma .
\end{equation}

\begin{proposition}\label{prop:Sprime}
Let $(c_1,c_2)$ be admissible, let $r\ge1$ be an integer with $2r-1>\beta$, and let $\hat\theta$ be the estimator of Section~\ref{app:S:est} with these constants and $Q_0:=e^{r/c_2}$. For all $n\ge10$, $1\le Q\le e^{n/(2c_2)}$ and $G\in\G$: if $Q<Q_0$ then $\E|\hat\theta-\theta(G)|\le Q_0^{1/2}Q^{-1/2}$, and if $Q\ge Q_0$ then the bound of Theorem~\ref{thm:S} holds with
\begin{gather*}
 A_1=L\Bigl(2+\frac{C_r2^\beta}{1-2^{-(2r-1-\beta)}}\Bigr)\Bigl(\frac{4\sqrt{c_1}}{c_2}\Bigr)^{\beta},\qquad A_2=6+\sqrt{2B}+\sqrt{1+2B},\\
 A_3=\sqrt{BL}\;2^\beta c_1^{\beta/4}\max\Bigl\{\Bigl(\frac{3\beta}{4e\eta}\Bigr)^{3\beta/4},\Bigl(\frac{\beta}{4e\eta}\Bigr)^{\beta/4}\Bigr\}.
\end{gather*}
The range contains $Q\le e^{2n}$ if $c_2\le1/4$.
\end{proposition}
\begin{proof}
We go through the proof of Theorem~\ref{thm:S} and record where the constants enter.

\emph{Range.} For $Q\ge Q_0$, $c_2\log Q\ge r\ge1$, so $r\le K\le2c_2\log Q$. Also $c_2\log Q\le n/2$ gives $K=\lceil c_2\log Q\rceil\le\lceil n/2\rceil=N$.

\emph{Localization.} As $n'\ge0.45n$, Lemma~\ref{lem:loc} holds as stated for every $c_1>0$.

\emph{Second moment.} $K/(16N\delta^2)\le2c_2\log Q\cdot\frac2n\cdot\frac n{16c_1\log Q}=u$. In the window, \eqref{eq:star} and $K\le c_2\log Q+1$ give $\E[U^2\mid z]\le\frac{(1+\sqrt2)^2}4\bigl[(1+\sqrt2)^2(1+u)\bigr]^{K}\le BQ^\gamma$. Off the window, with $y=z^2/(16\delta^2)>1$ and $y^K\le y^{2c_2\log Q}$,
\[
 \pi(z)\E[U^2\mid z]\le2BQ^{\gamma}\exp\bigl(\log Q\,[-0.9c_1y+2c_2\log y]\bigr)\le2BQ^{\gamma-0.9c_1}\le2BQ^{-1}.
\]
The last step uses $0.9c_1\ge1+\gamma$. The bracket is nonincreasing on $y\ge1$, because $\gamma<\frac12$ forces $c_2<1/(4\log(1+\sqrt2))<0.284$ and so $2c_2<1<0.9c_1$.

\emph{Bias.} The part in the window is at most $A_1(n\log Q)^{-\beta/2}$, since $h=4\delta/K\le\frac{4\sqrt{c_1}}{c_2}(n\log Q)^{-1/2}$. The part off the window is at most $\sqrt{2B}\,Q^{-1/2}+2Q^{-0.9c_1}$ and the misclassification part at most $4Q^{-0.9c_1}$, where $Q^{-0.9c_1}\le Q^{-1/2}$.

\emph{Variance.} $\E T^2\le1+2B+BL(4\delta)^\beta Q^\gamma$, so $\E|\hat\theta-\E\hat\theta|\le\sqrt{1+2B}\,Q^{-1/2}+V$ with $V:=\sqrt{BL}\,2^\beta c_1^{\beta/4}(\log Q/n)^{\beta/4}Q^{-1/4-\eta}$. As $\eta>0$, the two cases $Q\ge n^\beta$ and $Q<n^\beta$ of Step~3 bound $V$ by $A_3\max\{Q^{-1/2},(n\log Q)^{-\beta/2}\}$.
\end{proof}

At $(c_1,c_2)=(3/2,1/8)$ these are the constants of Theorem~\ref{thm:S} before rounding. A larger $c_2$ lowers $Q_0$ and the bias constant $A_1$, and raises $A_3$, because $\eta$ decreases. Table~\ref{tab:const} lists the effect. The entries were computed in ball arithmetic and rounded upwards. The first row is the choice of Theorem~\ref{thm:S}. In the other rows $c_1$ is the smallest admissible multiple of $10^{-3}$ for the given $c_2$. The last $c_2$ brings $Q_0$ close to $10^2$ for $r=1$ and $10^4$ for $r=2$. The conditions \eqref{eq:admissible} are sufficient for the proof; we do not claim that they are necessary.

\begin{table}[ht]
\caption{Constants of Proposition~\ref{prop:Sprime}. The last six columns are ratios to the first row; they do not depend on $L$ or $r$. The case $r=1$ requires $\beta<1$; for $\beta=1,2$ the relevant $Q_0$ is the one for $r=2$.}\label{tab:const}
\centering\small
\begin{tabular}{rrrrrrrrrrrr}
\toprule
&&&\multicolumn{2}{c}{$Q_0$}&&\multicolumn{3}{c}{$A_1$ ratio, $\beta=$}&\multicolumn{3}{c}{$A_3$ ratio, $\beta=$}\\
$c_2$&$c_1$&$\gamma$&$r=1$&$r=2$&$A_2$&$\frac12$&$1$&$2$&$\frac12$&$1$&$2$\\
\midrule
0.125&1.500&0.2230&2981&8\,886\,111&14.45&1&1&1&1&1&1\\
0.125&1.360&0.2232&2981&8\,886\,111&14.46&0.98&0.96&0.91&0.99&0.98&0.96\\
0.15&1.410&0.2684&786&617\,438&14.47&0.90&0.81&0.66&1.07&1.13&1.28\\
0.18&1.470&0.3228&259&66\,911&14.49&0.83&0.69&0.48&1.19&1.40&1.95\\
0.2&1.511&0.3591&149&22\,027&14.50&0.80&0.63&0.40&1.30&1.68&2.79\\
0.2171&1.545&0.3902&101&10\,021&14.51&0.77&0.59&0.35&1.44&2.04&4.10\\
\bottomrule
\end{tabular}
\end{table}

\section{Accuracy of the majority vote over infinitely many samples, and other thresholds}\label{app:C}

\paragraph{Interpretation.} Suppose a model answers question $j$ correctly with probability $p_j=(1+Z_j)/2$, independently across samples, and that there are only two possible answers. The majority vote over infinitely many samples is correct if and only if $p_j>1/2$, that is $Z_j>0$. For $G\in\G$ we have $G(\{0\})=0$, so ties have probability zero in the limit and the accuracy $\Acc_\infty=\P(Z>0)$ of the vote satisfies
\begin{equation*}
 \theta(G)=\P(Z>0)-\P(Z<0)=2\,\Acc_\infty-1 .
\end{equation*}
With more than two possible answers, $p_j>1/2$ is sufficient but not necessary for the correct answer to win a plurality vote. So $\P(p_j>1/2)$ is only a lower bound for the plurality accuracy.

\paragraph{Other thresholds.} For $\tau\in(0,1)$ let $c:=2\tau-1$ and $\theta_\tau(G):=\int\sgn(z-c)\,dG(z)=\P(p>\tau)-\P(p<\tau)$. The margin condition has to be imposed at $c$: let $\mathcal G^\tau_{\beta,L}$ be the set of laws $G$ on $[-1,1]$ with $G([c-t,c+t])\le Lt^\beta$ for all $0<t\le1$.

\begin{proposition}\label{prop:tau}
For $\beta>0$ and $L\ge1$ there is $C=C(\beta,L)$, not depending on $\tau$, such that for every $\tau\in(0,1)$ and all $n,Q\ge1$ there is an estimator $\hat\theta$ with
\[
 \sup_{G\in\mathcal G^\tau_{\beta,L}}\E|\hat\theta-\theta_\tau(G)|\le C\max\bigl\{Q^{-1/2},(n\min\{\log(eQ),n\})^{-\beta/2}\bigr\}.
\]
\end{proposition}
\begin{proof}
Let $r:=r(\beta)$ and use the estimator of Section~\ref{app:S:est} with two changes. First, $\hat Z^1$ is replaced by $\hat X^1:=\hat Z^1-c$, also in the event $\Win$ and in $\sgn(\hat Z^1)$. Second, $\Us_k:=e_k(\xi_1-c,\dots,\xi_N-c)/\binom Nk$, which is still a function of $S^2$. Let $x:=z-c$, so $|x|\le1+|c|<2$. Then $\E[\Us_k\mid z]=x^k$, and $\E[U\mid z]=\PJ K(x/(4\delta))$. Since $\hat X^1-x=\hat Z^1-z$, Lemma~\ref{lem:loc} holds with $x$ in place of $z$ and $y:=x^2/(16\delta^2)$. As $L\ge1$, $G([c-t,c+t])\le Lt^\beta$ for all $t>0$, and $G(\{c\})=0$.

\emph{Second moment.} Let $v:=\E[(\xi_1-c)^2\mid z]=1-2zc+c^2$. Then $v-x^2=1-z^2\ge0$ and $0<(1-|c|)^2\le v\le4$. With $J$ as in the proof of Lemma~\ref{lem:ustat}, whose bound on $\E w^{k-J}$ holds for every $w\in[0,1]$,
\[
 \E[\Us_k^2\mid z]=v^k\,\E\bigl[(x^2/v)^{k-J}\bigr]\le v^k\Bigl(\frac{x^2}v+\frac kN\Bigr)^k\le\Bigl(x^2+\frac{4k}N\Bigr)^k .
\]
(The bound $|\Us_k|\le1$ is lost, but it is not used.) Hence \eqref{eq:star} holds with $\rho^2=(x^2+4K/N)/(16\delta^2)$. Put $u':=4K/(16N\delta^2)\le c_2/c_1=1/12$ and $\gamma':=c_2[2\log(1+\sqrt2)+\log(13/12)]<0.2304$; then $\gamma'<1/2$ and $1.35\ge\max\{2c_2,1+\gamma'\}$.

\emph{Range.} Let $n\ge10$ and $Q_0\le Q\le e^{2n}$; as before $r\le K\le N$. If $4\delta\ge1+|c|$, the off-window set $\{|x|>4\delta\}$ is empty. Otherwise the bounds below apply to it, and they do not use $4\delta\le1$.

\emph{In and off the window.} As in \eqref{eq:inwin} and \eqref{eq:offwin}, with $\frac{(1+\sqrt2)^4}4\cdot\frac{13}{12}\le9.21$,
\[
 \E[U^2\mid z]\le9.21\,Q^{\gamma'}\ (|x|\le4\delta),\qquad
 \pi(z)\E[U^2\mid z]\le18.42\,Q^{\gamma'-1.35}\ (|x|>4\delta).
\]

\emph{Bias.} The shells $\{2^ih<|z-c|\le2^{i+1}h\}$, $h=4\delta/K$, have $G$-mass at most $L2^{(i+1)\beta}h^\beta$, so the in-window bias is at most $A_1(n\log Q)^{-\beta/2}$ with the same $A_1$. The off-window and misclassification parts are at most $(4.30+2+4)Q^{-1/2}=10.3\,Q^{-1/2}$.

\emph{Variance.} $\E T^2\le19.42+9.21L(4\delta)^\beta Q^{\gamma'}$, and $\sqrt{19.42}\le4.41$. With $\eta':=(1/2-\gamma')/2\ge0.1348$ the two cases $Q\ge n^\beta$ and $Q<n^\beta$ of Step~3 give
\[
 \E|\hat\theta-\theta_\tau(G)|\le A_1(n\log Q)^{-\beta/2}+14.8\,Q^{-1/2}+A_3'\max\{Q^{-1/2},(n\log Q)^{-\beta/2}\},
\]
$A_3':=\sqrt{9.21L}\,2^\beta(3/2)^{\beta/4}\max\{(2.047\beta)^{3\beta/4},(0.683\beta)^{\beta/4}\}$. None of these constants depends on $\tau$.

\emph{Remaining cases.} Since $|\theta_\tau(G)|\le1$, the estimator $0$ handles $n\le9$ and $Q<Q_0$. For $Q>e^{2n}$ one uses the first $\lfloor e^{2n}\rfloor$ questions. Both steps are as in the proof of Corollary~\ref{cor:adapt} with $\bar\beta=\beta$, and the constants there do not depend on $\tau$.
\end{proof}

For every fixed $\tau$ the rate cannot be improved: Corollary~\ref{cor:K:tau} gives the matching lower bound, with a constant that depends on $\tau$.

\paragraph{The margin condition cannot be verified.} Let $d\mu=\frac\beta2|z|^{\beta-1}dz$ on $[-1,1]$, so that $\mu([-t,t])=t^\beta$ and $\mu\in\G$. Let $q$ be the polynomial of degree at most $n$ with $\int pq\,d\mu=p(0)$ for all polynomials $p$ of degree at most $n$. For small $\varepsilon>0$ the signed measure $\mu+\varepsilon(\delta_0-q\mu)$ is a probability law with the same first $n$ moments as $\mu$. It therefore gives the counts the same law as $\mu$, but it has an atom at $0$ and violates \eqref{eq:margin} for every choice of the exponent and the constant.

\section{Tools for the lower bounds}\label{app:D}

This section collects the notation, the spectral decomposition of the binomial channel and the comparison of two laws. They are used in Appendices~\ref{app:A}, \ref{app:E}, \ref{app:F}, \ref{app:I} and~\ref{app:K}.

\paragraph{Notation.} Let $b_{k,n}(p)=\binom nkp^k(1-p)^{n-k}$, and let $L_j$ be the orthonormal shifted Legendre polynomials on $[0,1]$ (always with an index). The symbol $L$ without an index is the constant of the margin condition. For $g\in L^2[0,1]$,
\begin{equation}\label{eq:parseval}
 (n+1)\sum_{k=0}^n\Bigl(\int_0^1b_{k,n}g\Bigr)^2=\sum_{j=0}^n\lambda_{j,n}\Bigl(\int_0^1gL_j\Bigr)^2,\qquad \lambda_{j,n}=\prod_{i<j}\frac{n-i}{n+i+2},
\end{equation}
the spectral decomposition of the Bernstein--Durrmeyer operator \citep{derriennic1981,anchor}. For $1\le k\le n$, using $\log(a/b)\ge1-b/a$,
\begin{equation}\label{eq:lam}
 \log\lambda_{k,n}^{-1}=\sum_{i<k}\log\frac{n+i+2}{n-i}\ge\sum_{i<k}\frac{2i+2}{n+i+2}\ge\frac{k(k+1)}{2(n+1)}\ge\frac{k^2}{4n}.
\end{equation}
The squared Hellinger distance is $h^2(P,P')=\sum(\sqrt P-\sqrt{P'})^2$.

\subsection{Two laws, and the term \texorpdfstring{$Q^{-1/2}$}{Q to the power -1/2}}\label{app:D:known}

\emph{Two points.} Let $G_\pm$ be two laws and $P_\pm$ the corresponding laws of one count. The squared Hellinger distance between the $Q$-fold products is at most $Qh^2(P_+,P_-)$, and total variation is at most the Hellinger distance. So for every event $A$ that depends on the $Q$ counts,
\[
 \P_{G_+}(A^c)+\P_{G_-}(A)\ge1-\sqrt Q\,h(P_+,P_-) .
\]
If $G_\pm\in\G$ and $\theta(G_\pm)=\pm\theta_0$ with $\theta_0>0$, then for every decision rule $\hat\sigma$ the average decision risk over the two laws is $\frac12\theta_0\{\P_{G_+}(\hat\sigma=-1)+\P_{G_-}(\hat\sigma=1)\}$. This gives
\begin{equation}\label{eq:twopoint}
 \Rdec_{Q,n}\ge\tfrac12\theta_0\bigl(1-\sqrt Q\,h(P_+,P_-)\bigr).
\end{equation}
For the estimation of a functional $\Theta$ use $|x-\Theta(G_+)|+|x-\Theta(G_-)|\ge|\Theta(G_+)-\Theta(G_-)|$ for every estimate $x$. The average of $\E|\hat\Theta-\Theta|$ over the two laws is at least $\frac12|\Theta(G_+)-\Theta(G_-)|$ times the sum of the minimum of the two product probabilities. This sum is one minus the total variation distance. So the minimax risk is at least $\frac12|\Theta(G_+)-\Theta(G_-)|(1-\sqrt Q\,h(P_+,P_-))$.

\emph{(L1).} For $\varepsilon\in(0,1)$ let $G_\pm:=\frac{1\pm\varepsilon}2\delta_1+\frac{1\mp\varepsilon}2\delta_{-1}$. These laws are in $\G$, $\theta(G_\pm)=\pm\varepsilon$, and $h^2(P_+,P_-)=2-2\sqrt{1-\varepsilon^2}\le2\varepsilon^2$. With $\varepsilon=(8Q)^{-1/2}$, \eqref{eq:twopoint} gives $\Rdec_{Q,n}\ge\frac14(8Q)^{-1/2}$. This is \citet[Proposition~4.3]{anchor}.

\section{Variance of the global estimator under the margin condition}\label{app:E}

The upper bound of Appendix~\ref{app:S} uses sample splitting. This section treats the \emph{global estimator}, that is, the polynomial-moment estimator of \citet[eq.~(62)]{anchor}, which uses all $n$ answers at once and one polynomial $P$ on all of $[-1,1]$. It averages the unique unbiased estimates $a_{S_j}$ of $P(Z_j)$. We run it with the Jackson polynomial $\PJ m$ of degree at most $m$, with $m$ of order $\sqrt{n\log Q}$. It attains the same rate for all $2\le Q\le e^n$ once $n$ exceeds a constant. The reason is that the amplification caused by inverting the binomial channel is concentrated near $z=0$, where the margin condition leaves little mass.

\paragraph{Notation.} A function of $u\in[0,1]$ and a function of $x=2u-1\in[-1,1]$ are identified. $P_k$ is the Legendre polynomial and $L_k(u)=\sqrt{2k+1}\,P_k(2u-1)$. Put
\[
 T_na(u)=\sum_ka_kb_{k,n}(u),\qquad T_n^*f(k)=(n+1)\int_0^1f\,b_{k,n},\qquad D_n=T_nT_n^* .
\]
Then $D_nL_k=\lambda_{k,n}L_k$ with $\lambda_{k,n}$ as in \eqref{eq:parseval}; write $g_k:=\lambda_{k,n}^{-1}$. Fix an integer $r$ with $2r-1>\beta$ and, for $m\ge r$, let $P:=\PJ m$ be the polynomial of Lemma~\ref{lem:jackson}, of degree at most $m$, so that
\begin{equation}\label{eq:Ptail}
 |P|\le1,\qquad|P(x)-\sgn x|\le C_r(1+m|x|)^{-(2r-1)},\qquad x\in[-1,1].
\end{equation}
Let $f^*:=D_n^{-1}P$, which is a polynomial of degree at most $m$, $a:=T_n^*f^*$, and $\hat\theta_P:=Q^{-1}\sum_ja_{S_j}$. Then $T_na=P$, that is $\E[a_S\mid Z=x]=P(x)$. Finally put
\[
 s:=m^2/n,\qquad H:=g_m=\kappa_{m,n}^2,\qquad E:=f^*-P=\sum_{k\le m}(g_k-1)\langle P,L_k\rangle L_k .
\]
By the product formula for $\lambda_{k,n}$ in \eqref{eq:parseval}, $\log H=\sum_{k<m}\log\frac{n+k+2}{n-k}\le\sum_{k<m}\frac{2k+2}{n-k}\le\frac{m(m+1)}{n-m}$. Throughout, $C$ denotes constants that depend only on $(\beta,L,r)$ and may change from line to line; $C_j$ and $C_N$ depend in addition on $j$ or $N$.

\begin{theorem}\label{thm:margin}
Fix $\beta>0$, $L\ge1$ and an integer $r$ with $2r-1>\beta$. There are $C$ and $n_0$, depending only on $(\beta,L,r)$, such that for $n\ge n_0$ and $2\le Q\le e^n$ the estimator $\hat\theta_P$ with $m:=\lfloor\sqrt{n\log Q}/4\rfloor$ satisfies
\[
 \sup_{G\in\G}\E|\hat\theta_P-\theta(G)|\le C\max\{Q^{-1/2},(n\log Q)^{-\beta/2}\}.
\]
For $Q>e^n$ the same estimator, applied to $\lfloor e^n\rfloor$ of the questions, has risk at most $Cn^{-\beta}$.
\end{theorem}

\emph{Proof idea.} The values $a_k$ are averages of the polynomial $f^*$ against the Beta densities of the counts. The correction $E=f^*-P$ for the binomial noise is a Legendre multiplier applied to $P$. By \citet{npw2006} its kernel is concentrated near the diagonal. Moreover, $P$ is nearly constant away from $0$ and the multiplier annihilates constants. Hence the correction is large only near $0$ and decays away from it with the power $2r-1$. By \eqref{eq:margin} and the choice of $m$, the variance is at most a constant times $Q^{-1}+m^{-2\beta}$.

\subsection{The multiplier and its kernel}

\begin{lemma}\label{lem:mult}
Let $4\le m\le n/4$ and $\delta:=1/(1+s)$. Fix $\eta\in C^\infty(\R)$ with $\eta=1$ on $(-\infty,1]$ and $\eta=0$ on $[2,\infty)$, and put
\[
 g(x):=\frac{\Gamma(n-x+1)\Gamma(n+x+2)}{\Gamma(n+1)\Gamma(n+2)},\qquad \mathfrak a(\tau):=(g(m\tau)-1)\,\eta\bigl(1+(\tau-1)/\delta\bigr),\qquad\tau\in[-\tfrac1{2m},2].
\]
Then $g(k)=g_k$ for integers $0\le k\le n$, $\mathfrak a(k/m)=g_k-1$ for $k\le m$, $\mathfrak a(0)=0$, $\mathfrak a=0$ on $[1+\delta,2]$, and $\|\mathfrak a^{(j)}\|_{L^\infty[-1/(2m),2]}\le C_jH(1+s)^j$ for every $j\ge0$.
\end{lemma}
\begin{proof}
Let $\varphi(\tau):=\log g(m\tau)$ and let $\psi$ be the digamma function. Then $\varphi'(\tau)=m[\psi(n+m\tau+2)-\psi(n-m\tau+1)]$. As $\psi'$ is positive and decreasing with $\psi'(y)\le1/(y-1)$, for $0\le\tau\le2$,
\[
 0\le\varphi'\le\frac{m(2m\tau+1)}{n-m\tau}\le\frac{2(4m^2+m)}n\le8s+2 .
\]
For $\tau\in[-\frac1{2m},0]$ both arguments are at least $n+1$, the same bound holds, and $e^\varphi\le1$. For $j\ge2$, $\varphi^{(j)}(\tau)=m^j[\psi^{(j-1)}(n+m\tau+2)+(-1)^j\psi^{(j-1)}(n-m\tau+1)]$ and $|\psi^{(j-1)}(y)|\le C_jy^{1-j}$ for $y\ge1$, so $|\varphi^{(j)}|\le C_jm^jn^{1-j}=C_js(m/n)^{j-2}\le C_js$. By Fa\`a di Bruno's formula $|(e^\varphi)^{(j)}|\le C_je^\varphi(1+s)^j$. On $[0,1+\delta]$, $\varphi(\tau)\le\varphi(1)+\delta\max\varphi'\le\log H+C$, so $e^\varphi\le CH$. The derivatives of the cutoff are at most $C_j\delta^{-j}=C_j(1+s)^j$, and Leibniz's rule completes the proof.
\end{proof}

Let $Z(x,y):=\sum_{k=0}^{2m}\mathfrak a(k/m)(2k+1)P_k(x)P_k(y)$. As $P$ has degree at most $m$,
\begin{equation}\label{eq:Erep}
 E(x)=\frac12\int_{-1}^1Z(x,y)P(y)\,dy .
\end{equation}

\begin{lemma}\label{lem:kernel}
Let $4\le m\le n/4$, $M:=m/(1+s)$, $N\ge4$, $x=\cos\vartheta$ and $y=\cos\phi$ with $\vartheta,\phi\in[0,\pi]$. Then
\begin{enumerate}
\item[(i)] $|Z(x,y)|\le C_NHm^2\int_0^\pi(1+M\omega)^{-N}d\chi$, where $\omega=\omega(\chi)\in[0,\pi]$ and $\cos\omega=\cos\vartheta\cos\phi+\sin\vartheta\sin\phi\cos\chi$;
\item[(ii)] $\sup_x\frac12\int|Z(x,y)|\,dy\le C_NH(1+s)^2$;
\item[(iii)] if $|x|\le1/2$ and $\rho>0$, then $\frac12\int_{|\phi-\vartheta|>\rho}|Z(x,y)|\,dy\le C_NH(1+s)^2(1+M\rho)^{-(N-2)}$; if $|x|>1/2$ and $\rho\ge\pi/12$, then $\frac12\int_{|\phi-\vartheta|>\rho}|Z(x,y)|\,dy\le C_NH(1+s)^2(1+M)^{-(N-3)}$.
\end{enumerate}
\end{lemma}
\begin{proof}
\emph{Reduction to zonal kernels.} Laplace's product formula for Legendre polynomials \citep[(18.17.6)]{dlmf} reads
\[
 P_k(\cos\vartheta)P_k(\cos\phi)=\frac1\pi\int_0^\pi P_k(\cos\omega(\chi))\,d\chi .
\]
Hence $Z(x,y)=\frac1\pi\int_0^\pi Z_0(\cos\omega(\chi))\,d\chi$ with $Z_0(\cos\omega):=\sum_{k=0}^{2m}\mathfrak a(k/m)(2k+1)P_k(\cos\omega)$.

\emph{Localization of $Z_0$.} We apply \citet[Theorem~3.5]{npw2006} on the sphere $S^2$ with $\varepsilon=1/m$. That theorem needs an even multiplier sampled at $\varepsilon(k+\frac12)$. With $v=x+\frac12$, $g(x)=\Gamma(n+\frac32-v)\Gamma(n+\frac32+v)/(\Gamma(n+1)\Gamma(n+2))$ is even in $v$. So $\mathfrak a(k/m)=\nu(\varepsilon(k+\frac12))$, where $\nu(t):=(g(m|t|-\frac12)-1)\,\eta\bigl(1+(|t|-\frac1{2m}-1)/\delta\bigr)$. The function $\nu$ is even, smooth (the cutoff equals $1$ near $t=0$) and supported in $[-3,3]$. By Lemma~\ref{lem:mult}, $\|\nu^{(j)}\|_\infty\le C_jH(1+s)^j$. The kernel in that theorem is $(4\pi)^{-1}Z_0$, and its constant is linear in $\max_{j\le N}\|\nu^{(j)}\|_\infty$ for multipliers with support in $[-3,3]$. Therefore
\[
 |Z_0(\cos\omega)|\le C_NH(1+s)^Nm^2(1+m\omega)^{-N}.
\]
Also $|Z_0|\le\sum_{k\le2m}|\mathfrak a(k/m)|(2k+1)\le CHm^2$. If $m\omega\le1+s$, then $1+M\omega\le2$; if $m\omega>1+s$, then $\frac{1+s}{1+m\omega}\le\frac{1+s}{m\omega}\le\frac2{1+M\omega}$. In both cases $|Z_0(\cos\omega)|\le C_NHm^2(1+M\omega)^{-N}$, which gives (i).

\emph{Integration in $\chi$.} Since $1-\cos\omega=1-\cos(\vartheta-\phi)+\sin\vartheta\sin\phi(1-\cos\chi)$, $\omega\ge c(|\vartheta-\phi|+\sqrt{\sin\vartheta\sin\phi}\,\chi)$ for an absolute $c>0$, and
\begin{equation}\label{eq:chi}
 \int_0^\pi(1+M\omega)^{-N}d\chi\le C_N(1+M|\vartheta-\phi|)^{-(N-1)}\min\Bigl\{1,\frac1{M\sqrt{\sin\vartheta\sin\phi}}\Bigr\}.
\end{equation}

\emph{Integration in $y$, $|x|\le1/2$.} Here $\sin\vartheta\ge\sqrt3/2$. With $dy=\sin\phi\,d\phi$, the integral of $m^2$ times \eqref{eq:chi} is at most $Cm^2/M^2=C(1+s)^2$, and restricting to $|\phi-\vartheta|>\rho$ gains the factor $(1+M\rho)^{-(N-2)}$.

\emph{Integration in $y$, $|x|>1/2$.} If $\sin\vartheta\le1/M$, bound the minimum by $1$ and $\sin\phi\le\frac1M+|\phi-\vartheta|$; the integral is at most $Cm^2/M^2$. If $\sin\vartheta>1/M$, bound the minimum by its second term and $\sqrt{\sin\phi}\le\sqrt{\sin\vartheta}+\sqrt{|\phi-\vartheta|}$; the integral is at most
\[
 \frac{Cm^2}{M\sqrt{\sin\vartheta}}\Bigl(\frac{\sqrt{\sin\vartheta}}M+M^{-3/2}\Bigr)\le\frac{Cm^2}{M^2}\bigl(1+(M\sin\vartheta)^{-1/2}\bigr)\le C(1+s)^2 .
\]
This proves (ii). For the tail, let $\rho\ge\pi/12$ and $t:=|\phi-\vartheta|$. If $M<12/\pi$, (ii) suffices because $(1+M)^{N-3}\le C_N$. If $M\ge12/\pi$, then $Mt\ge1$ on $t>\rho$, and we claim $\sin\phi\cdot\min\{\cdot\}\le\frac1M+t$. If $\sin\vartheta\le1/M$, this is the bound used above. If $\sin\vartheta>1/M$, then $\sin\phi\cdot\min\{\cdot\}\le\frac{\sqrt{\sin\phi}}{M\sqrt{\sin\vartheta}}\le\frac1M+\frac{\sqrt t}{\sqrt M}\le\frac1M+t$. The integral of $m^2(\frac1M+t)(1+Mt)^{-(N-1)}$ over $t>\rho$ is at most $C_N(1+s)^2(1+M)^{-(N-3)}$.
\end{proof}

\subsection{Pointwise localization and the variance}

\begin{lemma}\label{lem:Eloc}
For $4\le m\le n/4$, $m\ge r$ and $x\in[-1,1]$, $|E(x)|\le CH(1+s)^2\bigl(1+\frac{m|x|}{1+s}\bigr)^{-(2r-1)}$.
\end{lemma}
\begin{proof}
Use Lemma~\ref{lem:kernel} with $N=2r+3$. Since $\frac12\int P_k=\ind\{k=0\}$ and $\mathfrak a(0)=0$, $\frac12\int Z(x,y)\,dy=0$, so \eqref{eq:Erep} gives $E(x)=\frac12\int Z(x,y)(P(y)-P(x))\,dy$. At $x=0$ the claim is Lemma~\ref{lem:kernel}(ii). Let $x=\cos\vartheta\ne0$ and let $\alpha:=|\vartheta-\frac\pi2|\ge|x|$ be the angular distance to the jump.

\emph{Near part, $|\phi-\vartheta|\le\alpha/2$.} Then $y$ is on the same side of $0$ as $x$, at angular distance at least $\alpha/2$ from the jump, so $|y|\ge\alpha/\pi$ and $|x|\ge2\alpha/\pi$. By \eqref{eq:Ptail}, $|P(y)-P(x)|\le2C_r(1+m\alpha/\pi)^{-(2r-1)}$, and Lemma~\ref{lem:kernel}(ii) bounds this part by $CH(1+s)^2(1+m|x|)^{-(2r-1)}$.

\emph{Far part, $|\phi-\vartheta|>\alpha/2$.} Here $|P(y)-P(x)|\le2$. If $|x|\le\frac12$, Lemma~\ref{lem:kernel}(iii) with $N-2\ge2r-1$ gives $CH(1+s)^2(1+\frac12M|x|)^{-(2r-1)}$. If $|x|>\frac12$, then $\alpha/2\ge\pi/12$ and Lemma~\ref{lem:kernel}(iii) with $N-3=2r$ gives $CH(1+s)^2(1+M)^{-(2r-1)}$, and $M\ge M|x|$. As $M|x|=m|x|/(1+s)\le m|x|$, both parts satisfy the claim.
\end{proof}

\begin{lemma}\label{lem:mvar}
For $4\le m\le n/4$ and $m\ge r$, $\sup_{G\in\G}\int\E[a_S^2\mid Z=x]\,dG(x)\le2+CH^2(1+s)^{4+\beta}m^{-\beta}$.
\end{lemma}
\begin{proof}
\emph{Reduction.} $(n+1)b_{k,n}$ is a probability density, so $a_k^2\le(n+1)\int(f^*)^2b_{k,n}$ and, with $p=(1+x)/2$, $\E[a_S^2\mid Z=x]\le(D_n(f^*)^2)(p)$. As $|P|\le1$ and $D_n1=1$, this is at most $2+2(D_nE^2)(p)$.

\emph{Localization survives $D_n$.} The kernel $K_n(p,u)=(n+1)\sum_kb_{k,n}(p)b_{k,n}(u)$ is a mixture over $k\sim\Bin(n,p)$ of $\mathrm{Beta}(k+1,n-k+1)$ densities in $u$. We claim
\begin{equation}\label{eq:durr}
 \int_{|u-p|\ge\rho}K_n(p,u)\,du\le4e^{-n\rho^2/2},\qquad\rho>0 .
\end{equation}
Either $|k/n-p|\ge\rho/2$, of probability at most $2e^{-n\rho^2/2}$ by Hoeffding's inequality, or $|u-k/n|\ge t:=\rho/2$. The Beta law is that of the $(k+1)$-st order statistic $U_{(k+1)}$ of $n+1$ uniforms. So $\P(U_{(k+1)}>\frac kn+t)=\P(\Bin(n+1,\frac kn+t)\le k)$, where the mean exceeds $k$ by at least $(n+1)t$. Likewise $\P(U_{(k+1)}<\frac kn-t)=\P(\Bin(n+1,\frac kn-t)\ge k+1)$, where the mean is at most $k+1-(n+1)t$. Both are at most $e^{-2(n+1)t^2}\le e^{-n\rho^2/2}$ (and vanish when $\frac kn\pm t$ leaves $[0,1]$). This proves \eqref{eq:durr}. With $\rho=|x|/4$ and Lemma~\ref{lem:Eloc},
\[
 (D_nE^2)(p)\le\max_{|x'|\ge|x|/2}E(x')^2+4\|E\|_\infty^2e^{-nx^2/32}\le V(|x|),
\]
\[
 V(t):=CH^2(1+s)^4\Bigl[\Bigl(1+\frac{mt}{2(1+s)}\Bigr)^{-2(2r-1)}+e^{-nt^2/32}\Bigr],
\]
where in the maximum the bound of Lemma~\ref{lem:Eloc} is used.

\emph{Margin condition.} Let $F(t):=G([-t,t])\le F_0(t):=\min\{Lt^\beta,1\}$, with $F(1)=F_0(1)=1$. As $V$ is nonincreasing, $\int V(|x|)\,dG=V(1)+\int_0^1F\,d(-V)\le V(1)+\int_0^1F_0\,d(-V)=\int V\,dF_0$. Since $2(2r-1)>\beta$, $\int_0^\infty(1+\frac{mt}{2(1+s)})^{-2(2r-1)}\beta Lt^{\beta-1}dt=C(\frac{1+s}m)^\beta$, and $\int_0^\infty e^{-nt^2/32}\beta Lt^{\beta-1}dt=Cn^{-\beta/2}\le C(\frac{1+s}m)^\beta$ because $m^2/n=s\le(1+s)^2$.
\end{proof}

\subsection{Proof of Theorem~\ref{thm:margin}}

The bias is $\int(P-\sgn)\,dG$. Summing \eqref{eq:Ptail} over dyadic shells as in Step~2 of the proof of Theorem~\ref{thm:S}, it is at most $Cm^{-\beta}$. With Lemma~\ref{lem:mvar},
\[
 \E|\hat\theta_P-\theta(G)|\le Cm^{-\beta}+\sqrt2\,Q^{-1/2}+CH(1+s)^{2+\beta/2}m^{-\beta/2}Q^{-1/2}.
\]
Let $m=\lfloor\sqrt{n\log Q}/4\rfloor$ and $\log2\le\log Q\le n$. Then $m\le n/4$ and $s\le\frac1{16}\log Q$, and for $n\ge n_0$ also $m\ge\max\{4,r\}$ and $m\ge\frac18\sqrt{n\log Q}$. Moreover $\log H\le\frac{m(m+1)}{n-m}\le\frac43(s+\frac mn)\le\frac1{12}\log Q+\frac13$, so that
\[
 H(1+s)^{2+\beta/2}\le CQ^{1/12}(1+\log Q)^{2+\beta/2}\le CQ^{1/8}.
\]
It remains to bound the last term of the risk bound, for which there are two cases.

\emph{Case $Q\ge n^\beta$.} Here $m^{\beta/2}\le(n\log Q)^{\beta/4}\le Q^{1/4}(\log Q)^{\beta/4}$. The last term is therefore at most $CQ^{1/8+1/4-1/2}(\log Q)^{\beta/4}\,m^{-\beta}\le Cm^{-\beta}$.

\emph{Case $Q<n^\beta$.} Here $m^{-\beta/2}\le C(n\log Q)^{-\beta/4}\le Cn^{-\beta/4}\le CQ^{-1/4}$. The last term is therefore at most $CQ^{1/8-1/4-1/2}\le CQ^{-1/2}$.

In both cases the risk is at most $C(m^{-\beta}+Q^{-1/2})$, which is the first claim. For $Q>e^n$ put $Q':=\lfloor e^n\rfloor$. Then $Q'\ge e^n/2$ and $\log Q'\ge n/2$, and the first claim for $Q'$ questions gives a risk of at most $C\max\{e^{-n/2},n^{-\beta}\}\le Cn^{-\beta}$. \qed

\begin{remark}
(i) By the uniqueness of Bernstein coefficients, $a$ is the only vector with $\E[a_S\mid Z=x]=P(x)$, so $\hat\theta_P$ is the member of the family (62) of \citet{anchor} attached to $P$. The result therefore concerns their estimator and not a modification of it. What is new is the variance analysis of Lemmas~\ref{lem:Eloc} and~\ref{lem:mvar}. (ii) Lemma~\ref{lem:mvar} is loose in absolute terms. The Jensen step ignores the contraction of $T_n^*$ and pays $H^2$ where $H$ would be natural. For $s=16$, $r=1$, $\beta=\frac12$ and $L=1$ we computed the left-hand side numerically as about $32$, $19$ and $12$ for $n=256$, $1024$ and $4096$. For $r=2$, $\beta=1$ and the same $s$ and $L$ it is at most $1.11$ for the first two of these $n$. The factor $H^2$ alone is of order $10^{14}$ for $s=16$. The slack affects the constants and not the rate.
\end{remark}

\section{Polynomials with Bernstein coefficients at most of order \texorpdfstring{$\kappa_{d,n}$}{kappa}}\label{app:F}

For a polynomial $P$ of degree at most $n$ let $a(P)\in\R^{n+1}$ be the unique vector such that
\[
 \sum_{k=0}^na_k(P)\,b_{k,n}\bigl(\tfrac{1+z}2\bigr)=P(z),\qquad\text{and let}\quad\hat\theta_P:=\frac1Q\sum_{j=1}^Qa_{S_j}(P).
\]
\citet[Section~6.3]{anchor} note that the upper half of their spectral formula would follow from polynomials of degree at most $d$ with two properties: the bias is at most of order $d^{-\beta}$, and the stability cost $\sup_{G\in\G}\Var_G(a_S(P))^{1/2}$ is at most of order $\kappa_{d,n}$. Their bound on the Bernstein coefficients gives the larger factor $\sqrt{n+1}\,\kappa_{d,n}$. Such polynomials exist, and the bound holds even for the supremum norm of the Bernstein coefficients $a_k(P)$.

\begin{proposition}\label{prop:stab}
Let $\beta>0$, $L\ge1$ and let $r$ be an integer with $2r-1>\beta$. For all $1\le d\le n$ there is a polynomial $p_d$ of degree at most $d$ with $|p_d|\le1$ on $[-1,1]$,
\[
 \sup_{G\in\G}\int|p_d-\sgn|\,dG\le C_{\beta,L,r}\,d^{-\beta}\qquad\text{and}\qquad\max_{0\le k\le n}|a_k(p_d)|\le5067\,\kappa_{d,n} .
\]
Consequently $\Rabs_{Q,n}\le C\,\Psi_\beta(Q,n)$ for all $n,Q\ge1$, with $C$ depending only on $(\beta,L)$ and $\Psi_\beta$ as in Section~\ref{app:A:conj}.
\end{proposition}

By Theorem~\ref{thm:main} and the first claim of Corollary~\ref{cor:conj}, the last bound is not sharp just above $Q=n^\beta$. The proof bounds $Q\Var(\hat\theta_P)$ by $\max_ka_k(P)^2$. In the regime of Corollary~\ref{cor:conj}, and for the polynomial of Theorem~\ref{thm:margin}, Lemma~\ref{lem:mvar} bounds the same quantity by $2+o(1)$ uniformly over $\G$, whereas $\kappa_{m,n}\to\infty$.

\paragraph{Relation to prior work.} Multiplier estimates through nonnegative Ces\`aro kernels and summation by parts are the technique of \citet[Lemma~7]{leekennedy2026}; the tool itself is classical \citep[see][]{butzer1972,gasper1977}. The Bernstein coefficients $a_k$ of a Legendre polynomial are Hahn polynomials in $k$. Classical bounds by their endpoint values cover only degrees up to order $\sqrt n$ \citep{dette1995}, but we need higher ones. The new part is the control of the third differences of the spectral multiplier $\lambda_{k,n}^{-1}\eta(k/m)$, with $\eta$ from Lemma~\ref{lem:eta} and $m=\lfloor d/12\rfloor$, together with the exponential gap in Lemma~\ref{lem:gdiff}. This gap absorbs all polynomial factors. \citet[Lemma~A.1]{zwc2026} and the triangle inequality give for $\PJ m$ the bound $O(\log d)\,\kappa_{3m,n}$. When $d=O(\sqrt n)$ it loses a factor $\log d$, which Proposition~\ref{prop:stab} removes.

\begin{lemma}\label{lem:eta}
Let $\eta(t):=1$ for $t\le1$, $\eta(t):=0$ for $t\ge2$, and $\eta(1+x):=1-35x^4+84x^5-70x^6+20x^7$ for $0<x<1$. Then $\eta\in C^3(\R)$, $0\le\eta\le1$, and the forward differences of $k\mapsto\eta(k/m)$ satisfy $|\Delta^i\eta(k/m)|\le M_im^{-i}$ with $M_0=1$, $M_1=35/16$, $M_2=\frac{84\sqrt5}{25}<7.52$ and $M_3=52.5$.
\end{lemma}
\begin{proof}
With $\varsigma:=x(1-x)\in[0,\frac14]$, $\eta'(1+x)=-140\varsigma^3$, $\eta''(1+x)=-420\varsigma^2(1-2x)$ and $\eta'''(1+x)=-840\varsigma(1-5\varsigma)$. All three vanish at $x\in\{0,1\}$. The maximal moduli of $\eta'$, $\eta''$ and $\eta'''$ are attained at $\varsigma=\frac14$, $\varsigma=\frac15$ (where $|1-2x|=5^{-1/2}$) and $\varsigma=\frac14$, respectively. At the interior critical point $\varsigma=\frac1{10}$ we only have $|\eta'''|=42$. A difference of order $i$ is an $i$-fold integral of $\eta^{(i)}$ over a cube of side $1/m$.
\end{proof}

\begin{lemma}\label{lem:gdiff}
Let $24\le d\le n$, $m:=\lfloor d/12\rfloor$ and $g_k:=\lambda_{k,n}^{-1}=\kappa_{k,n}^2$. For $0\le k\le2m$,
\[
 |\Delta g_k|\le\tfrac{3(2m+1)}ng_{2m+2},\quad
 |\Delta^2g_k|\le\Bigl(\tfrac{9(2m+2)^2}{n^2}+\tfrac6n\Bigr)g_{2m+2},
\]
\[
 |\Delta^3g_k|\le\Bigl(\tfrac{27(2m+3)^3}{n^3}+\tfrac{54(2m+3)+18}{n^2}\Bigr)g_{2m+2},
\]
and $g_{2m+2}\le\kappa_{d,n}\,e^{-d^2/(8n)}$.
\end{lemma}
\begin{proof}
Here $m\ge2$, $2m+2\le d/4$ and $2m+3\le\frac7{24}d$. Let $\rho_k:=\frac{2k+2}{n-k}$, so $g_{k+1}=(1+\rho_k)g_k$ and $g_k$ increases. If $k\le2m+2$, then $n-k\ge\frac34n$ and $\rho_k\le\frac{3(k+1)}n$. As $n\ge24$,
\[
 0<\Delta\rho_k=\tfrac{2(n+1)}{(n-k)(n-k-1)}\le\tfrac6n\ \ (k\le2m+1),\qquad 0<\Delta^2\rho_k=\tfrac{4(n+1)}{(n-k)(n-k-1)(n-k-2)}\le\tfrac{18}{n^2}\ \ (k\le2m).
\]
Now
\begin{align*}
 \Delta g_k&=\rho_kg_k,\qquad \Delta^2g_k=(\rho_{k+1}\rho_k+\Delta\rho_k)g_k,\\
 \Delta^3g_k&=\rho_{k+2}\Delta^2g_k+2(\Delta\rho_{k+1})\Delta g_k+(\Delta^2\rho_k)g_k,
\end{align*}
which gives the three bounds. For the gap, $\log(1+t)\le t$ and $n-k\ge\frac23n$ give $\log g_{2m+2}\le\frac3{2n}(2m+2)(2m+3)\le\frac7{64}\frac{d^2}n$, while \eqref{eq:lam} gives $\log\kappa_{d,n}\ge\frac{d(d+1)}{4(n+1)}\ge0.24\frac{d^2}n$ for $n\ge24$. The difference is at most $-\frac{d^2}{8n}$.
\end{proof}

\begin{lemma}[\citealp{leekennedy2026}, proof of Lemma~7]\label{lem:C2}
For $j\ge0$ and $u,v\in[0,1]$,
\[
 H_j(u,v):=\sum_{k=0}^j\tbinom{j-k+2}2L_k(u)L_k(v)\ge0\qquad\text{and}\qquad\int_0^1H_j(u,v)\,dv=\tbinom{j+2}2 .
\]
\end{lemma}
\begin{proof}
The positivity is attributed there to Szeg\H{o}; we give a self-contained proof. \emph{One variable.} We show that $h_j(x):=\sum_{k\le j}\binom{j-k+2}2(2k+1)P_k(x)\ge0$ for $x=\cos\omega$ with $0<\omega<\pi$; the endpoints follow by continuity. The generating function $\sum_kP_k(x)w^k=(1-2xw+w^2)^{-1/2}$ gives
$\sum_k(2k+1)P_k(x)w^k=(1-w^2)(1-2xw+w^2)^{-3/2}$, so for $|w|<1$
\[
 \sum_{j\ge0}h_j(x)w^j=\frac{1-w^2}{(1-w)^3(1-2xw+w^2)^{3/2}}=\frac{1+w}{(1-w)(1-2xw+w^2)}\cdot\frac1{(1-w)(1-2xw+w^2)^{1/2}} .
\]
The first factor has the coefficients $\sin^2(\frac{(j+1)\omega}2)/\sin^2(\frac\omega2)\ge0$, which are $j+1$ times the Fej\'er kernels. The second has the coefficients $\sum_{k\le j}P_k(\cos\omega)$, which are nonnegative as well \citep{fejer1970}. Indeed, the Mehler--Dirichlet formula (\citealp[(18.10.2)]{dlmf} at $\pi-\omega$) reads $P_k(\cos\omega)=\frac{\sqrt2}\pi\int_\omega^\pi\frac{\sin((k+1/2)\phi)}{\sqrt{\cos\omega-\cos\phi}}\,d\phi$. Moreover, $\sum_{k\le j}\sin((k+\frac12)\phi)=\sin^2(\frac{(j+1)\phi}2)/\sin(\frac\phi2)\ge0$. Hence $h_j\ge0$.

\emph{Two variables.} Let $2u-1=\cos\vartheta$ and $2v-1=\cos\phi$. By Laplace's product formula \citep[(18.17.6)]{dlmf}, $L_k(u)L_k(v)=(2k+1)P_k(\cos\vartheta)P_k(\cos\phi)=\frac{2k+1}\pi\int_0^\pi P_k(\cos\vartheta\cos\phi+\sin\vartheta\sin\phi\cos\chi)\,d\chi$. So $H_j(u,v)$ is an average of values of $h_j$. The integral is the $k=0$ term, since $\int_0^1L_k=\ind\{k=0\}$.
\end{proof}

\begin{proof}[Proof of Proposition~\ref{prop:stab}]
\emph{Small $d$.} If $d<24r$, take $p_d:=0$. The bias is $1\le(24r)^\beta d^{-\beta}$.

\emph{Bias.} If $d\ge24r$, let $m:=\lfloor d/12\rfloor$, so $m\ge2r$ and $m\ge d/18$. Let $p_d:=\PJ m$ from Lemma~\ref{lem:jackson}; we write $P$ for $p_d$ below. The dyadic summation in Step~2 of the proof of Theorem~\ref{thm:S} gives a bias of at most $Cm^{-\beta}\le C18^\beta d^{-\beta}$.

\emph{Reduction to $D_n^{-1}$.} With the notation of Appendix~\ref{app:E}, $a(P)=T_n^*D_n^{-1}P$. Each value of $T_n^*f$ is an average of $f$ against a Beta density, so $\max_k|a_k(P)|\le\|D_n^{-1}P\|_\infty$.

\emph{Summation by parts.} Let $\gamma_k:=g_k\eta(k/m)$, which equals $g_k$ for $k\le m$ and $0$ for $k\ge2m$. All indices up to $2m+3\le n$ are admissible. As $P$ has degree at most $m$, $D_n^{-1}P=\sum_{k<2m}\gamma_k\langle P,L_k\rangle L_k$. Three summations by parts, whose boundary terms vanish because $\gamma_{2m}=\gamma_{2m+1}=\gamma_{2m+2}=0$, give
\[
 (D_n^{-1}P)(u)=-\sum_{j=0}^{2m-1}\Delta^3\gamma_j\int_0^1H_j(u,v)P(v)\,dv ,
\]
and Lemma~\ref{lem:C2} and $|P|\le1$ give $\|D_n^{-1}P\|_\infty\le\sum_{j=0}^{2m}\binom{j+2}2|\Delta^3\gamma_j|$.

\emph{Third differences.} By Leibniz's rule for differences,
\[
 \Delta^3\gamma_j=g_j\Delta^3\eta_j+3\,\Delta g_j\,\Delta^2\eta_{j+1}+3\,\Delta^2g_j\,\Delta\eta_{j+2}+\Delta^3g_j\,\eta_{j+3},\qquad\eta_k:=\eta(k/m).
\]
Put $s:=m^2/n$. As $m\ge2$, $2m+1\le\frac52m$, $2m+2\le3m$, $2m+3\le\frac72m$ and $n^{-2}=s^2m^{-4}\le\frac12s^2m^{-3}$. Lemmas~\ref{lem:eta} and~\ref{lem:gdiff} bound the four terms, in units of $m^{-3}g_{2m+2}$, by $52.5$, $169.2s$, $531.5625s^2+39.375s$ and $1157.625s^3+198s^2$. Their sum is at most $1158(1+s)^3$. Since $\sum_{j\le2m}\binom{j+2}2=\binom{2m+3}3\le4.375m^3$,
\[
 \|D_n^{-1}P\|_\infty\le5067(1+s)^3g_{2m+2}\le5067\Bigl(1+\frac{d^2}{144n}\Bigr)^3e^{-d^2/(8n)}\kappa_{d,n}\le5067\,\kappa_{d,n},
\]
because $s\le\frac{d^2}{144n}$ and $(1+\frac x{144})^3\le e^{x/48}\le e^{x/8}$.

\emph{Risk.} $\E|\hat\theta_{p_d}-\theta(G)|\le\int|p_d-\sgn|\,dG+Q^{-1/2}\max_k|a_k(p_d)|$; minimize over $d$, with $r=r(\beta)$ from \eqref{eq:rbeta}.
\end{proof}

\begin{remark}
The constant $5067$ comes from the triangle inequality. Let $B:=\sum_{j\le2m}\binom{j+2}2|\Delta^3\gamma_j|$. Exact rational arithmetic, with rational upper bounds for the final ratio, gives $B/\kappa_{d,n}\le10.62$ for all $24\le d\le n\le1000$. The maximum is at $(n,d)=(1000,36)$. The ratio is at most $17.39$ at $(10^6,1200)$ and at most $34.69$ at $(10^8,1200)$. If $m\to\infty$ and $d=o(\sqrt n)$, it tends to $\int_1^2\frac{t^2}2|\eta'''(t)|\,dt\approx34.95$.
\end{remark}

\section{Weighted votes with several models and more than two possible answers}\label{app:G}

This section extends the upper bound to the limiting accuracy of a weighted plurality vote. For a fixed weight vector the rate is the one of Theorem~\ref{thm:main}. For the choice of a weight vector and a fixed number of models it is the same up to a factor $\sqrt{\log(enQ)}$ in the term $Q^{-1/2}$. This needs a margin condition that is uniform over the candidate weights.

\subsection{Setting}\label{app:G:set}
There are $H+1\ge2$ possible answers and $J\ge1$ models. A question $q\sim\mathcal D$ has a known correct answer and a list of wrong answers $a\in\{1,\dots,H\}$ that is fixed before the rounds are observed, as in multiple choice. If a question has fewer wrong answers, $a$ ranges over those on its list. If it has none, $M(w):=+\infty$ and every product over $a$ below is $1$. In each round $t=1,\dots,n$ every model $i$ gives one answer $Y_{i,t}$. Given $q$ the rounds are i.i.d.; the answers of different models in one round may depend on each other. For $w\in\Delta_J$, the unit simplex, let
\begin{gather*}
 \zeta_{a,t}(w):=\sum_iw_i\bigl(\ind\{Y_{i,t}\text{ correct}\}-\ind\{Y_{i,t}=a\}\bigr)\in[-1,1],\\
 z_a(w):=\E[\zeta_{a,t}(w)\mid q],\qquad M(w):=\min_az_a(w).
\end{gather*}
The weighted plurality vote with $n\to\infty$ is correct on $q$ if $M(w)>0$, so its limiting accuracy is $\Acc(w):=\P(M(w)>0)$. Ties count as errors and have probability $0$ under the margin condition. We say that $w$ satisfies the margin condition if
\begin{equation}\label{eq:G:margin}
 \P\bigl(|M(w)|\le t\bigr)\le Lt^\beta\qquad(0<t\le1),\qquad\beta>0,\ L\ge1 .
\end{equation}
It constrains only the closest wrong answer. With $HL$ in place of $L$ it follows from the pairwise conditions $\P(|z_a(w)|\le t)\le Lt^\beta$. The data are $Q$ i.i.d.\ questions with $n$ rounds each. Our procedures use only the answers and their labels, whereas the lower bound below also covers rules that look at the questions. For $H=1$, $J=1$ the sequence $(\zeta_{1,t})_{t\le n}$ carries the binomial count of Appendix~\ref{app:A}, and $2\Acc(w)-1=\theta(G)$.

\subsection{The estimator for one weight vector}\label{app:G:est}
Let $n\ge\max\{10,2H\}$, $1\le Q\le e^n$, let $r$ be an integer with $2r-1>\beta$, and set
\[
 c_1:=\tfrac32,\quad c_2:=\tfrac1{8H},\quad Q_0:=e^{r/c_2}=e^{8Hr},\quad \delta:=\sqrt{c_1\log Q/n},\quad d:=\lceil c_2\log Q\rceil .
\]
If $Q<Q_0$ put $\hat A(w):=0$. Otherwise split the $n$ rounds of each question into a first block of $n':=\lfloor n/2\rfloor$ rounds and $H$ further blocks $B_1,\dots,B_H$ of $b:=\lfloor(n-n')/H\rfloor$ rounds.
\begin{enumerate}
\item \emph{Localize.} Let $\hat z_a$ be the mean of $\zeta_{a,t}(w)$ over the first block and $\Win_a:=\{|\hat z_a|\le2\delta\}$.
\item \emph{Polynomial.} With $\PJ d(x)=\sum_ka_kx^k$ from Lemma~\ref{lem:jackson}, let
\[
 U_a:=\tfrac12\Bigl(1+\sum_{k\le d}a_k(4\delta)^{-k}\,e_k\bigl((\zeta_{a,t}(w))_{t\in B_a}\bigr)/\tbinom bk\Bigr).
\]
\item \emph{Combine.} $T(w):=\prod_{a}\bigl(\ind_{\Win_a}U_a+\ind_{\Win_a^c}\ind\{\hat z_a>0\}\bigr)$, and $\hat A(w)$ is the mean of $T(w)$ over the $Q$ questions.
\end{enumerate}
Since $(n-n')/H\ge n/(2H)\ge1$ and $\lfloor x\rfloor\ge x/2$ for $x\ge1$, $b\ge n/(4H)$. As $c_2\log Q\ge r\ge1$ and $\log Q\le n$, $r\le d\le2c_2\log Q=\log Q/(4H)\le b$. So the estimator is well defined, and
$\E[U_a\mid q]=p_a:=\frac12(1+\PJ d(z_a/(4\delta)))$. It uses $n,Q,r,H$ and $w$, not $\beta$ or $L$.

\begin{theorem}[fixed weights]\label{thm:G1}
Let $H,J\ge1$, $\beta>0$, $L\ge1$ and $2r-1>\beta$. There is $C=C(H,\beta,L,r)$ such that for $n\ge\max\{10,2H\}$, $1\le Q\le e^n$ and every $w$ with \eqref{eq:G:margin},
\[
 \E|\hat A(w)-\Acc(w)|\le C\max\{Q^{-1/2},(n\log(eQ))^{-\beta/2}\}.
\]
More precisely, for $Q\ge Q_0$ let $\gamma:=c_2[2\log(1+\sqrt2)+\log(25/24)]$, so that $H\gamma\le0.22545$. Then
\begin{align}
 |\E\hat A(w)-\Acc(w)|&\le HL\Bigl(1+\frac{C_r2^{\beta-1}}{1-2^{-(2r-1-\beta)}}\Bigr)(39.2H)^\beta(n\log Q)^{-\beta/2}+8\cdot17.8^H\,Q^{-1.12},\label{eq:G:bias}\\
 \E T(w)^2&\le V_H:=1+2\cdot17.8^H+8.9^HL(4\delta)^\beta Q^{H\gamma}.\label{eq:G:var}
\end{align}
\end{theorem}

If only the first $\min\{Q,\lfloor e^n\rfloor\}$ questions are used, and $\hat A:=0$ for $n<\max\{10,2H\}$, the bound holds for all $n,Q\ge1$ with $\log(eQ)$ replaced by $\min\{\log(eQ),n\}$, as in Corollary~\ref{cor:adapt}.

\subsection{Proof of Theorem~\ref{thm:G1}}
If $Q<Q_0$ the risk is at most $1\le e^{4Hr}Q^{-1/2}$. Let $Q\ge Q_0$. Fix $q$ until the last step and write $z_a,M$ for $z_a(w),M(w)$. Let $y_a:=z_a^2/(16\delta^2)$, and call $a$ \emph{near} if $y_a\le1$ and \emph{far} otherwise. By \eqref{eq:G:margin}, $M\ne0$ almost surely.

\emph{Step 1 (one factor).} Lemma~\ref{lem:ustat} holds for i.i.d.\ variables in $[-1,1]$ with mean $z$: in its proof $\E[\prod_A\zeta\prod_B\zeta]=(\E\zeta^2)^{|A\cap B|}z^{|A\triangle B|}\le z^{2(k-|A\cap B|)}$, since $|A\triangle B|=2(k-|A\cap B|)$ is even. Hence \eqref{eq:star} holds for the polynomial part of $U_a$ with $d,b$ in place of $K,N$. Here $d/(16b\delta^2)\le\frac{\log Q}{4H}\cdot\frac{4H}n\cdot\frac n{24\log Q}=\frac1{24}$. As in Step~1 of the proof of Theorem~\ref{thm:S}, with $\lambda(\rho)\le(1+\sqrt2)\rho$ for $\rho\ge1$,
\begin{equation*}
 \|U_a\|_{L^2(\cdot\mid q)}^2\le\beta_a^2:=8.9\,Q^\gamma\max\{1,y_a\}^{2c_2\log Q},
\end{equation*}
because $(\frac{1+\sqrt2}2)^2(1+\sqrt2)^2\cdot\frac{25}{24}\le8.9$, and $\frac12(1+x)\le\max\{1,x\}$. In particular $\beta_a\ge1$ and $|p_a|\le\beta_a$.

By Hoeffding's inequality and $n'\ge0.45n$, the first of the following bounds holds for far $a$ and the second for every $a$ with $z_a\ne0$:
\begin{equation}\label{eq:G:loc}
 \P(\Win_a\mid q)\le2Q^{-1.35y_a},\qquad\P(\Win_a^c,\ \sgn\hat z_a\ne\sgn z_a\mid q)\le2Q^{-1.35}.
\end{equation}

\emph{Step 2 (products).} For $S\subseteq\{1,\dots,H\}$ let $E_S$ be the event that $\Win_a$ holds exactly for $a\in S$ and $\hat z_a>0$ for all $a\notin S$. These events are disjoint, they depend on the first block only, and $T=0$ off their union. The blocks are independent given $q$, so
\begin{equation}\label{eq:G:exp}
 \E[T\mid q]=\sum_S\P(E_S\mid q)\prod_{a\in S}p_a,\qquad \E[T^2\mid q]=\sum_S\P(E_S\mid q)\prod_{a\in S}\E[U_a^2\mid q].
\end{equation}
Suppose that $S$ contains a far index, and let $F\ne\emptyset$ be its set of far indices. The events $\Win_a$, $a\in F$, need not be independent. Still, the probability of their intersection is at most the smallest of their probabilities, hence at most the geometric mean of the bounds in \eqref{eq:G:loc}. So
\begin{align}
 \P(E_S\mid q)\prod_{a\in S}\beta_a^2&\le2\,(8.9\,Q^\gamma)^{|S|}\prod_{a\in F}\exp\Bigl(\log Q\Bigl[-\frac{1.35}{|F|}y_a+2c_2\log y_a\Bigr]\Bigr)\notag\\
 &\le2\cdot8.9^H\,Q^{H\gamma-1.35}\le2\cdot8.9^H\,Q^{-1.12},\label{eq:G:far}
\end{align}
because $1.35/|F|\ge1.35/H>2c_2$, so that each bracket is decreasing on $y_a\ge1$ and is at most $-1.35/|F|$.

\emph{Step 3 (second moment).} The sets $S$ that contain a far index contribute at most $2^H\cdot2\cdot8.9^HQ^{-1.12}\le2\cdot17.8^H$ to $\E[T^2\mid q]$. The set $S=\emptyset$ contributes at most $1$. Let $S\neq\emptyset$ have near indices only.
If $|M|\le4\delta$, these sets contribute at most $(8.9Q^\gamma)^H$ in total, as the $E_S$ are disjoint.
If $M>4\delta$, there are no near indices, and no such $S$.
If $M<-4\delta$, the index $a^*$ with $z_{a^*}=M$ is far, so $a^*\notin S$, and $E_S$ requires $\hat z_{a^*}>2\delta$. By \eqref{eq:G:loc} the contribution of $S$ is at most $2Q^{-1.35}(8.9Q^\gamma)^{H}\le2\cdot8.9^HQ^{-1.12}$.
Every nonempty $S$ is of one of these two types, so for $|M|>4\delta$ we have $\E[T^2\mid q]\le1+2\cdot17.8^H$. Integrating over $q$ with \eqref{eq:G:margin} (which is trivial for $4\delta>1$, since $L\ge1$) gives \eqref{eq:G:var}.

\emph{Step 4 (bias).} Let $\chi:=\ind\{M>0\}$ and let $E_-$ be the event that $\Win_a^c$ and $\hat z_a<0$ for some $a$; it is the complement of $\bigcup_SE_S$. By \eqref{eq:G:exp},
\[
 \E[T\mid q]-\chi=\sum_S\P(E_S\mid q)\Bigl(\prod_{a\in S}p_a-\chi\Bigr)-\P(E_-\mid q)\,\chi .
\]
\emph{Sets with a far index.} By \eqref{eq:G:far} and $\beta_a\ge1$, each contributes at most $2\,\P(E_S\mid q)\prod_S\beta_a^2\le4\cdot8.9^HQ^{-1.12}$ in absolute value.
\emph{The event $E_-$.} If $\chi=1$ all $z_a>0$, so by \eqref{eq:G:loc} its probability is at most $2HQ^{-1.35}$.
\emph{Sets with near indices only, including $\emptyset$.} Then $p_a\in[0,1]$ for $a\in S$. By \eqref{eq:jacktail}, with $h:=4\delta/d$,
\[
 |p_a-\ind\{z_a>0\}|\le e(|z_a|),\qquad e(x):=\min\{1,\tfrac12C_r(1+x/h)^{-(2r-1)}\}.
\]
If $M>0$, then $z_a\ge M$ for all $a$ and $|\prod_Sp_a-1|\le\sum_{a\in S}e(z_a)\le H\,e(M)\,\ind\{M\le4\delta\}$. The indicator is justified because $S\ne\emptyset$ needs a near index.
If $M<0$ and $a^*\in S$, then $\prod_Sp_a\le p_{a^*}\le e(|M|)$ and $|M|\le4\delta$.
If $M<0$ and $a^*\notin S$, then $E_S$ requires $\hat z_{a^*}>2\delta$; the total over these disjoint events is at most $2Q^{-1.35}$.

Altogether $|\E[T\mid q]-\chi|\le H\,e(|M|)\ind\{|M|\le4\delta\}+(4\cdot17.8^H+2H+2)Q^{-1.12}$, and $2H+2\le4\cdot17.8^H$. It remains to integrate the first term. On $|M|\le h$ the integrand $e$ is at most $1$ and the mass at most $Lh^\beta$. On $2^ih<|M|\le2^{i+1}h$ it is at most $\frac12C_r2^{-i(2r-1)}$ and the mass at most $L2^{(i+1)\beta}h^\beta$. Summation gives $L(1+C_r2^{\beta-1}/(1-2^{-(2r-1-\beta)}))h^\beta$, and $h\le4\sqrt{c_1}\,c_2^{-1}(n\log Q)^{-1/2}\le39.2H(n\log Q)^{-1/2}$. This is \eqref{eq:G:bias}.

\emph{Step 5 (rate).} The $Q$ questions are independent, so
$\E|\hat A-\E\hat A|\le(V_H/Q)^{1/2}\le(1+2\cdot17.8^H)^{1/2}Q^{-1/2}+V$ with $V:=(8.9^HL)^{1/2}(4\delta)^{\beta/2}Q^{-(1-H\gamma)/2}$. With $\eta:=(\frac12-H\gamma)/2\ge0.137$, the last part of Step~3 in the proof of Theorem~\ref{thm:S} gives $V\le C\max\{Q^{-1/2},(n\log Q)^{-\beta/2}\}$. Finally $\log(eQ)\le\frac98\log Q$ for $Q\ge Q_0$. \qed

\subsection{Choosing the weights}\label{app:G:erm}
Let $\mathcal V\subseteq\Delta_J$ be a set of candidate weights such that \eqref{eq:G:margin} holds for every $w\in\mathcal V$ with the same $(\beta,L)$. Let $n\ge\max\{10,2H\}$ and $Q\le e^n$. Put $\varepsilon:=(n\log(eQ))^{-1/2}\le1$ and let $\mathcal V_\varepsilon\subseteq\mathcal V$ be a maximal subset whose points have pairwise $\ell_1$-distance larger than $\varepsilon$. For $w\in\mathcal V_\varepsilon$ split the questions into $m:=\lceil8\log(|\mathcal V_\varepsilon|\sqrt Q)\rceil\vee1$ groups of $\lfloor Q/m\rfloor$ questions. Let $\tilde A(w)$ be the median over the groups of the group means of $T(w)$, where $T(w)$ is computed with $\delta$ and $d$ for the full number $Q$ of questions. If $Q<\max\{Q_0,m\}$ let $\hat w$ be any fixed element of $\mathcal V_\varepsilon$; otherwise $\hat w\in\arg\max_{w\in\mathcal V_\varepsilon}\tilde A(w)$. The regret of $\hat w$ is $\sup_{w\in\mathcal V}\Acc(w)-\Acc(\hat w)$.

\begin{theorem}[selected weights]\label{thm:G2}
Let $2r-1>\beta$. There is $C=C(H,\beta,L,r)$ such that, for all such $n$, $Q$, $J$ and $\mathcal V$,
\[
 \sup_{w\in\mathcal V}\Acc(w)-\E\Acc(\hat w)\le C\sqrt J\,\Bigl\{(n\log(eQ))^{-\beta/2}+\sqrt{\log(enQ)/Q}\Bigr\}.
\]
In particular the bound is $2C\sqrt J\,(n\log(eQ))^{-\beta/2}$ as soon as $Q\ge(n\log(eQ))^\beta\log(enQ)$, that is, for $Q\ge n^\beta$ up to logarithmic factors.
\end{theorem}
For $Q>e^n$ one uses the first $\lfloor e^n\rfloor$ questions. Since $\sqrt{n e^{-n}}\le C_\beta n^{-\beta}$, the expected regret is then at most $C\sqrt J\,n^{-\beta}$.
\begin{proof}
\emph{Size of the net.} $\Delta_J$ lies in an $\ell_1$-ball of radius less than $2$ in a $(J-1)$-dimensional affine space, so comparing volumes gives $|\mathcal V_\varepsilon|\le(1+4/\varepsilon)^{J-1}\le(5/\varepsilon)^{J-1}$. Hence $m\le C J\log(enQ)$ with a universal $C$.

\emph{Net error.} By maximality every $w\in\mathcal V$ has some $w'\in\mathcal V_\varepsilon$ with $\|w-w'\|_1\le\varepsilon$. For each $q$ and $a$, $|z_a(w)-z_a(w')|\le\|w-w'\|_1$, so $|M(w)-M(w')|\le\varepsilon$ on every question with at least one wrong answer. The other questions are answered correctly by both. If $M(w)>0\ge M(w')$ then $0<M(w)\le\varepsilon$, so $\Acc(w)-\Acc(w')\le L\varepsilon^\beta=L(n\log(eQ))^{-\beta/2}$.

\emph{Trivial cases.} If $Q<Q_0$, the regret is at most $1\le e^{4Hr}Q^{-1/2}$. If $Q<m$, it is at most $1\le\sqrt{m/Q}\le C\sqrt{J\log(enQ)/Q}$.

\emph{Deviation.} Let $Q\ge\max\{Q_0,m\}$. Each group has at least $Q/(2m)$ questions, so by \eqref{eq:G:var} and Chebyshev's inequality each group mean is within $2(2mV_H/Q)^{1/2}$ of $\E T(w)$ with probability at least $3/4$. The median fails to be within this distance only if at least half of the $m$ independent groups fail, which has probability at most $e^{-m/8}$ by Hoeffding's inequality. By the union bound and the choice of $m$, with probability at least $1-Q^{-1/2}$,
\[
 \max_{w\in\mathcal V_\varepsilon}|\tilde A(w)-\E T(w)|\le2(2mV_H/Q)^{1/2}.
\]
On this event the regret of $\hat w$ is at most $L\varepsilon^\beta+2\max_w|\E T(w)-\Acc(w)|+4(2mV_H/Q)^{1/2}$. Off this event the regret is at most $1$, which adds $Q^{-1/2}$. The bias is bounded by \eqref{eq:G:bias}.

\emph{Rate.} We have $(mV_H/Q)^{1/2}\le C(m/Q)^{1/2}+m^{1/2}V$ with $V$ as in Step~5 above, and $m\le CJ\log(enQ)$. If $Q\ge n^\beta$, then $\log(enQ)\le(1+\frac1\beta)\log(eQ)$ and
\[
 m^{1/2}V\le C\sqrt J\,(n\log Q)^{-\beta/2}\,(\log(eQ))^{1/2}(\log Q)^{3\beta/4}Q^{-\eta}\le C\sqrt J\,(n\log Q)^{-\beta/2}.
\]
If $Q<n^\beta$, then $V\le C Q^{-1/2}$ and $m^{1/2}V\le C(m/Q)^{1/2}$. Replacing $\log Q$ by $\log(eQ)$ costs a constant.
\end{proof}

\begin{remark}\label{rem:G:compare}
(i) The procedure does not use $\beta$ or $L$ beyond the choice of $r$. With $r=r(\bar\beta)$ it therefore attains the rate for every $\beta\le\bar\beta$, with a constant that may depend on $\beta$. (ii) The rounds of one question are reused for all $w$, and the answers of the models within a round may be dependent. (iii) The condition is imposed on all of $\mathcal V$ and is two-sided. The buffered empirical risk minimization of \citet[Theorem~2.2]{anchor} needs only a one-sided margin at the best weight vector, for models that answer independently. When the best weight vector lies in $\mathcal V$ our margin condition implies theirs, so it is the stronger one. In return, for a fixed number of models, the term with the exponent $\beta/2$ improves from $(\log(\cdot)/n)^{\beta/2}$ to $(n\log(eQ))^{-\beta/2}$. The other term contains $\log(enQ)$ where theirs has $\log(eQ)$; this matters only if $Q$ is smaller than every power of $n$. (iv) The constants, and the value $Q_0=e^{8Hr}$ below which the estimator is $0$, grow exponentially with $H$. The result concerns the rate for a fixed number $H$ of wrong answers.
\end{remark}

\begin{remark}\label{rem:G:segment}
If $\beta>1$, a uniform margin condition is restrictive for sets with segments. Let \eqref{eq:G:margin} hold with the same $(\beta,L)$ for all $w_\lambda:=(1-\lambda)w_0+\lambda w_1$, $0\le\lambda\le1$. Questions without wrong answers are answered correctly for every $w$ and can be left out. Each $z_a(w)$ changes by at most $\|w-w'\|_1$ between $w$ and $w'$, so $|M(w_\lambda)-M(w_{\lambda'})|\le2|\lambda-\lambda'|$. If $M(w_0)$ and $M(w_1)$ have opposite signs on a question, $M(w_\lambda)$ has a zero $\lambda_0\in[0,1]$. Hence, for every $0<s\le1$, $|M(w_\lambda)|\le s$ on a set of $\lambda\in[0,1]$ of length at least $s/2$. Integrating \eqref{eq:G:margin} over $\lambda$ gives $\frac s2\,\P(M(w_0)M(w_1)<0)\le Ls^\beta$. For $s\to0$ the probability is $0$: both weight vectors are correct on the same questions, up to a set of probability $0$. If $\mathcal V$ is convex and $\beta>1$, all $\Acc(w)$, $w\in\mathcal V$, are therefore equal and every rule has regret $0$. For $\beta\le1$, and for finite $\mathcal V$, the condition does not have this consequence. An example with $\beta=1$, $L=2$, $J=2$ and $H=1$ is $M(w_0)$ uniform on $[-1,1]$ and $M(w_1)=1$.
\end{remark}

\subsection{A matching lower bound}
\begin{corollary}\label{cor:G:lower}
Let $H\ge1$, $J\ge2$, $\beta>0$, $L\ge1$, and let $\mathcal V=\{w^{(1)},w^{(2)}\}$ consist of the first two unit vectors. Consider the problems for which both elements of $\mathcal V$ satisfy \eqref{eq:G:margin}. For every selection rule, possibly randomized, based on $Q$ questions with $n$ rounds, the largest expected regret over these problems is at least $c\max\{Q^{-1/2},(n\min\{\log(eQ),n\})^{-\beta/2}\}$ with $c=c(\beta,L)>0$. For a fixed $w$ and every $J\ge1$ the same lower bound, with another constant, holds for the largest $\E|\hat A-\Acc(w)|$ over the problems with \eqref{eq:G:margin}, for every estimator $\hat A$.
\end{corollary}
\begin{proof}
The instance is the antisymmetric pair of models of \citet[Section~3.1]{anchor}. The margin condition is not uniform over the whole simplex, since $M(w)=0$ at $w=(\frac12,\frac12,0,\dots,0)$. Restricting $\mathcal V$ to the two unit vectors makes it uniform. Let only the correct answer and one wrong answer have positive probability. For $G\in\G$ draw $Z\sim G$ for each question, and let models $1$ and $2$ answer independently and correctly with probabilities $(1+Z)/2$ and $(1-Z)/2$. The other models always answer correctly. For a wrong answer $a$ of probability $0$, $z_a(w^{(i)})$ is the probability that model $i$ is correct, which is at least $z_1(w^{(i)})$. So $M(w^{(1)})=Z$ and $M(w^{(2)})=-Z$, both satisfy \eqref{eq:G:margin}, and $\Acc(w^{(1)})-\Acc(w^{(2)})=\theta(G)$. The regret of a rule that selects $w^{(1)}$ or $w^{(2)}$ is $|\theta(G)|$ if the choice disagrees with $\sgn\theta(G)$ and $0$ otherwise. Swapping correct and wrong in the answers of model~2 turns the data of a question into $2n$ i.i.d.\ trials with success probability $(1+Z)/2$, and the number of successes is sufficient given the question. So a selection rule is a decision rule for $\sgn\theta(G)$ with $2n$ trials per question. A deterministic rule that saw only the counts would have a largest expected regret of at least $\Rdec_{Q,2n}$. A rule may also look at the questions and may be randomized. Take the questions uniform on $[0,1]$ and $Z=Z(q)$ for an arbitrary measurable function with law in $\G$. For this experiment \citet[Theorem~4.4 and Corollary~4.5]{anchor} show that the minimax decision risk over all randomized rules is at least a universal constant times $\Rdec_{Q,2n}$. Theorem~\ref{thm:main} then gives the claim; $2n$ in place of $n$ changes the constant only.

For a fixed $w$, let all models give the same answer in each round, correct with probability $(1+Z)/2$. Then $\Acc(w)=(1+\theta(G))/2$ and $|\hat A-\Acc(w)|=\frac12|\hat\theta-\theta(G)|$ with $\hat\theta:=2\hat A-1$. The decision rule given by the sign of $\hat\theta$ has a decision loss of at most $|\hat\theta-\theta(G)|$. The same two results of \citet{anchor}, now with $n$ trials, and Theorem~\ref{thm:main} therefore give the lower bound.
\end{proof}

Thus Theorem~\ref{thm:G1} is sharp up to constants for fixed $H$. Theorem~\ref{thm:G2} is sharp for fixed $H$ and $J\ge2$, in the worst case over $\mathcal V$, when $Q\ge(n\log(eQ))^\beta\log(enQ)$. The factor $\sqrt J$ is not claimed to be sharp. For smaller $Q$ the bound of Theorem~\ref{thm:G2} exceeds the lower bound by at most a factor of order $\sqrt{\log(enQ)}$.

\subsection{A simpler rule without localization}\label{app:G:global}
If $Q$ exceeds $n^\beta$ by a fixed power of $n$, one global polynomial suffices. The rule below has no localization step, no net and no median. Its analysis uses the supremum norm of the Bernstein coefficients, which is too large close to $Q=n^\beta$. For $H=J=1$, Theorem~\ref{thm:margin} shows by a second-moment bound that a global polynomial attains the rate there as well. We do not know whether this extends to $H\ge2$ or to the selection of weights. As in Theorem~\ref{thm:G2}, let \eqref{eq:G:margin} hold for every $w\in\mathcal V$ with the same $(\beta,L)$.

Fix $\bar\beta\ge\beta$ and $r:=r(\bar\beta)$ from \eqref{eq:rbeta}. Let $n\ge H$, $b:=\lfloor n/H\rfloor$ and $1\le d\le b$. Take $p_d$ and its Bernstein coefficients $a_k(p_d)$, $0\le k\le b$, from Proposition~\ref{prop:stab} with $b$ in place of $n$. Put $\Phi:=(1+p_d)/2\in[0,1]$, whose coefficients are $a_k(\Phi)=(1+a_k(p_d))/2$. Split the rounds of a question into disjoint blocks $B_1,\dots,B_H$ of $b$ rounds. Given the answers, let $\xi_t$, $t\in B_a$, be independent Bernoulli variables with means $(1+\zeta_{a,t}(w))/2$. Let $V_a(w)$ be the conditional expectation of $a_{\sum_{t\in B_a}\xi_t}(\Phi)$ given the answers, a Poisson-binomial average. Let $\hat A_d(w)$ be the mean of $\prod_aV_a(w)$ over the $Q$ questions; a missing $a$ gives the factor $1$. Let $\hat w_d\in\mathcal V$ satisfy $\hat A_d(\hat w_d)\ge\sup_{w\in\mathcal V}\hat A_d(w)-Q^{-1/2}$.

\begin{proposition}\label{prop:G3}
Put $\Lambda:=(2534\,\kappa_{d,b})^H$. Then
\[
 \sup_{w\in\mathcal V}\Acc(w)-\E\Acc(\hat w_d)\le HC_{\beta,L,r}\,d^{-\beta}+C\Lambda\sqrt{J\log(enQ)/Q}
\]
with $C$ universal and $C_{\beta,L,r}$ depending only on $(\beta,L,r)$. For $\eta>0$ let $\epsilon:=\eta/(4(\bar\beta+\eta))$ and $d:=\lfloor\sqrt{\epsilon n\log Q}/(2H)\rfloor\vee1$. Then the expected regret is at most $C(n\log Q)^{-\beta/2}$ for all $n\ge2H$ and $n^{\beta+\eta}\le Q\le e^n$ with $Q\ge2$, where $C$ depends only on $(H,J,\beta,\bar\beta,L,\eta)$. The rule itself uses $\bar\beta$ and $\eta$ but not $\beta$ or $L$. The constant $C$ diverges as $\eta\downarrow0$.
\end{proposition}
\begin{proof}
\emph{Bias.} Given $q$, the $\xi_t$ are i.i.d.\ with mean $(1+z_a(w))/2$ in block $a$, so $\E[V_a(w)\mid q]=\Phi(z_a(w))$, and the blocks are independent given $q$. So $|\E\hat A_d(w)-\Acc(w)|\le\E|\prod_a\Phi(z_a)-\ind\{M(w)>0\}|$. If $d<24r$, this is at most $1\le(24r)^\beta d^{-\beta}$. If $d\ge24r$, then $p_d=\PJ m$ with $m=\lfloor d/12\rfloor\ge d/18$ by the construction in Appendix~\ref{app:F}. With the nonincreasing function $e(x):=\min\{1,\frac12C_r(1+mx)^{-(2r-1)}\}$, \eqref{eq:jacktail} gives $|\Phi(z)-\ind\{z>0\}|\le e(|z|)$ for $z\ne0$. As $\Phi$ takes values in $[0,1]$, the error of the product is at most $\sum_ae(z_a)\le H\,e(M(w))$ if $M(w)>0$, and at most $e(|M(w)|)$ if $M(w)<0$, by the factor that attains the minimum. The dyadic summation in Step~4 of the proof of Theorem~\ref{thm:G1}, with $h=1/m$, bounds the expectation of $e(|M(w)|)$ by $\frac12C_{\beta,L,r}d^{-\beta}$.

\emph{Size and continuity.} Since $\kappa_{d,b}\ge1$, $|a_k(\Phi)|\le2534\kappa_{d,b}$, so $|V_a|\le2534\kappa_{d,b}$ and $|\prod_aV_a|\le\Lambda$. For two weight vectors couple the $\xi_t$ through common uniform variables: the two sums over $B_a$ differ with probability at most $\sum_{t\in B_a}\frac12|\zeta_{a,t}(w)-\zeta_{a,t}(w')|\le\frac b2\|w-w'\|_1$, so $|V_a(w)-V_a(w')|\le b\,2534\kappa_{d,b}\|w-w'\|_1$. As $Hb\le n$, both $\hat A_d$ and $\E\hat A_d$ are Lipschitz in $\ell_1$ with constant $n\Lambda$.

\emph{Deviation.} Take a net in $\mathcal V$ of mesh $1/(n\sqrt Q)$ with at most $(5n\sqrt Q)^{J-1}$ points, as in the proof of Theorem~\ref{thm:G2}. Hoeffding's inequality for variables in $[-\Lambda,\Lambda]$ and the union bound give, with probability at least $1-Q^{-1/2}$, $\sup_{w\in\mathcal V}|\hat A_d(w)-\E\hat A_d(w)|\le C\Lambda\sqrt{J\log(enQ)/Q}$. On this event the regret is at most twice this quantity plus $Q^{-1/2}$ plus twice the bias, and off it at most $1$.

\emph{Rate.} Let $Q\le e^n$. If $\sqrt{\epsilon n\log Q}<2H$, then $n\log Q\le4H^2/\epsilon$ and the claim is trivial. Otherwise $d\ge\sqrt{\epsilon n\log Q}/(4H)$, so $d^{-\beta}\le C(n\log Q)^{-\beta/2}$. Moreover $b\ge n/(2H)$ and $\epsilon<\frac14$ give $d\le n/(4H)\le b/2$. For $d\le b/2$,
\[
 \log\kappa_{d,b}\le\sum_{i<d}\frac{i+1}{b-i}\le\frac{d(d+1)}b\le\frac{2d^2}b\le\frac{4Hd^2}n\le\frac{\epsilon\log Q}H,
\]
so $\Lambda\le2534^HQ^\epsilon$. Finally $Q\ge n^{\beta+\eta}$ and $2\epsilon\le\frac\eta{2(\beta+\eta)}$ give $Q^{1/2-2\epsilon}\ge n^{(\beta+\eta)/2-\eta/2}=n^{\beta/2}$. As $\log(enQ)\le C\log Q$ and $Q^{-\epsilon}(\log Q)^{1/2+\beta/2}$ is bounded, the deviation term is at most
\[
 C\,Q^{-1/2+2\epsilon}\,Q^{-\epsilon}\sqrt{\log Q}\le C(n\log Q)^{-\beta/2}.\qedhere
\]
\end{proof}

\section{Details of the experiments}\label{app:H}

This section describes the estimators and the data and reports the comparisons. Sections~\ref{app:H:syn} to~\ref{app:H:pools} concern particular laws and question sets, and Section~\ref{app:H:worst} concerns the worst case.

\subsection{Estimators}\label{app:H:est}

All polynomial estimators use the Jackson polynomials of Appendix~\ref{app:S} with $r=\lfloor(\beta+1)/2\rfloor+1$, which satisfies $2r-1>\beta$. We call the index $m$ of $\PJ m$ its nominal degree. The actual degree is the largest odd number that is at most $r\lfloor m/r\rfloor$; on the stored answers it is at most $9$.
\begin{itemize}
\item \emph{Count} (the majority count): $Q^{-1}\sum_j\sgn(2S_j-n)$, with $\sgn(0)=0$.
\item \emph{Global ($\kappa$)}: the global estimator of Appendix~\ref{app:E} whose nominal degree minimizes $d^{-\beta}+c\,\kappa_{d,n}/\sqrt Q$ over $1\le d\le n$.
\item \emph{Global ($m$)}: the global estimator with nominal degree $\lfloor c\sqrt{n\log Q}\rfloor$, clipped to $[4,\lfloor n/4\rfloor]$. The choice $c=1/4$ is that of Theorem~\ref{thm:margin}. For $n<16$ it is not defined.
\item \emph{Localized}: the estimator of Section~\ref{sec:loc}, averaged over the random split, with tuned values of the constants $c_1$ and $c_2$, which Section~\ref{app:S:est} sets to $\frac32$ and $\frac18$. The requirement $Q\ge e^{r/c_2}$ is dropped. The nominal degree is $K=\max\{r,\lceil c_2\log Q\rceil\}$. With the constants $c_1=\frac32$, $c_2=\frac18$ used in the proof of Theorem~\ref{m:S} the estimator is $0$ for $Q<e^{8r}$, and its risk is then $|\theta|$.
\item \emph{NPMLE}: $\theta(\hat G)$, where $\hat G$ is the nonparametric maximum likelihood estimate of the mixing law on $800$ equally spaced points of $[-1,1]$, which do not include $0$. We use an active-set Newton method and stop when the directional derivative certifies that the average log-likelihood is within $10^{-11}$ of the maximum on the grid. The maximizer need not be unique. We report the one reached from a uniform distribution on $200$ symmetric grid points. For the first $20$ replicates we also start with $99\%$ of the mass on either side of $0$ and record the range of the three values of $\theta(\hat G)$. In every case of Sections~\ref{app:H:syn} and~\ref{app:H:llm} the range was below $10^{-3}$; Section~\ref{app:H:pools} treats smaller $n$. No fit failed.
\end{itemize}

\paragraph{Tuning.} The constants are chosen on laws that are used only for tuning, each with both signs. The first is a two-point law with mass $t^\beta$ at $t$ and the remaining mass at $-1$, for $t\in\{0.1,0.3\}$. The second is the power family below with $w=0.75$. We minimize the largest ratio of the risk to $\max\{Q^{-1/2},(n\log Q)^{-\beta/2}\}$ over the whole grid of $(n,Q,\beta)$. The candidates are $c\in\{\frac14,\frac12,1,2\}$ for the first and $c\in\{\frac18,\frac14,\frac12,1\}$ for the second global estimator, and $c_1\in\{\frac12,1,\frac32,2\}$, $c_2\in\{\frac18,\frac14,\frac12,1\}$ for the localized one. The value $c_2=1$ is excluded because the nominal degree would then exceed the size of the second half of the sample in part of the grid. The selected values are $c=\frac14$, $c=1$ and $(c_1,c_2)=(\frac12,\frac12)$. Below, ``global $\kappa$'', ``global $m$'' and ``localized'' without further specification mean the estimators with these values, also in Table~\ref{tab:llm}. For the second estimator $c=\frac12$ has the same two largest ratios, which belong to one case with both signs. The third-largest ratio decides in favor of $c=1$. The theorems are proved for the constants stated in them, whereas the constants selected here are chosen for finite samples. The selected constants were fixed before the evaluation.

\subsection{Synthetic laws}\label{app:H:syn}

The evaluation uses $n\in\{16,64,256,1024\}$, $Q\in\{10^2,10^4,10^6\}$, $\beta\in\{\frac12,1,2\}$ and three families. In each of them $Z$ has the sign $+$ with probability $w$, independently of $|Z|$, so $\theta=2w-1$.
\begin{itemize}
\item \emph{Atoms}, $w=0.7$: $|Z|\in\{0.05,0.2,0.5,1\}$ with $\P(|Z|\le t)=t^\beta$ at these four points.
\item \emph{Beta}, $w=0.7$: $|Z|\sim\mathrm{Beta}(\beta,2)$, which satisfies \eqref{eq:margin} with $L=\beta+1$.
\item \emph{Power}, $w=0.6$: $\P(|Z|\le t)=t^\beta$.
\end{itemize}
The bias and the variance of the majority count and of the polynomial estimators are computed from the exact law of $S_j$. The risk $\E|\hat\theta-\theta|$ is a Monte Carlo estimate from $10^4$ replicates. For the NPMLE, bias and risk are Monte Carlo estimates from $200$ replicates. Reversing the signs of $Z$ changes only the sign of the bias, so Tables~\ref{tab:H1}, \ref{tab:H2} and~\ref{tab:H3} show $\theta>0$ only. The power family also occurs in the tuning set with another weight. For a linear estimator the biases under the two weights are proportional, so this family is not an independent check of the tuning. A lower or higher risk means a difference of more than three standard errors, except for the designed estimator of Section~\ref{app:H:lin}, whose error is computed exactly.

\emph{Results.} Of the $108$ cases, the global $m$ estimator has a lower risk than the majority count in $18$ and a higher risk in $61$. The numbers are $10$ and $88$ for global $\kappa$, and $3$ and $91$ for the localized estimator. For global $m$, $14$ of the $18$ gains occur at $Q=10^6$ and $n\ge256$, where they are between $3\%$ and $38\%$. The other four occur at $Q=100$ in the power family and are at most $5\%$. At $Q=10^6$ and $n\le64$, where $Q/n^\beta$ exceeds $200$, the majority count is better in all $18$ cases. The NPMLE has a lower risk than the majority count in $7$ of the $36$ cases of the atoms family, by up to a factor of $12$. In the other $72$ this happens only once.

\newcommand{\exonecap}[1]{Synthetic laws, $\beta=#1$: risk $\times100$, with the absolute bias $\times100$ in parentheses. Risks are Monte Carlo estimates ($10^4$ replicates; NPMLE $200$). The bias is exact except for the NPMLE, so it can exceed the estimated risk slightly.}
\newcommand{\exonehead}{$n$ & $Q$ & Count & Global ($\kappa$) & Global ($m$), $c=\frac14$ & Global ($m$), $c=1$ & Localized & NPMLE\\}

\begin{table}[p]\centering\footnotesize\setlength{\tabcolsep}{4.5pt}
\caption{\exonecap{\frac12}}\label{tab:H1}
\begin{tabular}{rrcccccc}\toprule \exonehead\midrule
\multicolumn{8}{l}{\emph{beta family, $\theta=0.4$}}\\
16 & $10^{2}$ & 22.44 (22.49) & 26.15 (26.18) & 29.05 (29.07) & 29.05 (29.07) & 32.59 (32.60) & 42.57 (14.93)\\
 & $10^{4}$ & 22.50 (22.49) & 23.14 (23.13) & 29.07 (29.07) & 29.07 (29.07) & 33.20 (33.19) & 34.49 (7.16)\\
 & $10^{6}$ & 22.49 (22.49) & 21.65 (21.65) & 29.07 (29.07) & 29.07 (29.07) & 32.67 (32.67) & 30.46 (12.76)\\
64 & $10^{2}$ & 16.97 (16.67) & 21.68 (21.65) & 29.08 (29.07) & 19.04 (18.96) & 25.56 (25.54) & 30.51 (5.10)\\
 & $10^{4}$ & 16.67 (16.67) & 18.53 (18.53) & 26.18 (26.18) & 18.96 (18.96) & 26.75 (26.75) & 24.34 (4.79)\\
 & $10^{6}$ & 16.67 (16.67) & 16.79 (16.79) & 24.98 (24.98) & 18.96 (18.96) & 26.84 (26.84) & 22.44 (7.70)\\
256 & $10^{2}$ & 13.02 (12.06) & 17.19 (17.09) & 24.09 (24.04) & 14.43 (14.08) & 18.97 (18.90) & 24.78 (9.52)\\
 & $10^{4}$ & 12.05 (12.06) & 14.43 (14.44) & 21.03 (21.03) & 12.16 (12.17) & 20.30 (20.30) & 18.17 (4.66)\\
 & $10^{6}$ & 12.06 (12.06) & 12.75 (12.75) & 19.91 (19.91) & 11.12 (11.12) & 20.42 (20.42) & 17.28 (4.92)\\
1024 & $10^{2}$ & 10.42 (8.63) & 13.45 (13.29) & 18.51 (18.53) & 11.25 (10.45) & 13.79 (13.65) & 16.90 (2.17)\\
 & $10^{4}$ & 8.61 (8.63) & 10.88 (10.88) & 16.22 (16.22) & 8.90 (8.91) & 14.77 (14.78) & 11.92 (3.12)\\
 & $10^{6}$ & 8.62 (8.63) & 9.51 (9.51) & 15.03 (15.03) & 8.15 (8.15) & 14.92 (14.92) & 11.47 (4.49)\\
\midrule
\multicolumn{8}{l}{\emph{power family, $\theta=0.2$}}\\
16 & $10^{2}$ & 10.20 (8.19) & 10.76 (10.26) & 11.91 (11.75) & 11.91 (11.75) & 13.74 (13.69) & 31.26 (3.53)\\
 & $10^{4}$ & 8.20 (8.19) & 8.83 (8.81) & 11.76 (11.75) & 11.76 (11.75) & 14.53 (14.53) & 26.94 (4.70)\\
 & $10^{6}$ & 8.19 (8.19) & 8.15 (8.15) & 11.75 (11.75) & 11.75 (11.75) & 14.15 (14.15) & 24.98 (1.54)\\
64 & $10^{2}$ & 8.91 (5.81) & 9.08 (8.15) & 11.76 (11.75) & 8.77 (6.99) & 9.93 (9.50) & 23.89 (2.95)\\
 & $10^{4}$ & 5.83 (5.81) & 6.83 (6.81) & 10.27 (10.26) & 7.01 (6.99) & 10.14 (10.13) & 17.26 (1.09)\\
 & $10^{6}$ & 5.81 (5.81) & 6.10 (6.10) & 9.68 (9.68) & 6.99 (6.99) & 10.27 (10.27) & 16.60 (0.82)\\
256 & $10^{2}$ & 8.59 (4.11) & 8.23 (6.22) & 9.67 (9.23) & 8.27 (5.03) & 8.39 (6.64) & 18.97 (3.22)\\
 & $10^{4}$ & 4.12 (4.11) & 5.18 (5.17) & 7.88 (7.88) & 4.32 (4.30) & 7.21 (7.21) & 12.74 (1.11)\\
 & $10^{6}$ & 4.11 (4.11) & 4.52 (4.52) & 7.39 (7.39) & 3.91 (3.91) & 7.29 (7.29) & 11.25 (2.50)\\
1024 & $10^{2}$ & 8.15 (2.91) & 7.65 (4.73) & 8.19 (6.81) & 7.78 (3.66) & 7.70 (4.67) & 14.06 (0.80)\\
 & $10^{4}$ & 2.89 (2.91) & 3.81 (3.82) & 5.86 (5.87) & 3.08 (3.09) & 5.07 (5.08) & 9.38 (0.29)\\
 & $10^{6}$ & 2.91 (2.91) & 3.31 (3.31) & 5.40 (5.40) & 2.82 (2.82) & 5.14 (5.14) & 7.80 (0.97)\\
\midrule
\multicolumn{8}{l}{\emph{atoms family, $\theta=0.4$}}\\
16 & $10^{2}$ & 12.41 (11.72) & 15.89 (15.92) & 19.55 (19.63) & 19.55 (19.63) & 21.38 (21.45) & 22.19 (7.87)\\
 & $10^{4}$ & 11.72 (11.72) & 13.23 (13.22) & 19.63 (19.63) & 19.63 (19.63) & 25.02 (25.03) & 18.86 (6.18)\\
 & $10^{6}$ & 11.72 (11.72) & 12.00 (12.00) & 19.63 (19.63) & 19.63 (19.63) & 24.13 (24.13) & 10.51 (4.05)\\
64 & $10^{2}$ & 9.49 (7.13) & 12.33 (12.00) & 19.65 (19.63) & 10.61 (9.62) & 14.31 (14.16) & 15.41 (1.99)\\
 & $10^{4}$ & 7.13 (7.13) & 9.16 (9.17) & 15.92 (15.92) & 9.61 (9.62) & 15.42 (15.42) & 10.40 (2.37)\\
 & $10^{6}$ & 7.13 (7.13) & 7.67 (7.67) & 14.88 (14.88) & 9.62 (9.62) & 15.73 (15.73) & 9.23 (5.55)\\
256 & $10^{2}$ & 7.83 (3.80) & 9.17 (7.91) & 14.15 (14.07) & 8.20 (5.80) & 9.79 (8.78) & 12.17 (0.03)\\
 & $10^{4}$ & 3.80 (3.80) & 6.07 (6.07) & 11.55 (11.55) & 4.00 (4.00) & 9.98 (9.99) & 3.81 (0.11)\\
 & $10^{6}$ & 3.80 (3.80) & 4.60 (4.60) & 10.49 (10.49) & 2.99 (2.99) & 10.07 (10.06) & 0.62 (0.05)\\
1024 & $10^{2}$ & 7.30 (0.98) & 7.80 (5.16) & 10.01 (9.17) & 7.23 (2.44) & 7.91 (5.13) & 7.74 (0.32)\\
 & $10^{4}$ & 1.11 (0.98) & 2.79 (2.80) & 7.32 (7.33) & 1.51 (1.47) & 5.76 (5.77) & 0.83 (0.02)\\
 & $10^{6}$ & 0.98 (0.98) & 1.72 (1.72) & 6.50 (6.50) & 1.28 (1.27) & 5.80 (5.80) & 0.08 (0.00)\\
 \bottomrule\end{tabular}
\end{table}
\begin{table}[p]\centering\footnotesize\setlength{\tabcolsep}{4.5pt}
\caption{\exonecap{1}}\label{tab:H2}
\begin{tabular}{rrcccccc}\toprule \exonehead\midrule
\multicolumn{8}{l}{\emph{beta family, $\theta=0.4$}}\\
16 & $10^{2}$ & 13.78 (13.36) & 19.44 (19.54) & 23.48 (23.56) & 23.48 (23.56) & 30.28 (30.32) & 26.83 (6.08)\\
 & $10^{4}$ & 13.36 (13.36) & 16.67 (16.66) & 23.56 (23.56) & 23.56 (23.56) & 31.82 (31.82) & 19.34 (6.41)\\
 & $10^{6}$ & 13.36 (13.36) & 14.47 (14.47) & 23.56 (23.56) & 23.56 (23.56) & 30.87 (30.87) & 16.75 (4.21)\\
64 & $10^{2}$ & 9.56 (7.33) & 14.49 (14.47) & 23.52 (23.56) & 10.99 (10.33) & 18.96 (19.03) & 16.10 (1.95)\\
 & $10^{4}$ & 7.36 (7.33) & 11.44 (11.42) & 19.55 (19.54) & 10.34 (10.33) & 21.33 (21.32) & 9.16 (1.66)\\
 & $10^{6}$ & 7.33 (7.33) & 8.66 (8.66) & 19.54 (19.54) & 10.33 (10.33) & 21.98 (21.98) & 8.88 (1.65)\\
256 & $10^{2}$ & 7.98 (3.83) & 10.91 (10.33) & 16.67 (16.66) & 8.18 (5.52) & 11.05 (10.44) & 11.03 (3.52)\\
 & $10^{4}$ & 3.82 (3.83) & 6.53 (6.54) & 12.76 (12.77) & 4.03 (4.05) & 12.40 (12.41) & 5.17 (1.12)\\
 & $10^{6}$ & 3.83 (3.83) & 5.00 (5.00) & 11.42 (11.42) & 3.40 (3.40) & 12.87 (12.87) & 4.26 (0.79)\\
1024 & $10^{2}$ & 7.51 (1.96) & 8.29 (6.16) & 10.86 (10.33) & 7.45 (2.93) & 8.04 (5.43) & 8.29 (0.25)\\
 & $10^{4}$ & 1.96 (1.96) & 4.04 (4.05) & 7.44 (7.45) & 2.11 (2.11) & 6.56 (6.56) & 2.90 (0.37)\\
 & $10^{6}$ & 1.96 (1.96) & 2.85 (2.85) & 6.54 (6.54) & 1.73 (1.73) & 6.87 (6.87) & 2.32 (0.31)\\
\midrule
\multicolumn{8}{l}{\emph{power family, $\theta=0.2$}}\\
16 & $10^{2}$ & 8.16 (3.93) & 8.14 (6.42) & 9.00 (8.38) & 9.00 (8.38) & 11.88 (11.97) & 17.63 (1.21)\\
 & $10^{4}$ & 3.93 (3.93) & 5.19 (5.19) & 8.38 (8.38) & 8.38 (8.38) & 13.94 (13.94) & 11.28 (0.88)\\
 & $10^{6}$ & 3.93 (3.93) & 4.35 (4.35) & 8.39 (8.38) & 8.39 (8.38) & 13.28 (13.28) & 9.83 (2.45)\\
64 & $10^{2}$ & 7.96 (1.99) & 7.56 (4.35) & 8.98 (8.38) & 7.61 (2.92) & 7.91 (5.89) & 12.50 (2.31)\\
 & $10^{4}$ & 1.99 (1.99) & 3.27 (3.28) & 6.41 (6.42) & 2.91 (2.92) & 6.86 (6.87) & 6.30 (0.34)\\
 & $10^{6}$ & 1.99 (1.99) & 2.40 (2.40) & 6.42 (6.42) & 2.93 (2.92) & 7.30 (7.30) & 4.74 (0.22)\\
256 & $10^{2}$ & 7.80 (1.00) & 7.36 (2.92) & 7.55 (5.19) & 7.57 (1.47) & 7.42 (2.89) & 9.37 (1.50)\\
 & $10^{4}$ & 1.16 (1.00) & 1.78 (1.76) & 3.74 (3.74) & 1.20 (1.06) & 3.51 (3.51) & 2.99 (0.02)\\
 & $10^{6}$ & 1.00 (1.00) & 1.32 (1.32) & 3.28 (3.28) & 0.88 (0.88) & 3.68 (3.68) & 2.47 (0.02)\\
1024 & $10^{2}$ & 7.79 (0.50) & 7.50 (1.65) & 7.39 (2.92) & 7.69 (0.76) & 7.57 (1.43) & 8.79 (0.36)\\
 & $10^{4}$ & 0.89 (0.50) & 1.19 (1.06) & 2.05 (2.03) & 0.90 (0.54) & 1.77 (1.74) & 1.73 (0.10)\\
 & $10^{6}$ & 0.50 (0.50) & 0.73 (0.74) & 1.76 (1.76) & 0.44 (0.44) & 1.83 (1.83) & 1.15 (0.12)\\
\midrule
\multicolumn{8}{l}{\emph{atoms family, $\theta=0.4$}}\\
16 & $10^{2}$ & 8.17 (4.66) & 9.67 (8.50) & 11.57 (11.11) & 11.57 (11.11) & 15.06 (14.96) & 10.55 (2.41)\\
 & $10^{4}$ & 4.65 (4.66) & 6.66 (6.67) & 11.10 (11.11) & 11.10 (11.11) & 23.72 (23.73) & 7.34 (1.34)\\
 & $10^{6}$ & 4.66 (4.66) & 5.31 (5.31) & 11.11 (11.11) & 11.11 (11.11) & 22.17 (22.17) & 3.58 (1.12)\\
64 & $10^{2}$ & 7.49 (2.02) & 7.98 (5.31) & 11.55 (11.11) & 7.46 (3.32) & 8.99 (7.37) & 9.66 (1.03)\\
 & $10^{4}$ & 2.05 (2.02) & 3.79 (3.78) & 8.51 (8.50) & 3.33 (3.32) & 9.08 (9.08) & 2.05 (0.94)\\
 & $10^{6}$ & 2.02 (2.02) & 2.61 (2.61) & 8.50 (8.50) & 3.32 (3.32) & 9.84 (9.84) & 2.30 (0.67)\\
256 & $10^{2}$ & 7.28 (0.86) & 7.30 (3.32) & 8.41 (6.67) & 7.20 (1.34) & 7.33 (3.27) & 8.10 (0.57)\\
 & $10^{4}$ & 1.04 (0.86) & 1.74 (1.72) & 4.40 (4.39) & 1.08 (0.93) & 4.25 (4.24) & 1.52 (0.17)\\
 & $10^{6}$ & 0.86 (0.86) & 1.18 (1.17) & 3.78 (3.78) & 0.75 (0.75) & 4.39 (4.39) & 0.29 (0.04)\\
1024 & $10^{2}$ & 7.23 (0.22) & 7.14 (1.57) & 7.27 (3.32) & 7.19 (0.60) & 7.17 (1.33) & 7.62 (0.80)\\
 & $10^{4}$ & 0.75 (0.22) & 1.07 (0.93) & 2.10 (2.09) & 0.76 (0.27) & 1.56 (1.52) & 0.73 (0.02)\\
 & $10^{6}$ & 0.22 (0.22) & 0.57 (0.57) & 1.72 (1.72) & 0.14 (0.13) & 1.59 (1.59) & 0.08 (0.00)\\
 \bottomrule\end{tabular}
\end{table}
\begin{table}[p]\centering\footnotesize\setlength{\tabcolsep}{4.5pt}
\caption{\exonecap{2}}\label{tab:H3}
\begin{tabular}{rrcccccc}\toprule \exonehead\midrule
\multicolumn{8}{l}{\emph{beta family, $\theta=0.4$}}\\
16 & $10^{2}$ & 8.49 (5.31) & 16.08 (16.05) & 16.08 (16.05) & 16.08 (16.05) & 24.72 (24.73) & 11.85 (0.17)\\
 & $10^{4}$ & 5.33 (5.31) & 11.27 (11.25) & 16.07 (16.05) & 16.07 (16.05) & 27.81 (27.80) & 5.84 (0.51)\\
 & $10^{6}$ & 5.31 (5.31) & 8.24 (8.24) & 16.05 (16.05) & 16.05 (16.05) & 26.44 (26.44) & 4.47 (0.92)\\
64 & $10^{2}$ & 7.33 (1.61) & 11.51 (11.25) & 16.01 (16.05) & 7.34 (3.21) & 10.29 (9.63) & 8.39 (0.02)\\
 & $10^{4}$ & 1.64 (1.61) & 6.24 (6.24) & 11.25 (11.25) & 3.21 (3.21) & 12.24 (12.24) & 2.23 (0.32)\\
 & $10^{6}$ & 1.61 (1.61) & 3.21 (3.21) & 11.25 (11.25) & 3.21 (3.21) & 13.51 (13.51) & 1.41 (0.00)\\
256 & $10^{2}$ & 7.18 (0.44) & 8.17 (6.24) & 9.28 (8.24) & 7.11 (0.93) & 7.21 (2.84) & 7.04 (1.00)\\
 & $10^{4}$ & 0.80 (0.44) & 2.67 (2.67) & 4.87 (4.88) & 0.83 (0.50) & 4.02 (4.02) & 0.96 (0.18)\\
 & $10^{6}$ & 0.44 (0.44) & 1.47 (1.47) & 3.91 (3.91) & 0.36 (0.36) & 4.49 (4.49) & 0.44 (0.05)\\
1024 & $10^{2}$ & 7.30 (0.11) & 7.33 (3.21) & 7.33 (3.21) & 7.29 (0.27) & 7.25 (0.76) & 7.25 (0.51)\\
 & $10^{4}$ & 0.75 (0.11) & 1.51 (1.47) & 1.70 (1.68) & 0.75 (0.14) & 1.20 (1.10) & 0.71 (0.01)\\
 & $10^{6}$ & 0.12 (0.11) & 0.64 (0.64) & 1.30 (1.30) & 0.11 (0.09) & 1.25 (1.25) & 0.14 (0.01)\\
\midrule
\multicolumn{8}{l}{\emph{power family, $\theta=0.2$}}\\
16 & $10^{2}$ & 7.87 (1.18) & 7.50 (4.99) & 7.50 (4.99) & 7.50 (4.99) & 9.21 (8.78) & 9.22 (1.46)\\
 & $10^{4}$ & 1.28 (1.18) & 3.07 (3.07) & 5.00 (4.99) & 5.00 (4.99) & 11.97 (11.96) & 3.19 (0.41)\\
 & $10^{6}$ & 1.18 (1.18) & 2.05 (2.05) & 4.99 (4.99) & 4.99 (4.99) & 11.13 (11.13) & 2.38 (0.12)\\
64 & $10^{2}$ & 7.70 (0.31) & 7.22 (3.07) & 7.38 (4.99) & 7.59 (0.68) & 7.36 (2.27) & 7.91 (0.71)\\
 & $10^{4}$ & 0.81 (0.31) & 1.50 (1.47) & 3.05 (3.07) & 0.94 (0.68) & 3.07 (3.08) & 1.18 (0.19)\\
 & $10^{6}$ & 0.31 (0.31) & 0.68 (0.68) & 3.07 (3.07) & 0.68 (0.68) & 3.60 (3.60) & 0.60 (0.03)\\
256 & $10^{2}$ & 7.72 (0.08) & 7.37 (1.47) & 7.27 (2.05) & 7.70 (0.18) & 7.61 (0.55) & 7.51 (1.68)\\
 & $10^{4}$ & 0.79 (0.08) & 0.89 (0.56) & 1.20 (1.10) & 0.79 (0.09) & 1.02 (0.81) & 0.90 (0.14)\\
 & $10^{6}$ & 0.10 (0.08) & 0.29 (0.29) & 0.86 (0.86) & 0.09 (0.07) & 0.93 (0.93) & 0.17 (0.01)\\
1024 & $10^{2}$ & 7.84 (0.02) & 7.68 (0.68) & 7.68 (0.68) & 7.84 (0.05) & 7.83 (0.14) & 8.12 (0.71)\\
 & $10^{4}$ & 0.78 (0.02) & 0.81 (0.29) & 0.82 (0.34) & 0.78 (0.02) & 0.79 (0.20) & 0.82 (0.02)\\
 & $10^{6}$ & 0.08 (0.02) & 0.13 (0.12) & 0.25 (0.25) & 0.08 (0.02) & 0.23 (0.23) & 0.08 (0.01)\\
\midrule
\multicolumn{8}{l}{\emph{atoms family, $\theta=0.4$}}\\
16 & $10^{2}$ & 7.34 (1.01) & 7.68 (4.86) & 7.68 (4.86) & 7.68 (4.86) & 8.63 (6.85) & 7.71 (0.50)\\
 & $10^{4}$ & 1.14 (1.01) & 3.24 (3.24) & 4.86 (4.86) & 4.86 (4.86) & 19.57 (19.57) & 1.43 (0.19)\\
 & $10^{6}$ & 1.01 (1.01) & 2.19 (2.19) & 4.85 (4.86) & 4.85 (4.86) & 17.71 (17.71) & 0.95 (0.14)\\
64 & $10^{2}$ & 7.40 (0.23) & 7.34 (3.24) & 7.70 (4.86) & 7.37 (0.58) & 7.31 (2.10) & 6.60 (0.76)\\
 & $10^{4}$ & 0.75 (0.23) & 1.45 (1.40) & 3.25 (3.24) & 0.87 (0.58) & 3.16 (3.16) & 0.74 (0.02)\\
 & $10^{6}$ & 0.23 (0.23) & 0.58 (0.58) & 3.24 (3.24) & 0.58 (0.58) & 3.74 (3.74) & 0.12 (0.03)\\
256 & $10^{2}$ & 7.29 (0.04) & 7.18 (1.40) & 7.17 (2.19) & 7.29 (0.11) & 7.26 (0.48) & 7.07 (0.75)\\
 & $10^{4}$ & 0.73 (0.04) & 0.82 (0.47) & 1.07 (0.94) & 0.73 (0.06) & 0.93 (0.71) & 0.74 (0.02)\\
 & $10^{6}$ & 0.08 (0.04) & 0.23 (0.23) & 0.72 (0.72) & 0.08 (0.04) & 0.76 (0.76) & 0.09 (0.01)\\
1024 & $10^{2}$ & 7.17 (0.01) & 7.11 (0.58) & 7.11 (0.58) & 7.16 (0.04) & 7.16 (0.07) & 7.39 (0.69)\\
 & $10^{4}$ & 0.74 (0.01) & 0.75 (0.23) & 0.76 (0.28) & 0.74 (0.02) & 0.74 (0.09) & 0.70 (0.08)\\
 & $10^{6}$ & 0.07 (0.01) & 0.09 (0.07) & 0.19 (0.19) & 0.07 (0.01) & 0.12 (0.11) & 0.08 (0.00)\\
 \bottomrule\end{tabular}
\end{table}

\subsection{Stored answers of language models}\label{app:H:llm}

\paragraph{Data.} For MATH we use the public samples of \citet{brown2024monkeys}: $128$ questions with $10{,}000$ graded answers each, for the five Llama-3 and Gemma models. The data set also contains Pythia models, which we did not use. The source is the data set \texttt{ScalingIntelligence/monkey\_business} on Hugging Face, revision \texttt{a9f8f73b}, under the MIT license. For GPQA-Diamond we use the public answers of \citet{komiyama2026boinf}: $198$ questions, five of the six models, and the first $80$ answers per question. The sixth model, EXAONE-Deep-32B, is left out because the license of the data restricts the use of its outputs. Both choices were made before any result was computed. The source is the directory \texttt{boinf/jsonl} of the repository \texttt{jkomiyama/BoInf-code-publish} on GitHub, commit \texttt{fbcb0970}, whose readme states the MIT license. For gpt-oss-20b this directory contains newly generated answers; those used by \citet{komiyama2026boinf} are in \texttt{boinf/jsonl\_ver0}. With the first $80$ of the latter, the target for this model ($\times100$, as in Table~\ref{tab:llm}) would be $31.8$ instead of $26.8$ and the share of questions with $|2\hat p_j-1|\le0.1$ would be $7.1\%$ instead of $9.1\%$. An answer counts as correct if it equals the reference after the normalization of the original code. Empty answers count as wrong, whereas the original code drops them. Among the $15{,}840$ answers per model there are $177$ empty ones for MetaStone-S1-32B, $289$ for Nemotron-Nano-9B-v2, $207$ for Phi-4-reasoning, $1$ for Qwen3-30B-A3B-Thinking-2507 and $43$ for gpt-oss-20b. For Phi-4-reasoning they include all $80$ answers to one question. The tables call the fourth model Qwen3-30B-A3B-Thinking.

\begin{figure}[t]\centering
\includegraphics[width=\textwidth]{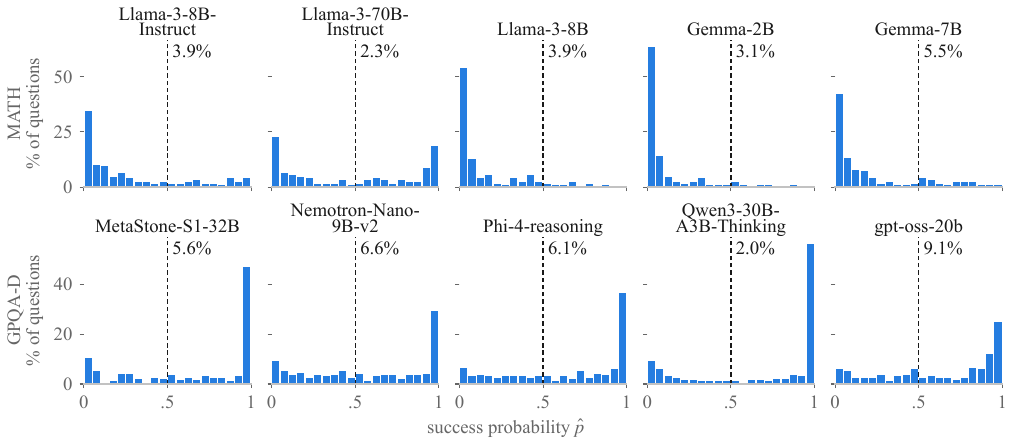}
\caption{Distribution of the empirical success probability $\hat p_j$ over the questions, with $20$ bins. Bins are closed on the left. The vertical scales differ between the rows. The dashed line marks a tie, and the number gives the share of questions with $|2\hat p_j-1|\le0.1$, that is, $0.45\le\hat p_j\le0.55$. Top: MATH, $10{,}000$ answers per question. Bottom: GPQA-Diamond (GPQA-D), $80$ answers per question.}\label{fig:hist}
\end{figure}

\paragraph{Questions close to a tie.} Figure~\ref{fig:hist} shows the distribution of the fraction $\hat p_j$ of correct answers. The share of questions with $|2\hat p_j-1|\le0.1$ is between $2.0\%$ and $9.1\%$. When $0.1$ is replaced by $0.4$, it grows by a factor between $2.7$ and $8.0$. Under a pure power law with $\beta=1$ the factor would be $4$.

\paragraph{Procedure.} Let $\hat p_j$ be the fraction of correct answers among the stored answers of question $j$. We treat $\hat p_j$ as the true success probability and draw $S_j\sim\Bin(n,\hat p_j)$ independently, for $n\in\{10,20,40\}$. The target is $\hat\theta_\infty:=Q^{-1}\sum_j\sgn(2\hat p_j-1)$. Since the margin exponent is unknown, the polynomial estimators are run with $\beta=2$ and the constants tuned on synthetic laws. Risks, biases and standard deviations are Monte Carlo estimates from $10^4$ replicates ($200$ for the NPMLE).

\paragraph{What the errors do not contain.} The target is itself an estimate of $Q^{-1}\sum_j\sgn(2p_j-1)$ for the given questions. Its standard error in Table~\ref{tab:llm} comes from a parametric bootstrap. It is approximate and does not contain the bias caused by sign errors at questions with $p_j$ very close to $1/2$. In synthetic checks on fixed question sets, the root mean squared error of the target was $0.7$ to $4.1$ times this standard error for $198$ questions with $80$ answers. For $128$ questions with $10{,}000$ answers it was at most $1.7$ times this standard error, if the sets in which no sign error occurred are left out. The risks in Tables~\ref{tab:llm} and~\ref{tab:H4} are therefore errors for a question set whose success probabilities are exactly $\hat p_j$. The sampling of the questions from a population is not included either. The target concerns the sign of $p_j-\frac12$, not the plurality among several answers (Section~\ref{sec:ens}). With ties for the first place split evenly, the plurality of the $80$ answers on GPQA-Diamond is correct on $3.0$ (MetaStone-S1-32B), $6.1$ (Nemotron-Nano-9B-v2), $6.3$ (Phi-4-reasoning), $1.8$ (Qwen3-30B-A3B-Thinking) and $8.1$ (gpt-oss-20b) percentage points more questions than the share $(1+\hat\theta_\infty)/2$.

\paragraph{Results.} Tables~\ref{tab:llm} and~\ref{tab:H4} give the errors. At $n=40$ the global $m$ estimator has a smaller estimated risk than the majority count for seven of the ten models (for five by more than three standard errors). For the other three its risk is up to $1.9$ times that of the majority count. At $n=20$ the ratio reaches $3.3$ over all ten models. The polynomials have degree at most $9$, so the bias depends strongly on the distribution of $\hat p_j$. The localized estimator has degree $1$, and at $n=10$ its window covers almost the whole interval. There its risk exceeds that of the majority count for nine models. The NPMLE has a higher risk than the majority count in all $30$ cases. The risk of the majority count exceeds the standard deviation from sampling the questions only for Llama-3-8B with $n=10$. For $n=40$ and questions drawn from the empirical distribution of the $\hat p_j$, the absolute bias of the majority count is at most $0.034$. Its worst-case value is about $0.125$ for $\beta=L=1$, so these data are easier than the worst case of this class. For $\beta=2$, $L=1$ the worst-case value is $0.024$, so some of these data lie outside the second class.

\begin{table}[!htbp]\centering\footnotesize
\caption{Stored answers of ten language models: $128$ MATH questions (top) and $198$ GPQA-Diamond questions (bottom). Target: $\hat\theta_\infty=Q^{-1}\sum_j\sgn(2\hat p_j-1)$ with its approximate standard error, which can be several times too small for GPQA-Diamond (see ``What the errors do not contain''). Close: share of questions with $|2\hat p_j-1|\le0.1$. Other columns: risk with respect to the target for counts $S_j\sim\Bin(n,\hat p_j)$. All entries $\times100$. The global $m$ estimator is not defined for $n<16$. Gl.: global; Loc.: localized.}\label{tab:llm}
\setlength{\tabcolsep}{3.6pt}
\begin{tabular}{lrrccccccccc}\toprule
 & & & \multicolumn{4}{c}{$n=10$} & \multicolumn{5}{c}{$n=40$}\\\cmidrule(lr){4-7}\cmidrule(lr){8-12}
Model & Target (s.e.) & Close & Count & Gl.\ ($\kappa$) & Loc. & NPMLE & Count & Gl.\ ($\kappa$) & Gl.\ ($m$) & Loc. & NPMLE\\\midrule
Llama-3-8B-Instruct & $-54.7$ (1.0) & 3.9 & 2.65 & 6.09 & 10.45 & 9.57 & 1.80 & 3.24 & 1.62 & 2.36 & 4.81\\
Llama-3-70B-Instruct & $-3.1$ (0.3) & 2.3 & 2.82 & 2.04 & 1.55 & 8.95 & 1.82 & 2.03 & 1.78 & 2.61 & 4.54\\
Llama-3-8B & $-84.4$ (0.7) & 3.9 & 5.05 & 10.97 & 16.37 & 8.17 & 2.52 & 7.37 & 4.70 & 6.81 & 4.03\\
Gemma-2B & $-89.1$ (0.3) & 3.1 & 1.71 & 5.46 & 10.08 & 5.57 & 1.66 & 2.23 & 0.79 & 1.26 & 3.03\\
Gemma-7B & $-62.5$ (0.4) & 5.5 & 3.75 & 1.51 & 5.18 & 8.80 & 3.14 & 2.15 & 3.08 & 3.45 & 5.75\\
\midrule
MetaStone-S1-32B & $35.9$ (1.7) & 5.6 & 2.20 & 2.26 & 21.80 & 8.99 & 1.67 & 1.92 & 1.60 & 1.63 & 5.35\\
Nemotron-Nano-9B-v2 & $13.1$ (1.9) & 6.6 & 3.04 & 3.14 & 6.19 & 12.54 & 1.94 & 2.63 & 2.06 & 3.53 & 6.46\\
Phi-4-reasoning & $31.8$ (1.7) & 6.1 & 2.46 & 1.30 & 19.00 & 11.17 & 1.89 & 1.18 & 1.58 & 1.42 & 5.15\\
Qwen3-30B-A3B-Thinking & $43.4$ (1.1) & 2.0 & 1.40 & 0.89 & 25.25 & 4.79 & 1.08 & 0.49 & 0.69 & 0.63 & 2.30\\
gpt-oss-20b & $26.8$ (2.2) & 9.1 & 4.28 & 2.35 & 15.35 & 14.17 & 3.54 & 3.55 & 3.89 & 4.10 & 8.44\\
 \bottomrule\end{tabular}
\end{table}

\begin{table}[!htbp]\centering\footnotesize\setlength{\tabcolsep}{3.8pt}
\caption{Stored answers: risk $\times100$ with respect to the target $\hat\theta_\infty$, with the absolute bias $\times100$ in parentheses. Monte Carlo estimates ($10^4$ replicates; NPMLE $200$). ``--'': not defined for $n<16$.}\label{tab:H4}
\begin{tabular}{lrcccccc}\toprule
Model & $n$ & Count & Global ($\kappa$) & Global ($m$), $c=\frac14$ & Global ($m$), $c=1$ & Localized & NPMLE\\\midrule
Llama-3-8B-Instruct & 10 & 2.65 (1.53) & 6.09 (6.09) & -- & -- & 10.45 (10.45) & 9.57 (1.35)\\
 & 20 & 2.14 (0.89) & 6.09 (6.09) & 6.09 (6.09) & 6.09 (6.09) & 7.11 (7.11) & 6.50 (1.30)\\
 & 40 & 1.80 (0.68) & 3.24 (3.24) & 6.11 (6.11) & 1.62 (1.44) & 2.36 (2.34) & 4.81 (0.31)\\
Llama-3-70B-Instruct & 10 & 2.82 (1.87) & 2.04 (1.64) & -- & -- & 1.55 (0.79) & 8.95 (0.81)\\
 & 20 & 2.32 (1.30) & 1.79 (1.65) & 1.79 (1.65) & 1.79 (1.65) & 1.82 (1.68) & 6.73 (0.68)\\
 & 40 & 1.82 (0.75) & 2.03 (2.00) & 1.67 (1.64) & 1.78 (1.64) & 2.61 (2.61) & 4.54 (0.22)\\
Llama-3-8B & 10 & 5.05 (4.96) & 10.97 (10.97) & -- & -- & 16.37 (16.37) & 8.17 (1.36)\\
 & 20 & 3.63 (3.43) & 10.94 (10.94) & 10.94 (10.94) & 10.94 (10.94) & 11.67 (11.67) & 5.96 (1.48)\\
 & 40 & 2.52 (2.14) & 7.37 (7.37) & 10.95 (10.95) & 4.70 (4.70) & 6.81 (6.81) & 4.03 (0.07)\\
Gemma-2B & 10 & 1.71 (0.01) & 5.46 (5.46) & -- & -- & 10.08 (10.08) & 5.57 (1.86)\\
 & 20 & 1.66 (0.84) & 5.47 (5.47) & 5.47 (5.47) & 5.47 (5.47) & 5.61 (5.61) & 4.43 (1.85)\\
 & 40 & 1.66 (1.21) & 2.23 (2.23) & 5.46 (5.46) & 0.79 (0.03) & 1.26 (1.21) & 3.03 (1.50)\\
Gemma-7B & 10 & 3.75 (3.42) & 1.51 (0.55) & -- & -- & 5.18 (5.18) & 8.80 (3.41)\\
 & 20 & 3.56 (3.32) & 1.12 (0.56) & 1.12 (0.56) & 1.12 (0.56) & 1.12 (0.46) & 7.16 (1.91)\\
 & 40 & 3.14 (2.93) & 2.15 (2.13) & 0.85 (0.57) & 3.08 (3.07) & 3.45 (3.45) & 5.75 (2.63)\\
\midrule
MetaStone-S1-32B & 10 & 2.20 (1.40) & 2.26 (2.18) & -- & -- & 21.80 (21.80) & 8.99 (1.19)\\
 & 20 & 1.94 (1.20) & 2.20 (2.19) & 2.20 (2.19) & 2.20 (2.19) & 1.63 (1.59) & 6.42 (0.88)\\
 & 40 & 1.67 (0.85) & 1.92 (1.91) & 2.19 (2.19) & 1.60 (1.52) & 1.63 (1.62) & 5.35 (0.33)\\
Nemotron-Nano-9B-v2 & 10 & 3.04 (2.39) & 3.14 (3.09) & -- & -- & 6.19 (6.19) & 12.54 (0.17)\\
 & 20 & 2.44 (1.66) & 3.04 (3.04) & 3.04 (3.04) & 3.04 (3.04) & 3.97 (3.97) & 9.36 (0.07)\\
 & 40 & 1.94 (0.99) & 2.63 (2.63) & 3.05 (3.05) & 2.06 (1.98) & 3.53 (3.53) & 6.46 (0.96)\\
Phi-4-reasoning & 10 & 2.46 (1.57) & 1.30 (0.05) & -- & -- & 19.00 (19.00) & 11.17 (1.50)\\
 & 20 & 2.22 (1.51) & 0.91 (0.07) & 0.91 (0.07) & 0.91 (0.07) & 0.96 (0.46) & 7.12 (0.42)\\
 & 40 & 1.89 (1.23) & 1.18 (1.05) & 0.65 (0.07) & 1.58 (1.45) & 1.42 (1.37) & 5.15 (0.66)\\
Qwen3-30B-A3B-Thinking & 10 & 1.40 (0.61) & 0.89 (0.18) & -- & -- & 25.25 (25.25) & 4.79 (0.03)\\
 & 20 & 1.24 (0.66) & 0.63 (0.19) & 0.63 (0.19) & 0.63 (0.19) & 0.78 (0.52) & 3.29 (0.51)\\
 & 40 & 1.08 (0.66) & 0.49 (0.03) & 0.45 (0.18) & 0.69 (0.44) & 0.63 (0.47) & 2.30 (0.69)\\
gpt-oss-20b & 10 & 4.28 (4.08) & 2.35 (2.17) & -- & -- & 15.35 (15.35) & 14.17 (5.84)\\
 & 20 & 3.97 (3.81) & 2.21 (2.17) & 2.21 (2.17) & 2.21 (2.17) & 2.09 (2.05) & 10.27 (1.16)\\
 & 40 & 3.54 (3.36) & 3.55 (3.55) & 2.17 (2.17) & 3.89 (3.89) & 4.10 (4.10) & 8.44 (2.10)\\
 \bottomrule\end{tabular}
\end{table}

\subsection{A linear estimator designed for the worst case}\label{app:H:lin}

This comparison was added after the experiments above. For given $(n,Q,\beta,L)$ let $\phi$ be an odd score that minimizes
\[
 \sup_{G\in\G}\bigl|\E_G\phi(S)-\theta(G)\bigr|+\Bigl(\sup_{G\in\G}\E_G\phi(S)^2/Q\Bigr)^{1/2},
\]
and consider $Q^{-1}\sum_j\phi(S_j)$, which we call the designed estimator. For an odd $\phi$ the second supremum equals the largest variance of $\phi(S)$, because making $G$ symmetric does not change $\E_G\phi(S)^2$ and makes $\E_G\phi(S)=0$. The class $\G$ is symmetric under reflection, and Proposition~\ref{prop:designed} shows that the largest root mean squared error of the designed estimator is at most $2(1+\sqrt e)<5.3$ times the minimax value, for known $(\beta,L)$ and all $n$ and $Q$. It rests on the theorem of \citet{polyanskiywu2019}. They minimize the largest sum of absolute bias and standard deviation over $\G$. The objective here takes the two suprema separately, which costs at most a factor of two. For a bounded function $f$ on $[0,1]$, the supremum of $\E f(|Z|)$ over $\G$ is $\int\sup_{s\ge t}f(s)\,d\mu(t)$, where $\mu$ has the distribution function $\min\{Lt^\beta,1\}$. This is the known formula for a band of distribution functions \citep[see][]{utkin2009}. The minimization is therefore a finite convex program once $|z|$ is discretized. We solve it numerically without a rigorous bound for the discretization error. The majority count is a feasible score. We use $(\beta,L)\in\{(1,1),(1,2),(2,1),(2,3)\}$ throughout. All errors below are root mean squared errors and are computed from the exact law of $S_j$, without simulation.

\emph{Synthetic laws.} We take $(n,Q)\in\{(10,198),(40,198),(40,1000)\}$ and the three families of synthetic laws above with $w\in\{0.7,0.95\}$ and the same $\beta$ as in the criterion. The assumed $L$ can differ from that of the law. The designed estimator has a lower error than the majority count in $51$ of the $72$ cases and a higher one in $21$. The ratio of the errors is between about $0.54$ and $1.1$. In $12$ cases (the beta family with $L=1$) the law does not satisfy the assumed margin condition. Without them the error is lower in $40$ of the $60$ cases and higher in $20$. The reductions reach about $46\%$ and the increases about $11\%$.

\emph{Stored answers.} For the ten models, $n\in\{10,20,40\}$ and the four choices of $(\beta,L)$, the designed estimator has a higher error than the majority count in all $120$ comparisons. This holds for the given questions with target $\hat\theta_\infty$ (ratio about $1.0$ to $2.8$). It also holds if the $Q$ questions are drawn from the empirical distribution of the $\hat p_j$ and the target is $\theta$ of this distribution (ratio about $1.0$ to $1.7$). We added the second version after seeing the first, because the criterion assumes that the questions are drawn at random. In the second version the larger variance of the designed scores outweighs the reduction of the bias, if there is any. The comparison is not a test of the worst-case guarantee, because only $21$ of the $120$ combinations satisfy the assumed margin condition. For instance, all five GPQA-Diamond sets contain questions with $\hat p_j=\frac12$. In these $21$ the majority count is better as well. If the questions are drawn from the empirical distribution and the target is the value of $\hat\theta_\infty$ for the drawn questions, the designed estimator is better in one of the $120$ comparisons, by less than $1\%$. A second, independent implementation gave the same numbers of cases; the ratios differed by at most $3\%$.

\subsection{Large question pools}\label{app:H:pools}

\paragraph{Data.} A pool consists of the graded answers of one model to a set of questions. It enters only through the numbers $k_j$ of correct answers among the $N$ recorded answers to question $j$. All data are on Hugging Face, and Table~\ref{tab:H:n4} lists the $35$ pools.
\begin{itemize}
\item \emph{Big-Math} \citep{albalak2025}, \texttt{open-r1/Big-Math-RL-Verified-Processed}, revision \texttt{c79efbb6}: $N=64$ answers of Llama-3.1-8B. Every source with at least $1{,}000$ questions is one pool. We drop six questions whose share of correct answers is not a multiple of $1/64$.
\item \emph{Skywork-OR1} \citep{he2025}, \texttt{Skywork/Skywork-OR1-RL-Data}, revision \texttt{1cdedc52}: $N=16$ answers of each of three distilled versions of DeepSeek-R1 to the mathematical questions.
\item \emph{OpenMathReasoning} \citep{moshkov2025}, \texttt{nvidia/OpenMathReasoning}, revision \texttt{d3d08664}: $N=32$ answers of Qwen2.5-Math-72B-Instruct with tool use. Of the $165{,}101$ distinct questions with a recorded share, we drop $1{,}550$ that have different shares.
\item \emph{AceCode} \citep{zeng2025}, \texttt{TIGER-Lab/AceCode-87K}, revision \texttt{13216309}: $N=16$ programs per question and model. A program is correct if it passes all tests. We use the instruction-tuned Mistral, Llama 3.1 and CodeLlama models of the data set; the last one has answers to $78{,}504$ of the $87{,}149$ questions. Two Qwen2.5-Coder models were excluded in advance, because we had seen summary results of one and the other had been used to filter the tests.
\item \emph{MMLU-Pro} \citep{wang2024mmlupro}, answers of \citet{zhou2026} in \texttt{YefanZhou98/LLMVerify-Generator}, revision \texttt{baf4cd77}: $N=64$ answers of each of $15$ models to $1{,}196$ questions, a random tenth of each discipline.
\item \emph{Three sets of \citet{shi2025}}: $N=128$ answers of Qwen2.5-Math-7B to the questions of MATH \citep{hendrycks2021}, GSM8K \citep{cobbe2021} and Open-Reasoner-Zero \citep{hu2025}. They are published by \texttt{lime-nlp} as \texttt{MATH\_Difficulty} (revision \texttt{665439de}), \texttt{GSM8K\_Difficulty} (\texttt{dfc1e6e0}) and \texttt{orz\_math\_difficulty} (\texttt{9be5beb1}). The third contains $54{,}375$ distinct questions. We drop $1{,}379$ with different shares and $7{,}016$ that also occur in the first.
\end{itemize}
The pools harp, big\_math and OpenMathReasoning contain no question with $k_j=N$; for big\_math, the authors of the data set removed such easy questions. The data cards state the MIT license for AceCode and for the last two items, and CC~BY~4.0 for OpenMathReasoning. Those of Skywork-OR1 and of the processed version of Big-Math state no license. We use only the numbers of correct answers and do not redistribute the data.

\paragraph{Three definitions of the truth.} The \emph{smooth law} is the main one. The success probability has the law $Q^{-1}\sum_j\mathrm{Beta}(k_j+\frac12,N-k_j+\frac12)$, from which the questions are drawn, and the target is $\theta$ of this law. With \emph{resampled answers} the questions are fixed, and $n\le N/4$ of the $N$ recorded answers are drawn without replacement. The target is then $Q^{-1}\sum_j\sgn(2k_j-N)$, so no model for the answers is needed. This target is itself a majority count, with a bias of its own, so we use this definition only to decide which estimator is better. The smooth law has a weakness too: for small $N$ it spreads the success probabilities, which can favor pooling. If the answers to omnimath are thinned to $N=16$, the ratio of the RMSEs for $n=4$ falls from $1.36$ to $0.65$. With \emph{recorded shares}, the questions are drawn from the empirical distribution of $k_j/N$, as in the second version of Section~\ref{app:H:lin}.

\paragraph{Groups and rule.} The three pools of Skywork-OR1, the three of AceCode and the $15$ of MMLU-Pro form one group each, and every other pool is a group of its own. In a pool, an estimator is better than another one if the ratio of their RMSEs is below $0.98$, and worse if it is above $1.02$. In a group, it is better or worse if this holds for more than half of the pools. These rules were fixed before the runs. The groups are not independent: some have questions or the model in common.

\paragraph{Estimators.} The designed estimator is that of Section~\ref{app:H:lin} for $\beta=L=1$ and the $Q$ of the pool. Its RMSE and that of the majority count are computed from the exact law of the counts. We compare them with our implementations of three standard ways of pooling, whose RMSEs are Monte Carlo estimates from $200$ replicates. The first is the maximum likelihood fit of a beta-binomial law. The second is the $g$-model of \citet{efron2016}. It has the defaults of the package of \citet{narasimhan2020}, a natural spline with five degrees of freedom and penalty $c_0=1$, and the success probabilities $0.01,\dots,0.99$ of its binomial example. The third is the NPMLE of Section~\ref{app:H:est}.

\begin{table}[p]\centering\footnotesize\setlength{\tabcolsep}{4.2pt}
\caption{Question pools with $n=4$ answers per question: RMSE for $\Acc_\infty$ in percentage points, that is, $50$ times the RMSE for $\theta$. Ratio: designed estimator to majority count, computed before rounding. $N$: number of recorded answers per question. The columns for the beta-binomial fit and the $g$-model are Monte Carlo estimates ($200$ replicates).}\label{tab:H:n4}
\begin{tabular}{lrrccccccc}\toprule
 & & & \multicolumn{5}{c}{Smooth law} & \multicolumn{2}{c}{Resampled answers}\\\cmidrule(lr){4-8}\cmidrule(lr){9-10}
Pool & $Q$ & $N$ & Count & Designed & Ratio & Beta-bin. & $g$-model & Count & Designed\\\midrule
\multicolumn{10}{l}{\emph{Big-Math, by source of the questions (Llama-3.1-8B)}}\\
aops\_forum & 4{,}667 & 64 & 3.13 & 0.48 & 0.15 & 0.46 & 0.60 & 2.71 & 0.38\\
big\_math & 39{,}460 & 64 & 0.42 & 0.30 & 0.71 & 0.58 & 0.88 & 0.33 & 0.20\\
cn\_k12 & 48{,}974 & 64 & 0.84 & 0.27 & 0.32 & 0.97 & 0.34 & 0.82 & 0.16\\
gsm8k & 1{,}822 & 64 & 3.71 & 1.35 & 0.36 & 1.26 & 1.07 & 3.46 & 1.05\\
harp & 2{,}941 & 64 & 0.07 & 2.37 & 35.08 & 0.00 & 0.11 & 0.01 & 3.31\\
math & 8{,}165 & 64 & 1.74 & 0.78 & 0.45 & 1.32 & 0.80 & 1.50 & 0.49\\
olympiads & 26{,}177 & 64 & 3.06 & 0.34 & 0.11 & 1.34 & 0.53 & 2.70 & 0.19\\
omnimath & 2{,}116 & 64 & 1.18 & 1.61 & 1.36 & 1.63 & 1.25 & 0.95 & 1.96\\
openmath & 1{,}650 & 64 & 6.62 & 2.79 & 0.42 & 3.43 & 1.53 & 6.64 & 2.40\\
orca\_math & 79{,}556 & 64 & 1.26 & 0.57 & 0.45 & 0.50 & 0.51 & 1.14 & 0.54\\
\addlinespace[2pt]
\multicolumn{10}{l}{\emph{Skywork-OR1}}\\
R1-Distill-Qwen-1.5B & 105{,}055 & 16 & 0.21 & 0.17 & 0.85 & 0.62 & 0.32 & 0.22 & 0.41\\
R1-Distill-Qwen-7B & 105{,}055 & 16 & 1.19 & 0.36 & 0.30 & 2.12 & 0.45 & 0.81 & 0.08\\
R1-Distill-Qwen-32B & 105{,}055 & 16 & 1.11 & 0.38 & 0.34 & 2.26 & 0.39 & 0.67 & 0.38\\
\addlinespace[2pt]
\multicolumn{10}{l}{\emph{OpenMathReasoning}}\\
Qwen2.5-Math-72B-Instruct & 163{,}551 & 32 & 0.64 & 0.32 & 0.50 & 2.23 & 1.51 & 0.62 & 0.81\\
\addlinespace[2pt]
\multicolumn{10}{l}{\emph{AceCode}}\\
Mistral & 87{,}149 & 16 & 0.29 & 0.41 & 1.44 & 0.52 & 0.43 & 0.48 & 2.29\\
Llama-3.1 & 87{,}149 & 16 & 1.94 & 0.32 & 0.17 & 3.80 & 0.86 & 2.12 & 2.14\\
CodeLlama & 78{,}504 & 16 & 0.40 & 0.26 & 0.64 & 1.04 & 0.51 & 0.83 & 2.22\\
\addlinespace[2pt]
\multicolumn{10}{l}{\emph{MMLU-Pro}}\\
Llama-3.1-8B-Instruct & 1{,}196 & 64 & 1.87 & 1.67 & 0.89 & 2.46 & 1.70 & 1.43 & 1.01\\
Llama-3.2-3B-Instruct & 1{,}196 & 64 & 2.95 & 1.71 & 0.58 & 2.97 & 1.74 & 2.64 & 1.09\\
Llama-3.3-70B-Instruct & 1{,}196 & 64 & 1.40 & 1.73 & 1.24 & 1.38 & 1.62 & 0.91 & 1.71\\
Ministral-8B-Instruct-2410 & 1{,}196 & 64 & 2.04 & 1.62 & 0.80 & 2.07 & 1.77 & 1.49 & 1.07\\
Mistral-Small-24B-Instruct-2501 & 1{,}196 & 64 & 1.29 & 1.58 & 1.23 & 1.49 & 1.89 & 0.52 & 1.15\\
Qwen2.5-3B-Instruct & 1{,}196 & 64 & 2.19 & 1.73 & 0.79 & 2.59 & 1.86 & 1.88 & 1.12\\
Qwen2.5-72B-Instruct & 1{,}196 & 64 & 1.38 & 1.74 & 1.26 & 1.42 & 1.76 & 0.71 & 1.53\\
Qwen2.5-7B-Instruct & 1{,}196 & 64 & 1.41 & 1.61 & 1.14 & 1.44 & 1.75 & 1.22 & 1.23\\
Qwen3-32B & 1{,}196 & 64 & 1.25 & 1.64 & 1.30 & 1.15 & 1.59 & 0.62 & 1.53\\
Qwen3-4B & 1{,}196 & 64 & 1.35 & 1.56 & 1.16 & 1.26 & 1.53 & 0.47 & 0.87\\
Qwen3-8B & 1{,}196 & 64 & 1.46 & 1.80 & 1.23 & 1.34 & 1.89 & 0.90 & 1.60\\
Gemma-2-27b-it & 1{,}196 & 64 & 1.39 & 1.64 & 1.18 & 1.32 & 1.65 & 0.49 & 0.93\\
Gemma-2-2b-it & 1{,}196 & 64 & 2.29 & 1.56 & 0.68 & 2.70 & 1.71 & 1.81 & 0.95\\
Gemma-2-9b-it & 1{,}196 & 64 & 1.55 & 1.58 & 1.02 & 1.70 & 1.67 & 0.89 & 0.82\\
GPT-4o & 1{,}196 & 64 & 1.39 & 1.84 & 1.33 & 1.26 & 1.70 & 0.64 & 1.60\\
\addlinespace[2pt]
\multicolumn{10}{l}{\emph{Difficulty data sets of Shi et al. (Qwen2.5-Math-7B)}}\\
MATH & 12{,}500 & 128 & 2.77 & 0.66 & 0.24 & 3.33 & 1.19 & 2.58 & 0.40\\
GSM8K & 8{,}792 & 128 & 5.71 & 1.67 & 0.29 & 3.79 & 1.00 & 5.62 & 1.41\\
Open-Reasoner-Zero & 45{,}980 & 128 & 1.12 & 0.32 & 0.29 & 2.22 & 1.27 & 1.12 & 0.21\\
 \bottomrule\end{tabular}
\end{table}

\begin{table}[!htbp]\centering\footnotesize
\caption{Number of groups in which the designed estimator is better or worse than the majority count, for $n$ answers per question. The remaining groups are neither. Median ratio: median over the groups of the median ratio of the RMSEs within a group. Resampling requires $n\le N/4$; it was not computed for $n=32$, where only three pools qualify.}\label{tab:H:byn}
\begin{tabular}{llccccc}\toprule
Truth & & $n=2$ & $n=4$ & $n=8$ & $n=16$ & $n=32$\\\midrule
Smooth law & better & 11 & 14 & 13 & 5 & 1\\
 & worse & 6 & 3 & 4 & 11 & 16\\
 & groups & 17 & 17 & 17 & 17 & 17\\
 & median ratio & 0.57 & 0.42 & 0.66 & 1.23 & 1.33\\
\addlinespace[2pt]
Resampled answers & better & 11 & 12 & 9 & 3 & --\\
 & worse & 6 & 5 & 6 & 10 & --\\
 & groups & 17 & 17 & 15 & 14 & --\\
\addlinespace[2pt]
Recorded shares & better & 11 & 12 & 11 & 5 & 2\\
 & worse & 6 & 4 & 6 & 11 & 14\\
 & groups & 17 & 17 & 17 & 17 & 17\\
 \bottomrule\end{tabular}
\end{table}

\paragraph{Results.} Tables~\ref{tab:H:n4} and~\ref{tab:H:byn} compare the designed estimator with the majority count. Under the smooth law with $n=4$ it is worse in three groups: harp, omnimath and MMLU-Pro. In harp no question has more than $6$ correct answers out of $64$, so the majority count makes almost no error. In MMLU-Pro the majority count has the smaller absolute bias in $8$ of the $15$ pools, because its errors on the two sides of $\frac12$ nearly cancel. All three groups have fewer than $3{,}000$ questions. For OpenMathReasoning and AceCode the smooth law and the resampled answers lead to opposite conclusions. For $n\ge16$ the majority count is better in most groups at the sizes of the pools. Table~\ref{tab:H:byq} shows how this changes with $Q$. On a grid of $21$ sizes from $10$ to $10^6$, the designed estimator is better in more than half of the groups from $Q=1{,}000$ on for $n=4$, from $17{,}783$ for $n=8$ and from $562{,}341$ for $n=16$. If all $215{,}602$ questions of Big-Math are taken as one pool, which we do not count as a group, the majority count is better for $n=4$: its RMSE under the smooth law is $0.14$ instead of $0.18$ percentage points. There its errors for the different sources partly cancel.

\begin{table}[!htbp]\centering\footnotesize
\caption{Number of the $17$ groups in which the designed estimator is better or worse than the majority count if $Q$ questions are drawn from the smooth law of each pool. The designed estimator uses $\beta=L=1$ and the $Q$ of the column.}\label{tab:H:byq}
\begin{tabular}{llcccc}\toprule
$n$ & & $Q=10^3$ & $Q=10^4$ & $Q=10^5$ & $Q=10^6$\\\midrule
$4$ & better & 9 & 13 & 14 & 14\\
 & worse & 7 & 3 & 3 & 3\\
$8$ & better & 5 & 7 & 15 & 16\\
 & worse & 12 & 9 & 2 & 1\\
$16$ & better & 2 & 5 & 6 & 13\\
 & worse & 15 & 11 & 11 & 4\\
 \bottomrule\end{tabular}
\end{table}

The smooth laws of all $35$ pools satisfy the condition \eqref{eq:margin} with $\beta=L=1$, checked on a grid of $t\ge0.01$. The designed estimator is better in most groups for other classes as well. For $n=4$ and $(\beta,L)=(1,2)$, $(2,1)$ and $(2,3)$ the designed estimator is better in $11$, $15$ and $12$ groups under the smooth law and in $10$, $13$ and $11$ with resampled answers.

\emph{Other estimators.} Under the smooth law with $n=4$ the designed estimator is better than the beta-binomial fit in $11$ groups and worse in $5$. The numbers for the $g$-model are $10$ and $6$. For $n=16$ they are $15$ and $1$ for the beta-binomial fit, $8$ and $9$ for the $g$-model and $16$ and $1$ for the NPMLE. For $n=2$, $4$ and $8$ the NPMLE is not unique in $33$, $34$ and $26$ of the $35$ pools: the three starting points lead to values of $\theta(\hat G)$ that differ by more than $0.01$ on average. The global $\kappa$ and the localized estimators of Section~\ref{app:H:est}, run with $\beta=2$ and the tuned constants, are each better than the majority count in one group for $n=4$ and worse in the other $16$. In most pools of MMLU-Pro the comparisons of the beta-binomial fit with the majority count and of the $g$-model with the designed estimator are within the simulation error. For harp $19$ of the $200$ beta-binomial fits did not converge and are left out.

\emph{Two runs.} The experiment was done in two runs. The first covers Big-Math, Skywork-OR1 and OpenMathReasoning ($12$ groups). Its main case $n=4$ was chosen after a pilot on seven of these groups, in all of which the designed estimator was better. The counts of four other groups had also been seen. In the $10$ groups outside the pilot it is better in $7$ under the smooth law and in $5$ also with resampled answers. The second run repeats the comparison on the other $5$ groups. There the designed estimator with $n=4$ is better in $4$ groups under the smooth law and in $3$ of them also with resampled answers. The criterion fixed in advance, four groups under both definitions, was not met. We also tried a score designed for $\sqrt Q$ instead of $Q$ questions in the second run. It did not meet this criterion against the majority count for $n=4$, $8$ or $16$ either. Under the smooth law it is better than the original score in all five groups for $n=16$ and worse in $3$ of them for $n=4$.

\paragraph{A fixed number of answers.} Table~\ref{tab:H:alloc} concerns a total of $100{,}000$ answers, with $Q=\lfloor10^5/n\rfloor$ questions drawn from the smooth law. For the majority count we try every $n$ from $1$ to $255$. For the designed estimator we try $23$ values from $1$ to $127$, with the score for the nearest of $21$ sizes between $10$ and $10^6$. The best $n$ depends on the unknown law, so the table shows what is possible and not a rule for choosing $n$. If questions can be added freely, the designed estimator is better in $14$ groups and worse in $2$, with a median ratio of $0.74$. If $Q$ is at most the size of the pool, the numbers are $10$, $7$ and $0.93$. The median of the best $n$ over all $17$ groups is $4$ instead of $13$ if questions can be added freely and $9$ instead of $21$ if they cannot. Without harp, where the best $n$ of the designed estimator is the end of its grid, the best $n$ of the designed estimator is the smaller one in $15$ and $10$ groups, respectively. With a total of $10^6$ answers the designed estimator is better in $11$ groups and worse in $6$ if questions can be added freely. If $Q$ is limited, it is worse in all $11$ groups with enough questions for a comparison. With recorded shares as the truth and $100{,}000$ answers, the designed estimator is better in $13$ groups and worse in $4$ if questions can be added freely, and better in $8$ and worse in $9$ if $Q$ is limited and the questions are drawn from the pool without replacement.

\begin{table}[!htbp]\centering\footnotesize\setlength{\tabcolsep}{4pt}
\caption{Total of $100{,}000$ answers under the smooth law: the best number $n$ of answers per question and the RMSE for $\Acc_\infty$ in percentage points that it gives. Limited: $Q$ is at most the size of the pool. Ratio: designed estimator to majority count, computed before rounding; ``--'': both errors are below $0.005$, and the best $n$ of the majority count is then large but not determined numerically. Groups of several pools: medians.}\label{tab:H:alloc}
\begin{tabular}{lcccccccccc}\toprule
 & \multicolumn{5}{c}{Questions unlimited} & \multicolumn{5}{c}{Questions limited}\\\cmidrule(lr){2-6}\cmidrule(lr){7-11}
 & \multicolumn{2}{c}{Best $n$} & \multicolumn{2}{c}{RMSE} & & \multicolumn{2}{c}{Best $n$} & \multicolumn{2}{c}{RMSE} & \\
Group & Count & Designed & Count & Designed & Ratio & Count & Designed & Count & Designed & Ratio\\\midrule
aops\_forum & 35 & 4 & 0.46 & 0.23 & 0.49 & 35 & 24 & 0.46 & 0.54 & 1.18\\
big\_math & 5 & 1 & 0.40 & 0.19 & 0.46 & 5 & 4 & 0.40 & 0.37 & 0.93\\
cn\_k12 & 9 & 4 & 0.58 & 0.37 & 0.64 & 9 & 4 & 0.58 & 0.37 & 0.64\\
gsm8k & 33 & 9 & 0.65 & 0.62 & 0.95 & 55 & 63 & 0.73 & 0.92 & 1.26\\
harp & -- & 127 & 0.00 & 0.00 & -- & -- & 127 & 0.00 & 0.00 & --\\
math & 15 & 6 & 0.69 & 0.54 & 0.79 & 15 & 16 & 0.69 & 0.91 & 1.32\\
olympiads & 27 & 4 & 0.63 & 0.35 & 0.55 & 27 & 4 & 0.63 & 0.35 & 0.55\\
omnimath & 13 & 5 & 0.42 & 0.44 & 1.05 & 48 & 63 & 0.67 & 0.84 & 1.25\\
openmath & 50 & 16 & 1.08 & 1.05 & 0.98 & 62 & 63 & 1.10 & 1.27 & 1.16\\
orca\_math & 11 & 1 & 0.63 & 0.30 & 0.48 & 11 & 2 & 0.63 & 0.33 & 0.52\\
Skywork-OR1 (3 models) & 11 & 3 & 0.59 & 0.36 & 0.73 & 11 & 3 & 0.59 & 0.36 & 0.73\\
OpenMathReasoning & 7 & 3 & 0.54 & 0.45 & 0.83 & 7 & 3 & 0.54 & 0.45 & 0.83\\
AceCode (3 models) & 3 & 3 & 0.43 & 0.43 & 0.74 & 3 & 3 & 0.43 & 0.43 & 0.74\\
MMLU-Pro (15 models) & 9 & 6 & 0.53 & 0.46 & 0.83 & 84 & 95 & 1.37 & 1.58 & 1.14\\
MATH (Qwen2.5-Math-7B) & 21 & 4 & 0.77 & 0.57 & 0.74 & 21 & 9 & 0.77 & 0.71 & 0.93\\
GSM8K (Qwen2.5-Math-7B) & 43 & 16 & 0.97 & 0.95 & 0.97 & 43 & 16 & 0.97 & 0.95 & 0.97\\
Open-Reasoner-Zero & 11 & 4 & 0.69 & 0.41 & 0.59 & 11 & 4 & 0.69 & 0.41 & 0.59\\
 \bottomrule\end{tabular}
\end{table}

\subsection{Worst-case errors}\label{app:H:worst}

\begin{figure}[!htbp]\centering
\includegraphics[width=0.55\textwidth]{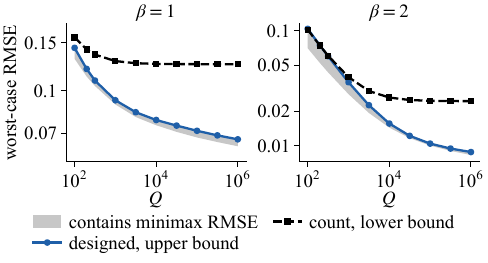}
\caption{Bounds for the largest RMSE for $\theta$ over $\G$, for $n=40$ and $L=1$, computed at the marked values of $Q$. The dashed line is a lower bound for the majority count (``count''). The gray band lies between a lower bound for all estimators and the upper bound for the designed estimator. All axes are logarithmic, and the vertical scales differ.}\label{fig:worst}
\end{figure}

Figure~\ref{fig:worst} and Tables~\ref{tab:H5} and~\ref{tab:H6} contain bounds for the largest RMSE over $\G$. The computation uses no data and no random numbers. The sizes and the four classes were fixed before the final run, and all $80$ cases are reported. Figure~\ref{fig:worst} shows the two classes with $L=1$. One of them, $\beta=2$, is the class in which the majority count does best. The designed estimator is that of Section~\ref{app:H:lin}. All bounds hold for the class $\G$ itself and not only for a discretized version, up to floating-point rounding.

\emph{Upper bounds.} For an odd score $\phi$ the squared RMSE is at most $B^2+V^2$ with $B:=\sup_{G\in\G}\E e(|Z|)$, $e(z):=|\E[\phi(S)\mid Z=z]-1|$, and $V^2:=\sup_{G\in\G}\E_G\phi(S)^2/Q$. We evaluate both suprema with the formula of Section~\ref{app:H:lin} on $2\cdot10^5$ cells and use an upper bound on each cell. If $f(z)=\E[\psi(S)\mid Z=z]$, then on a cell of width $h$ the function $f$ is at most its larger endpoint value plus $\frac{h^2}8\cdot\frac{n(n-1)}4\max_k|\psi(k+2)-2\psi(k+1)+\psi(k)|$.

\emph{Lower bounds for one estimator.} We compute the RMSE at a law in $\G$. Under this law $|Z|$ has the distribution function $\min\{Lt^\beta,1\}$, up to a discretization that keeps the law in $\G$. The sign of $Z$ is positive if $|Z|\le\tau$ and random otherwise. We take the best $\tau$ on a grid.

\emph{Lower bound for all estimators.} Let $G\in\G$ with $\theta(G)>0$, let $G^-$ be its reflection at $0$, and let $\rho$ be the sum over $k$ of the geometric means of the two probabilities of $S=k$. Let $p$ and $p^-$ be the probabilities of the $Q$ counts under $G$ and $G^-$. If the two laws have prior probability $\frac12$ each, the Bayes risk for the squared error is $2\theta(G)^2\sum pp^-/(p+p^-)\ge\theta(G)^2\rho^{2Q}$ by the Cauchy--Schwarz inequality. So every estimator has an RMSE of at least $\theta(G)\rho^Q$ under one of the two laws. A convex program proposes $G$, and we evaluate the bound at a law that satisfies the margin condition exactly. This also bounds the designed estimator, and the tables give the larger of its two lower bounds.

\emph{Results.} The designed estimator has a smaller worst-case error than the majority count in $78$ of the $80$ cases. For $(n,Q,\beta,L)=(40,100,2,1)$ the majority count has the smaller one, and for $(40,198,2,1)$ the bounds do not decide. For each $n$ and each class the ratio of the lower bound for the majority count to the upper bound for the designed estimator increases with $Q$. At $Q=10^6$ it is between $1.73$ and $3.03$. The bounds for the minimax RMSE differ by at most $10\%$ for $\beta=1$ and by at most $48\%$ for $\beta=2$.

\emph{Comparison with the rate.} Let $R$ be the rate \eqref{eq:intro} without constants. For $L=1$ and $Q$ from $10^2$ to $10^6$ the bounds place the ratio of the minimax RMSE to $R$ in $[1.40,1.63]$ ($n=10$) and $[1.31,1.80]$ ($n=40$) for $\beta=1$. For $\beta=2$ the intervals are $[1.01,4.34]$ and $[0.70,5.23]$. For $L=2$, $\beta=1$ the intervals are $[2.42,2.81]$ and $[2.07,3.10]$; for $L=3$, $\beta=2$ they are $[1.71,10.69]$ and $[0.91,14.30]$. For the majority count and $n=40$ the ratio increases with $Q$ in all four classes. From $Q=10^2$ to $Q=10^6$ it grows by a factor of about $1.9$ ($L=1$) and $2.3$ ($L=2$) for $\beta=1$, and about $14$ ($L=1$) and $36$ ($L=3$) for $\beta=2$. The ratio of the minimax RMSE to the spectral formula $\Psi_\beta$ of Section~\ref{app:A:conj} lies in $[0.41,0.90]$ ($n=10$) and $[0.39,0.79]$ ($n=40$) for $\beta=L=1$. For $\beta=2$, $L=1$ the intervals are $[0.35,1.08]$ and $[0.34,0.66]$. For $L=2$, $\beta=1$ the intervals are $[0.67,1.54]$ and $[0.62,1.50]$; for $L=3$, $\beta=2$ they are $[0.60,2.47]$ and $[0.49,1.81]$. So the minimax RMSE follows the rate more closely for $\beta=1$. For $\beta=2$ it is closer in shape to $\Psi_\beta$ at these sizes. This is compatible with Corollary~\ref{cor:conj}, which concerns the limit of large $n$ with $Q$ just above $n^\beta$.

\begin{table}[!ht]\centering\footnotesize\setlength{\tabcolsep}{4pt}
\caption{Bounds for the worst-case RMSE $\times100$ of the tuned global $m$ estimator over $\G$ for $n=40$ and $L=1$. Lower bounds are rounded down and upper bounds up.}\label{tab:H7}
\begin{tabular}{rcccccccccc}\toprule
$Q$ & $100$ & $198$ & $316$ & $1\,000$ & $3\,162$ & $10\,000$ & $31\,623$ & $100\,000$ & $316\,228$ & $1\,000\,000$\\\midrule
$\beta=1$ & 22.8--24.0 & 22.1--22.9 & 21.9--22.5 & 21.7--22.0 & 21.7--21.9 & 21.7--21.8 & 21.7--21.8 & 21.7--21.8 & 21.7--21.8 & 21.7--21.8\\
$\beta=2$ & 11.4--12.4 & 9.4--10.2 & 8.5--9.3 & 7.5--8.0 & 7.3--7.6 & 7.3--7.5 & 7.3--7.4 & 7.3--7.4 & 7.3--7.4 & 7.3--7.4\\
 \bottomrule\end{tabular}
\end{table}

\emph{The tuned global estimator.} For the global $m$ estimator with $c=1$, $n=40$ and $L=1$, Table~\ref{tab:H7} gives the same two bounds. These cases were added after the $80$ cases above. In all twenty the worst-case RMSE is larger than for the majority count (Tables~\ref{tab:H5} and~\ref{tab:H6}). The nominal degree is capped at $\lfloor n/4\rfloor=10$ there (actual degree $9$), so the bias does not decrease with $Q$.

\newcommand{\worstcap}[1]{Bounds for the worst-case RMSE $\times100$ over $\G$, $\beta=#1$. Lower bounds are rounded down and upper bounds up.}
\newcommand{\worsthead}[2]{ & & \multicolumn{3}{c}{$L=#1$} & \multicolumn{3}{c}{$L=#2$}\\\cmidrule(lr){3-5}\cmidrule(lr){6-8}
$n$ & $Q$ & All estimators & Designed & Majority count & All estimators & Designed & Majority count\\\midrule}
\begin{table}[!htbp]\centering\footnotesize
\caption{\worstcap{1} ``All estimators'' is a lower bound for the minimax RMSE.}\label{tab:H5}
\begin{tabular}{rrcccccc}\toprule \worsthead12
10 & 100 & 20.91 & 20.91--21.71 & 25.94--26.57 & 34.30 & 34.30--35.83 & 47.90--48.37\\
 & 198 & 19.19 & 19.19--19.80 & 25.26--25.62 & 32.04 & 32.04--33.37 & 47.61--47.86\\
 & 316 & 18.32 & 18.32--18.82 & 25.00--25.25 & 30.84 & 30.84--32.21 & 47.50--47.66\\
 & 1\,000 & 16.64 & 16.64--17.44 & 24.72--24.82 & 29.00 & 29.00--30.03 & 47.38--47.44\\
 & 3\,162 & 15.46 & 15.46--16.46 & 24.64--24.68 & 27.52 & 27.52--28.94 & 47.34--47.36\\
 & 10\,000 & 14.70 & 14.70--15.36 & 24.61--24.63 & 26.04 & 26.04--28.10 & 47.32--47.34\\
 & 31\,623 & 14.32 & 14.32--14.70 & 24.61--24.62 & 24.94 & 24.94--26.68 & 47.32--47.33\\
 & 100\,000 & 14.17 & 14.17--14.39 & 24.61--24.62 & 24.47 & 24.47--25.22 & 47.32--47.33\\
 & 316\,228 & 14.11 & 14.11--14.25 & 24.60--24.62 & 24.31 & 24.31--24.59 & 47.32--47.33\\
 & 1\,000\,000 & 14.07 & 14.07--14.20 & 24.60--24.61 & 24.22 & 24.22--24.44 & 47.32--47.33\\
\addlinespace[2pt]
40 & 100 & 13.12 & 14.08--14.39 & 15.71--16.04 & 20.79 & 20.96--21.73 & 26.31--27.00\\
 & 198 & 11.29 & 11.68--12.05 & 14.20--14.42 & 18.86 & 18.86--19.58 & 25.64--26.06\\
 & 316 & 10.42 & 10.53--10.93 & 13.59--13.75 & 17.90 & 17.90--18.56 & 25.40--25.70\\
 & 1\,000 & 8.92 & 8.92--9.25 & 12.86--12.93 & 16.09 & 16.09--16.79 & 25.15--25.27\\
 & 3\,162 & 8.02 & 8.02--8.36 & 12.63--12.67 & 14.95 & 14.95--15.67 & 25.09--25.14\\
 & 10\,000 & 7.48 & 7.48--7.83 & 12.56--12.58 & 14.10 & 14.10--14.89 & 25.07--25.09\\
 & 31\,623 & 7.07 & 7.07--7.47 & 12.54--12.55 & 13.40 & 13.40--14.20 & 25.07--25.08\\
 & 100\,000 & 6.75 & 6.75--7.15 & 12.53--12.55 & 12.83 & 12.83--13.62 & 25.06--25.08\\
 & 316\,228 & 6.49 & 6.49--6.88 & 12.53--12.54 & 12.36 & 12.36--13.14 & 25.06--25.08\\
 & 1\,000\,000 & 6.26 & 6.26--6.65 & 12.53--12.54 & 11.95 & 11.95--12.72 & 25.06--25.07\\
 \bottomrule\end{tabular}
\end{table}
\begin{table}[!htbp]\centering\footnotesize
\caption{\worstcap{2} ``All estimators'' is a lower bound for the minimax RMSE. $^*$: the majority count has the smaller worst-case error; $^\circ$: not decided; in all other cases the designed estimator has the smaller one.}\label{tab:H6}
\begin{tabular}{rrcccccc}\toprule \worsthead13
10 & 100 & 10.11 & 11.82--12.16 & 12.82--13.52 & 17.18 & 17.53--18.65 & 26.40--27.64\\
 & 198 & 8.29 & 9.08--9.45 & 11.04--11.54 & 15.03 & 15.03--15.99 & 26.08--26.73\\
 & 316 & 7.35 & 7.72--8.13 & 10.31--10.70 & 13.96 & 13.96--14.70 & 25.96--26.37\\
 & 1\,000 & 5.70 & 5.70--6.09 & 9.45--9.63 & 12.15 & 12.15--12.68 & 25.82--25.96\\
 & 3\,162 & 4.74 & 4.74--4.95 & 9.19--9.27 & 10.88 & 10.88--11.67 & 25.77--25.82\\
 & 10\,000 & 4.19 & 4.19--4.34 & 9.11--9.15 & 9.79 & 9.79--10.69 & 25.76--25.78\\
 & 31\,623 & 3.92 & 3.92--4.04 & 9.09--9.11 & 9.08 & 9.08--9.58 & 25.75--25.77\\
 & 100\,000 & 3.82 & 3.82--3.89 & 9.09--9.10 & 8.78 & 8.78--9.02 & 25.75--25.76\\
 & 316\,228 & 3.78 & 3.78--3.83 & 9.09--9.10 & 8.68 & 8.68--8.81 & 25.75--25.76\\
 & 1\,000\,000 & 3.77 & 3.77--3.81 & 9.09--9.10 & 8.64 & 8.64--8.74 & 25.75--25.76\\
\addlinespace[2pt]
40 & 100 & 7.04 & 10.34--10.37 & 10.19--10.30$^{*}$ & 9.17 & 11.37--11.56 & 11.82--12.40\\
 & 198 & 5.24 & 7.44--7.48 & 7.43--7.52$^{\circ}$ & 7.29 & 8.60--8.80 & 9.74--10.20\\
 & 316 & 4.33 & 5.96--6.00 & 6.05--6.14 & 6.32 & 7.17--7.38 & 8.85--9.23\\
 & 1\,000 & 2.80 & 3.52--3.57 & 3.94--4.00 & 4.70 & 4.87--5.13 & 7.77--7.98\\
 & 3\,162 & 1.92 & 2.18--2.26 & 2.99--3.02 & 3.77 & 3.77--3.98 & 7.43--7.53\\
 & 10\,000 & 1.43 & 1.47--1.57 & 2.62--2.64 & 3.21 & 3.21--3.37 & 7.34--7.39\\
 & 31\,623 & 1.16 & 1.16--1.22 & 2.49--2.51 & 2.85 & 2.85--3.02 & 7.32--7.34\\
 & 100\,000 & 1.00 & 1.00--1.05 & 2.45--2.46 & 2.59 & 2.59--2.78 & 7.31--7.33\\
 & 316\,228 & 0.90 & 0.90--0.95 & 2.44--2.45 & 2.40 & 2.40--2.58 & 7.31--7.32\\
 & 1\,000\,000 & 0.83 & 0.83--0.89 & 2.44--2.45 & 2.24 & 2.24--2.42 & 7.31--7.32\\
 \bottomrule\end{tabular}
\end{table}

\section{A confidence interval without a margin condition}\label{app:I}

In this section $\mathcal P$ is the set of all laws on $[-1,1]$, and $\theta(G)=\int\sgn\,dG$ with $\sgn0=0$ for every $G\in\mathcal P$. Atoms at $0$ are allowed. Theorem~\ref{m:CI} is contained in Theorem~\ref{thm:CI}. The constants $c_1,c_2,\gamma$, the split, the window $\Win$ and $\delta$ are those of Section~\ref{app:S:est}, and $P^*_K$ is the polynomial of Lemma~\ref{lem:allr}.

\begin{theorem}\label{thm:CI}
Let $0<\alpha<1$. There is an interval $\mathcal C_\alpha=\mathcal C_\alpha(S_1,\dots,S_Q)\subseteq[-1,1]$, computable from $n$, $Q$, $\alpha$ and the counts, with the following properties.

(a) $\P_G(\theta(G)\in\mathcal C_\alpha)\ge1-\alpha$ for all $n,Q\ge1$ and all $G\in\mathcal P$.

(b) For every $\beta>0$ and $L\ge1$ there is $C=C(\beta,L,\alpha)$ such that, for all $n,Q\ge1$, $\sup_{G\in\G}\E_G|\mathcal C_\alpha|\le C\,\risk_{Q,n}$.

(c) Let $\alpha<1/2$, $\beta>0$ and $L\ge1$. There is $c=c(\beta,L)>0$ such that every interval $\mathcal C=\mathcal C(S_1,\dots,S_Q)$, possibly randomized, with $\inf_{G\in\G}\P_G(\theta(G)\in\mathcal C)\ge1-\alpha$ satisfies $\sup_{G\in\G}\E_G|\mathcal C|\ge c(1-2\alpha)^2\risk_{Q,n}$, for all $n,Q\ge1$.
\end{theorem}

\subsection{A minorant and a majorant of the sign}

\begin{lemma}\label{lem:sandwich}
For every $K\ge1$ and $x\in[-1,1]$, $0\le P^*_K(x)\sgn x\le1$. Consequently, with $R_K:=1-(P^*_K)^2$,
\begin{equation}\label{eq:sandwich}
 P^*_K-R_K\ \le\ \sgn\ \le\ P^*_K+R_K\quad\text{on }[-1,1],\qquad 0\le R_K(x)\le2\,|P^*_K(x)-\sgn x|\ \ (x\ne0).
\end{equation}
\end{lemma}
\begin{proof}
The upper bound is part of Lemma~\ref{lem:allr}. For the lower bound write $J(u)=\sum_{|k|\le K}\jmath_ke^{iku}$ for the kernel in the proof of that lemma, with $\jmath_0=1$. The coefficients of the Fej\'er kernel of degree $q-1$ are $(1-|k|/q)_+$, which is a mixture with nonnegative weights of indicators of symmetric integer intervals. The convolution of two such indicators is symmetric and nonincreasing in $|k|$. Hence the coefficients of a product of Fej\'er kernels have this property, so $\jmath_k=\jmath_{-k}\ge\jmath_{k+1}\ge0$ for $k\ge0$, where $\jmath_k:=0$ for $|k|>K$. The Fourier series of $f=\sgn\cos$ is $\frac4\pi\sum_{k\ \mathrm{odd}\ge1}\frac{\sin(k\pi/2)}k\cos k\vartheta$. For $\vartheta=\pi/2-a$ with $0\le a\le\pi/2$ we have $\sin(k\pi/2)\cos(k\vartheta)=\sin(k\pi/2)^2\sin(ka)=\sin(ka)$ for odd $k$, so
\[
 P^*_K(\sin a)=\frac4\pi\sum_{k\ \mathrm{odd}\ge1}\jmath_k\frac{\sin ka}k .
\]
For odd $k$ let $\Sigma_k(a):=\sum_{j\ \mathrm{odd}\le k}\frac{\sin ja}j=\int_0^a\frac{\sin((k+1)t)}{2\sin t}\,dt$. On $(0,\pi/2]$ the factor $1/\sin t$ is positive and decreasing, so the integrals over successive half-periods of $\sin((k+1)t)$ alternate in sign, start positive and decrease in absolute value. Hence $\Sigma_k(a)\ge0$. Summation by parts gives $\sum_{k\ \mathrm{odd}}\jmath_k\frac{\sin ka}k=\sum_{k\ \mathrm{odd}}(\jmath_k-\jmath_{k+2})\Sigma_k(a)\ge0$. As $P^*_K$ is odd, the first claim follows.

For $x\ne0$ let $p:=P^*_K(x)\sgn x\in[0,1]$. Then $|P^*_K(x)-\sgn x|=1-p\le1-p^2\le2(1-p)$. At $x=0$ the three functions in \eqref{eq:sandwich} are $-1$, $0$ and $1$.
\end{proof}

\subsection{The interval}

Let first $n\ge10$ and $e^8\le Q\le e^n$. Let $K:=\lceil c_2\log Q\rceil$, so $1\le K\le2c_2\log Q$, and $2K\le n/4+2\le N$. Let $\Ploc(z):=P^*_K(z/(4\delta))$, and let $U$ be the statistic of Section~\ref{app:S:est} for this polynomial. As in the proof of Corollary~\ref{cor:free}, Lemmas~\ref{lem:coef} and~\ref{lem:loc}, the bounds \eqref{eq:star}, \eqref{eq:inwin} and \eqref{eq:offwin}, and Step~2 of the proof of Theorem~\ref{thm:S} hold for this polynomial and all $Q\ge e^8$. The bounds given $z$ do not involve $G$, so they also hold for laws with an atom at $0$. Write $R_K(x)=\sum_{k\le2K}r_kx^k$ and
\[
 V:=\sum_{k\le2K}r_k(4\delta)^{-k}\Us_k,\qquad\text{so that}\quad\E[V\mid z]=1-\Ploc(z)^2 .
\]
Put $T^\pm:=\ind_\Win(U\pm V)+\ind_{\Win^c}\sgn(\hat Z^1)$, $T^0:=\ind\{|\hat Z^1|\le6\delta\}$, and let $\phi^\pm(s):=\E[T^\pm\mid S=s]$ and $\phi^0(s):=\E[T^0\mid S=s]$. These are three explicit functions on $\{0,\dots,n\}$, and $\phi^-(s)=-\phi^+(n-s)$. Let $\bar\phi^\bullet:=Q^{-1}\sum_j\phi^\bullet(S_j)$ and
\[
 \varepsilon_Q:=34\,Q^{-1.12},\qquad
 \hat v:=1.2+127\,Q^{0.451}\Bigl(2\bar\phi^0+\frac{8\log(3/\alpha)}Q\Bigr),\qquad
 \hat t:=\sqrt{\frac{3\hat v}{\alpha Q}} .
\]
The interval is
\begin{equation*}
 \mathcal C_\alpha:=\bigl[\bar\phi^--\varepsilon_Q-\hat t,\ \bar\phi^++\varepsilon_Q+\hat t\bigr]\cap[-1,1],
\end{equation*}
with $\mathcal C_\alpha:=\emptyset$ and $|\mathcal C_\alpha|:=0$ if the endpoints cross or the intersection is empty.
If $n\le9$ or $Q<e^8$, let $\mathcal C_\alpha:=[-1,1]$. If $n\ge10$ and $Q>e^n$, use the first $\lfloor e^n\rfloor\ge e^8$ questions.

\subsection{Two lemmas}

\begin{lemma}[one-sided bias]\label{lem:onesided}
Let $n\ge10$ and $e^8\le Q\le e^n$. For every $z\in[-1,1]$,
$\E[T^-\mid z]-\varepsilon_Q\le\sgn z\le\E[T^+\mid z]+\varepsilon_Q$.
\end{lemma}
\begin{proof}
By symmetry it suffices to treat $T^+$. Let $\pi=\pi(z)=\P(\Win\mid z)$ and $p:=\Ploc(z)$. The halves are independent given $z$, so
\[
 \E[T^+\mid z]-\sgn z=\pi\,(p-\sgn z+1-p^2)+\mu(z),\qquad\mu(z):=\E[(\sgn\hat Z^1-\sgn z)\ind_{\Win^c}\mid z].
\]
By Lemma~\ref{lem:loc}(b), $|\mu(z)|\le4Q^{-1.35}$ for $z\ne0$, and $\mu(0)=0$ because $\hat Z^1$ is symmetric given $z=0$. If $|z|\le4\delta$, the bracket is nonnegative by \eqref{eq:sandwich}. If $|z|>4\delta$, it is at least $p-p^2\ge-\frac12(1+3p^2)$. By Jensen's inequality $p^2\le\E[U^2\mid z]$, so Lemma~\ref{lem:loc}(a) and \eqref{eq:offwin} give
$\frac\pi2(1+3p^2)\le Q^{-1.35}+26.1\,Q^{\gamma-1.35}$. In total the deficit is at most $31.1\,Q^{\gamma-1.35}\le\varepsilon_Q$.
\end{proof}

\begin{lemma}[second moments]\label{lem:Vmoment}
Let $n\ge10$ and $e^8\le Q\le e^n$, and let $\gamma_2:=2c_2[2\log(1+\sqrt2)+\log(1+\frac1{24})]\le0.451$. Then $\E[V^2\mid z]\le53.8\,Q^{\gamma_2}$ for $|z|\le4\delta$, and $\pi(z)\E[V^2\mid z]\le107.6\,Q^{\gamma_2-1.35}$ for $|z|>4\delta$. Consequently, for every $G\in\mathcal P$, with $p_G:=G([-4\delta,4\delta])$,
\[
 \E_G(T^\pm)^2\le1.2+125\,Q^{0.451}p_G .
\]
\end{lemma}
\begin{proof}
\emph{Coefficients.} Let $(P^*_K)^2=\sum_{\ell\ \mathrm{even}\le2K}b_\ell\Cheb_\ell$. This function has values in $[0,1]$, so $b_0\in[0,1]$ and $|b_\ell|\le2$ for $\ell\ge2$. The coefficient of $\Cheb_0$ in $R_K$ is $1-b_0\in[0,1]$. For even $\ell$ and $\rho>0$, $\sum_k|[x^k]\Cheb_\ell|\rho^k=|\Cheb_\ell(i\rho)|=\frac12(\lambda^\ell+\lambda^{-\ell})$ with $\lambda=\lambda(\rho)$ from Lemma~\ref{lem:coef}. For $\rho\ge1$ this gives
\[
 \sum_k|r_k|\rho^k\le1+\sum_{\ell\ \mathrm{even},\,2\le\ell\le2K}(\lambda^\ell+\lambda^{-\ell})\le\frac{\lambda^{2K+2}-1}{\lambda^2-1}+\frac1{\lambda^2-1}=\frac{\lambda^{2K}}{1-\lambda^{-2}}\le\frac{1+\sqrt2}2\lambda^{2K} .
\]
The left side is nondecreasing in $\rho$.

\emph{Second moment.} As $2K\le N$, Minkowski's inequality and Lemma~\ref{lem:ustat} give, as for \eqref{eq:star},
\[
 \sqrt{\E[V^2\mid z]}\le\frac{1+\sqrt2}2\,\lambda(\bar\rho)^{2K},\qquad\bar\rho:=\max\{\rho,1\},\quad\rho^2:=\frac{z^2+2K/N}{16\delta^2} .
\]
Put $u':=2K/(16N\delta^2)\le c_2/(2c_1)=1/24$. If $|z|\le4\delta$, then $\lambda(\bar\rho)^2\le(1+\sqrt2)^2\frac{25}{24}$, and $2K\le2c_2\log Q+2$ gives $\E[V^2\mid z]\le\bigl(\frac{1+\sqrt2}2\bigr)^2\bigl((1+\sqrt2)^2\tfrac{25}{24}\bigr)^2Q^{\gamma_2}\le53.8\,Q^{\gamma_2}$. If $|z|>4\delta$ and $y=z^2/(16\delta^2)>1$, then $\bar\rho^2\le y(1+u')$ and $\lambda(\bar\rho)\le(1+\sqrt2)\bar\rho$. With $y^{2K}\le y^{4c_2\log Q}$ and Lemma~\ref{lem:loc}(a),
$\pi\E[V^2\mid z]\le107.6\,Q^{\gamma_2}\exp(\log Q[-1.35y+\frac12\log y])\le107.6\,Q^{\gamma_2-1.35}$.

\emph{Conclusion.} $\E(T^\pm)^2\le1+2\E[\ind_\Win U^2]+2\E[\ind_\Win V^2]$. By \eqref{eq:inwin}, \eqref{eq:offwin} and the above this is at most $1+2(8.7+53.8)Q^{\gamma_2}p_G+34.8\,Q^{\gamma-1.35}+215.2\,Q^{\gamma_2-1.35}$. For $Q\ge e^8$ the last two terms are at most $0.2$.
\end{proof}

\subsection{Proof of Theorem~\ref{thm:CI}}

\emph{(a) Coverage.} If $n\le9$ or $Q<e^8$ there is nothing to prove, and for $Q>e^n$ the claim follows from the case $Q\le e^n$. Let $n\ge10$ and $e^8\le Q\le e^n$. Integrating Lemma~\ref{lem:onesided} over $G$ gives
$\E_G\phi^-(S)-\varepsilon_Q\le\theta(G)\le\E_G\phi^+(S)+\varepsilon_Q$.

Let $q_G:=\E_G\phi^0(S)=\P_G(|\hat Z^1|\le6\delta)$. If $|z|\le4\delta$ and $|\hat Z^1|>6\delta$, then $|\hat Z^1-z|>2\delta$, which has probability at most $2Q^{-1.35}\le10^{-4}$. Hence $p_G\le1.001\,q_G$. The $\phi^0(S_j)$ are i.i.d.\ with values in $[0,1]$ and mean $q_G$, so $\P(\bar\phi^0\le q_G/2)\le e^{-Qq_G/8}$ by Chernoff's bound. Therefore $q_G\le2\bar\phi^0+8\log(3/\alpha)/Q$ with probability at least $1-\alpha/3$. On this event $\E_G(T^\pm)^2\le\hat v$ by Lemma~\ref{lem:Vmoment}.

By conditional Jensen $\Var\bar\phi^\pm\le\E_G(T^\pm)^2/Q$. By Chebyshev's inequality each of the events $\bar\phi^--\E\bar\phi^->t_G$ and $\E\bar\phi^+-\bar\phi^+>t_G$ has probability at most $\alpha/3$, where $t_G^2:=3\max_\pm\E_G(T^\pm)^2/(\alpha Q)$. Outside the three events $t_G\le\hat t$ and $\theta(G)\in\mathcal C_\alpha$.

\emph{(b) Length.} Let $G\in\G$, so $G(\{0\})=0$. First let $n\ge10$ and $e^8\le Q\le e^n$. Put $X:=\bar\phi^+-\bar\phi^-$, which may be negative. Then $|\mathcal C_\alpha|\le(X+2\varepsilon_Q+2\hat t)_+\le(\E_GX)_++|X-\E_GX|+2\varepsilon_Q+2\hat t$. For the mean,
\[
 \E_GX=2\int\pi(z)\bigl(1-\Ploc(z)^2\bigr)dG\le4\int_{|z|\le4\delta}|\Ploc(z)-\sgn z|\,dG+4Q^{-1.35}
\]
by \eqref{eq:sandwich}, $1-\Ploc^2\le1$ and Lemma~\ref{lem:loc}(a). By Step~2 of the proof of Theorem~\ref{thm:S}, with Lemma~\ref{lem:allr} for $s=r(\beta)$, the integral is at most $A_1^*(n\log Q)^{-\beta/2}$, where $A_1^*$ is $A_1$ with $C^*_r$ in place of $C_r$.

For $\hat t$, if $|z|>8\delta$ and $|\hat Z^1|\le6\delta$ then $|\hat Z^1-z|>2\delta$, so $\E\bar\phi^0\le L(8\delta)^\beta+2Q^{-1.35}$. Hence
$\E\hat v\le14.2\log(3/\alpha)+254L\,(8\delta)^\beta Q^{0.451}$, and by Jensen's inequality
\[
 \E\hat t\le\sqrt{3/\alpha}\Bigl\{\sqrt{14.2\log(3/\alpha)}\,Q^{-1/2}+\sqrt{254L}\,(8\sqrt{3/2})^{\beta/2}(\log Q/n)^{\beta/4}Q^{-1/4-\eta_2}\Bigr\},\qquad\eta_2:=0.0245 .
\]
The last term is treated as the number $V$ in Step~3 of the proof of Theorem~\ref{thm:S}, with $\eta_2$ in place of $\eta$: $(\log Q/n)^{\beta/4}Q^{-1/4-\eta_2}$ is at most $(\frac{3\beta}{4e\eta_2})^{3\beta/4}(n\log Q)^{-\beta/2}$ if $Q\ge n^\beta$, and at most $(\frac\beta{4e\eta_2})^{\beta/4}Q^{-1/2}$ otherwise. Finally, $\E|X-\E X|\le(\Var X)^{1/2}\le2\max_\pm(\E_G(T^\pm)^2/Q)^{1/2}$. By Lemma~\ref{lem:Vmoment} and $p_G\le L(4\delta)^\beta$ this has two terms of the same form as the bound for $\E\hat t$. As $\log(eQ)\le\frac98\log Q$, (b) is proved in this range.

In the other cases: if $n\le9$, $|\mathcal C_\alpha|\le2\le2\cdot81^{\beta/2}(n\min\{\log(eQ),n\})^{-\beta/2}$. If $Q<e^8$, $|\mathcal C_\alpha|\le2\le2e^4Q^{-1/2}$. If $n\ge10$ and $Q>e^n$, let $Q':=\lfloor e^n\rfloor\ge e^{n-1}$. Then $Q'^{-1/2}\le\sqrt e\,e^{-n/2}\le\sqrt e(2\beta/e)^\beta n^{-\beta}$ and $(n\log(eQ'))^{-\beta/2}\le n^{-\beta}$, while $\risk_{Q,n}\ge n^{-\beta}$.

\emph{(c) Lower bound.} The proof of the lower bound in Theorem~\ref{thm:main} produces, for all $n,Q\ge1$, two laws $G_\pm\in\G$ with $\theta(G_\pm)=\pm\theta_0$, $\theta_0\ge c_*\risk_{Q,n}$ and $\sqrt Q\,h(P_+,P_-)\le\frac12$, where $P_\pm$ are the laws of $S$ and $c_*=c_*(\beta,L)>0$ (proof of Proposition~\ref{prop:K:dec}(b) with $f=\sgn$, $G^\pm=\delta_{\pm1}$ and $L_0=0$). For $s\in(0,1]$ let $G_{\pm s}:=\frac{1\pm s}2G_++\frac{1\mp s}2G_-$. The class $\G$ is convex, so $G_{\pm s}\in\G$, and $\theta(G_{\pm s})=\pm s\theta_0$. Write $P_\pm=a\pm b$ with $|b|\le a$. The count laws of $G_{\pm s}$ are $a\pm sb$. As $\frac{b^2}a\le(\sqrt{a+b}-\sqrt{a-b})^2$ and $(\sqrt{a+sb}-\sqrt{a-sb})^2\le\frac{2s^2b^2}a$, we get $h^2(P_s,P_{-s})\le2s^2h^2(P_+,P_-)$, and the total variation distance of the $Q$-fold products is at most $s/\sqrt2$. If $\mathcal C$ has coverage at least $1-\alpha$ on $\G$, then under $G_s$ it contains both $s\theta_0$ and $-s\theta_0$ with probability at least $1-2\alpha-s/\sqrt2$. With $s:=(1-2\alpha)/\sqrt2$ this gives $\E_{G_s}|\mathcal C|\ge2s\theta_0\cdot\frac{1-2\alpha}2=\frac{(1-2\alpha)^2}{\sqrt2}\theta_0$. \qed

\subsection{The interval from a uniform band}\label{app:I:dkw}

A known interval is also valid for every law. For $0<\alpha<1$ let $\epsilon_\alpha:=(\log(2/\alpha)/(2Q))^{1/2}$, let $F_G$ be the distribution function of $S$ under $G$ and $\hat F$ the empirical one, and let $\mathcal C^{\mathrm b}_\alpha$ be the closed interval with the endpoints
\[
 \inf\ \text{and}\ \sup\ \text{of}\ \bigl\{\theta(G'):\ G'\in\mathcal P,\ \sup_k|F_{G'}(k)-\hat F(k)|\le\epsilon_\alpha\bigr\} ,
\]
and empty if there is no such $G'$. By the Dvoretzky--Kiefer--Wolfowitz inequality with Massart's constant it has property (a) of Theorem~\ref{thm:CI}. It is an instance of the $F$-localization of \citet{ignatiadis2022}, and up to discretization its endpoints are values of linear programs.

\begin{proposition}\label{prop:band}
For every $\beta>0$ and $L\ge1$ there is $C=C(\beta,L,\alpha)$ such that $\sup_{G\in\G}\E_G|\mathcal C^{\mathrm b}_\alpha|\le C(Q^{-1/2}+n^{-\beta/2})$ for all $n,Q\ge1$, and $\sup_{G\in\G}\E_G|\mathcal C^{\mathrm b}_\alpha|\le C(n\log Q)^{-\beta/2}$ for $n\ge2$ and $n^{\beta+4}\le Q\le e^n$.
\end{proposition}
\begin{proof}
Let $\psi$ be a function on $\{0,\dots,n\}$ with $\E[\psi(S)\mid z]\ge\sgn z$ for all $z\in[-1,1]$, and let $\mathrm{TV}(\psi):=\sum_{k<n}|\psi(k+1)-\psi(k)|$. If $G'$ satisfies the constraint and $D:=\sup_k|\hat F(k)-F_G(k)|$, then summation by parts gives
\[
 \theta(G')-\theta(G)\le\E_{G'}\psi-\theta(G)\le\E_G\psi-\theta(G)+(\epsilon_\alpha+D)\mathrm{TV}(\psi) .
\]
The function $-\psi(n-\cdot)$ gives the same bound for $\theta(G)-\theta(G')$, with $\E_G\psi-\theta(G)$ replaced by its value at the reflected law, which is also in $\G$. As $\E D\le CQ^{-1/2}$,
\begin{equation}\label{eq:band}
 \sup_{G\in\G}\E_G|\mathcal C^{\mathrm b}_\alpha|\le2\sup_{G\in\G}\int\bigl(\E[\psi\mid z]-\sgn z\bigr)dG+C(\alpha)\,Q^{-1/2}\,\mathrm{TV}(\psi).
\end{equation}

\emph{First bound.} Let $\psi:=-1$ for $k<n/2$, $\psi:=4$ for $n/2\le k<n/2+\sqrt n$ and $\psi:=1$ for larger $k$. Denote the first two sets by $A$ and $B$. For $z<0$, $\E[\psi\mid z]\ge-1$. For $z\ge0$, $\E[\psi\mid z]=1+3\P_z(B)-2\P_z(A)$. The ratio $\P_z(A)/\P_z(B)$ is nonincreasing in $z$ by the monotone likelihood ratio, and at $z=0$ it is at most $\frac12/(\frac12-e^{-2})<\frac32$. So $\E[\psi\mid z]\ge1$ for $0\le z<1$, and by continuity for $z=1$. By Hoeffding's inequality $\E[\psi\mid z]-\sgn z\le C e^{-nz^2/4}$ for $z\ne0$, and by \eqref{eq:margin} the integral of the right side over $G\in\G$ is at most $Cn^{-\beta/2}$. As $\mathrm{TV}(\psi)\le8$, \eqref{eq:band} gives the first bound.

\emph{Second bound.} Let $m:=\lceil a\sqrt{n\log Q}\,\rceil$ with a small $a=a(\beta)>0$, and let $\psi(k)$ be the unbiased estimate from $S=k$ of $\Pi:=P^*_m+1-(P^*_m)^2$, a polynomial of degree at most $2m$. We may assume that $n$ exceeds a constant depending on $\beta$, so that $2m\le n/2$; for bounded $n$ also $Q\le e^n$ is bounded, and the length is at most $2$. By \eqref{eq:sandwich} $\E[\psi\mid z]=\Pi(z)\ge\sgn z$, and by \eqref{eq:sandwich} and Lemma~\ref{lem:allr} the integral in \eqref{eq:band} is at most $Cm^{-\beta}\le C(n\log Q)^{-\beta/2}$. By \eqref{eq:parseval} there is a polynomial $g$ of degree at most $2m$ with $\int_0^1b_{k,n}g=\psi(k)$ for all $k$. Hence $\sum_k\psi(k)^2=\int_0^1\Pi g\le\frac54\|g\|_{L^2[0,1]}$ and $(n+1)\sum_k\psi(k)^2\ge\lambda_{2m,n}\|g\|^2_{L^2[0,1]}$, where $|\Pi|\le\frac54$ was used. This gives $\max_k|\psi(k)|\le\frac54\sqrt{n+1}\,\lambda_{2m,n}^{-1/2}$. Moreover, $\log\lambda_{2m,n}^{-1/2}\le C m^2/n$ for $2m\le n/2$. Hence $Q^{-1/2}\mathrm{TV}(\psi)\le Cn^{3/2}Q^{-1/2+Ca^2}$. For $Q\ge n^{\beta+4}$ we have $n^{(3+\beta)/2}\le Q^{1/2-1/(2\beta+8)}$, so this is $O((n\log Q)^{-\beta/2})$ for small $a$.
\end{proof}

The first bound is of the order $\risk_{Q,n}$ for $Q\le n^\beta$. Just above $Q=n^\beta$ the argument for the second bound fails, because $\mathrm{TV}(\psi)$ enters with the full mass of the counts. The interval $\mathcal C_\alpha$ is localized and reaches the order there as well. It equals $[-1,1]$ for $n\le9$ or $Q<e^8$ and serves to establish the order; Appendix~\ref{app:J} gives an interval for such sizes. The intersection $\mathcal C_{\alpha/2}\cap\mathcal C^{\mathrm b}_{\alpha/2}$ has properties (a) and (b) and is contained in both.

\section{An exactly calibrated interval}\label{app:J}

This section proves Theorem~\ref{m:exact} and describes the comparison of intervals in Section~\ref{sec:exp}. Theorem~\ref{m:exact} is contained in Proposition~\ref{prop:J:limit} and Theorem~\ref{thm:J}. Let $n\ge2$. As in Appendix~\ref{app:I}, $\mathcal P$ is the set of all laws on $[-1,1]$, and atoms at $0$ are allowed. Write $\P_z$ for the law of $S$ given $Z=z$.

\subsection{Construction}\label{app:J:constr}

We sort the counts into clear losses $A$, near ties $B$ and clear wins $C$,
\[
 A:=\{k:2k-n<-\sqrt n\},\quad B:=\{k:|2k-n|\le\sqrt n\},\quad C:=\{k:2k-n>\sqrt n\}.
\]
A question is a near tie if its count is in $B$, that is, within one standard deviation of a tie when $z=0$. Let $a_0:=\P_0(A)=\P_0(C)$, $b_0:=\P_0(B)$ and $\rho:=a_0/b_0$, so $2a_0+b_0=1$. Let $N_A,N_B,N_C$ be the numbers of questions in the three groups. On $\Delta:=\{(a,b)\in\mathbb Z^2:a,b\ge0,\ a+b\le Q\}$ let
\[
 \hat\mu(a,b):=\frac{a-\rho b}Q,\qquad T(a,b):=\hat\mu(a,b)-\frac{\zeta}{\sqrt Q}\bigl(x+\rho^2y-(x-\rho y)^2\bigr)^{1/2},
\]
where $\zeta\approx1.96$ is the $0.975$ quantile of the standard normal law, $x=(a+\frac12)/(Q+\frac32)$ and $y=(b+\frac12)/(Q+\frac32)$. Let $\tilde T(a,b)$ be the maximum of $T(a',b')$ over $(a',b')\in\Delta$ with $a'\le a$ and $b'\ge b$. The function $T$ only orders the outcomes; the coverage does not depend on its choice. For an event $E\subseteq\Delta$ let $f_E(p_A,p_B)$ be its probability when $(N_A,N_B)$ is trinomial with $Q$ trials and probabilities $p_A,p_B$, and let
\begin{equation}\label{eq:J:pi}
 \pi(\nu,E):=\max_{0\le y\le(1-\nu)b_0}f_E(\nu+\rho y,y),\qquad0\le\nu\le1 .
\end{equation}
For $0<\alpha'<1$ define the limit
\begin{equation}\label{eq:J:limit}
 \ell_{\alpha'}(a,b):=\sup\bigl\{\nu\in[0,1]:\pi(\nu,\{\tilde T\ge\tilde T(a,b)\})\le\alpha'\bigr\},\qquad\sup\emptyset:=0,
\end{equation}
the lower limits $\ell_-:=\ell_{\alpha/2}(N_A,N_B)$ for $\P(Z<0)$ and $\ell_+:=\ell_{\alpha/2}(N_C,N_B)$ for $\P(Z>0)$, and the interval
\begin{equation}\label{eq:J:CI}
 \mathcal C^{\mathrm e}_\alpha:=\bigl[\,2\ell_{\alpha/2}(N_C,N_B)-1,\ 1-2\ell_{\alpha/2}(N_A,N_B)\,\bigr].
\end{equation}

\subsection{Least favorable laws}

\begin{lemma}\label{lem:J:frontier}
For $0\le z\le1$, $\P_z(A)\le\rho\,\P_z(B)$ and $\P_z(B)\le b_0$.
\end{lemma}
\begin{proof}
For $k<k'$ the ratio $\P_z(S=k)/\P_z(S=k')$ is nonincreasing in $z\in[0,1)$. Hence $\P_z(S=k)\P_0(S=k')\le\P_0(S=k)\P_z(S=k')$. Summing over $k\in A$ and $k'\in B$ gives the first claim for $z<1$, and by continuity for $z=1$. For the second write $B=\{m,\dots,n-m\}$, $p=\frac{1+z}2$ and $b(k)=\binom{n-1}kp^k(1-p)^{n-1-k}$. If $m=0$ then $b_0=1$. If $m\ge1$, the derivative of $\P_z(B)$ with respect to $p$ is $n\{b(m-1)-b(n-m)\}$. The two binomial coefficients are equal, so $b(n-m)/b(m-1)=(p/(1-p))^{n-2m+1}\ge1$ for $p\ge\frac12$, and the derivative is at most $0$.
\end{proof}

\begin{lemma}\label{lem:J:lf}
Let $E\subseteq\Delta$ contain with $(a,b)$ every $(a',b')\in\Delta$ with $a'\ge a$ and $b'\le b$. Then for every $\nu\in[0,1]$
\[
 \max\bigl\{\P_G((N_A,N_B)\in E):\ G\in\mathcal P,\ G(Z<0)=\nu\bigr\}=\pi(\nu,E).
\]
The maximum is attained by a law on $\{-1,0,1\}$. Moreover, $\pi(\nu,E)$ is nondecreasing in $\nu$.
\end{lemma}
\begin{proof}
A coupling shows that $f_E$ does not decrease when probability moves from the third class to $A$, or from $B$ to the third class. Let $G(Z<0)=\nu$ and $y:=\int_{z\ge0}\P_z(B)\,dG$. By Lemma~\ref{lem:J:frontier}, $0\le y\le(1-\nu)b_0$ and $\P_G(A)\le\nu+\rho y$, and clearly $\P_G(B)\ge y$. First lower $p_B$ from $\P_G(B)$ to $y$ and then raise $p_A$ from $\P_G(A)$ to $\nu+\rho y$. This is possible because $\nu+\rho y+y\le\nu+(1-\nu)(a_0+b_0)\le1$. Neither step decreases $f_E$, so $\P_G((N_A,N_B)\in E)\le f_E(\nu+\rho y,y)\le\pi(\nu,E)$.

For the converse let $\nu<1$, $0\le y\le(1-\nu)b_0$ and $s:=y/((1-\nu)b_0)$. The law $\nu\delta_{-1}+(1-\nu)s\,\delta_0+(1-\nu)(1-s)\,\delta_1$ has $\P_G(A)=\nu+\rho y$ and $\P_G(B)=y$, because $0\in A$ and $n\in C$ for $n\ge2$. For $\nu=1$ take $\delta_{-1}$.

Let $\nu'<\nu$ and $0\le y'\le(1-\nu')b_0$, and put $y:=\min\{y',(1-\nu)b_0\}$. If $y=y'$, then $\nu+\rho y\ge\nu'+\rho y'$. Otherwise $\nu+\rho y=\nu+(1-\nu)a_0\ge\nu'+(1-\nu')a_0\ge\nu'+\rho y'$. In both cases $p_B$ does not increase and $p_A$ does not decrease, so $f_E(\nu+\rho y,y)\ge f_E(\nu'+\rho y',y')$.
\end{proof}

\begin{proposition}\label{prop:J:limit}
Let $0<\alpha'<1$.

(a) $\P_G(\ell_{\alpha'}(N_A,N_B)\le G(Z<0))\ge1-\alpha'$ for every $G\in\mathcal P$.

(b) Let $\ell:\Delta\to[0,1]$ satisfy the inequality in (a) for every $G\in\mathcal P$, and let $\ell$ be a nondecreasing function of $\tilde T$. Then $\ell\le\ell_{\alpha'}$ on $\Delta$.
\end{proposition}
\begin{proof}
(a) Let $\nu:=G(Z<0)<1$, and let $t$ be the observed value of $\tilde T$. If $\ell_{\alpha'}>\nu$, then $\pi(\nu',\{\tilde T\ge t\})\le\alpha'$ for some $\nu'>\nu$. By Lemma~\ref{lem:J:lf}, which applies because $\tilde T$ is nondecreasing in $a$ and nonincreasing in $b$, $\P_G(\tilde T\ge t)\le\pi(\nu,\{\tilde T\ge t\})\le\alpha'$. The probability that the upper tail probability at the observed value is at most $\alpha'$ is itself at most $\alpha'$.

(b) Suppose that $\ell(x)>\ell_{\alpha'}(x)$ for some $x\in\Delta$. Choose $\nu$ with $\ell_{\alpha'}(x)<\nu<\ell(x)$ and let $E:=\{\tilde T\ge\tilde T(x)\}$. By \eqref{eq:J:limit}, $\pi(\nu,E)>\alpha'$, so by Lemma~\ref{lem:J:lf} there is a law $G$ with $G(Z<0)=\nu$ and $\P_G(E)>\alpha'$. On $E$ we have $\ell\ge\ell(x)>\nu$, which contradicts the assumption.
\end{proof}

\paragraph{Precedents.} Limits of the form \eqref{eq:J:limit} are due to \citet{buehler1957}; \citet{lloydkabaila2003} discuss their optimality for a given order of the outcomes. The first inequality of Lemma~\ref{lem:J:frontier} says that a $p$-value is conservative also after conditioning on $A\cup B$. In this form it is used by \citet{zhao2019} and \citet{ellis2020} for tests of many null hypotheses. The term $\rho N_B$ has the form of the estimate of the number of false rejections by which \citet{tianramdas2019} control the false discovery rate. Lemma~\ref{lem:J:lf} makes the limit computable here, because it reduces an arbitrary mixing law to the one number $y$.

\subsection{Coverage and length}

\begin{theorem}\label{thm:J}
Let $n\ge2$, $Q\ge1$ and $0<\alpha<1$.

(a) $\P_G(\theta(G)\in\mathcal C^{\mathrm e}_\alpha)\ge1-\alpha$ for every $G\in\mathcal P$.

(b) Let $c_\alpha:=\frac32\bigl(1+(\frac12\log\frac2\alpha)^{1/2}\bigr)$. For every $G\in\mathcal P$,
\[
 \E_G|\mathcal C^{\mathrm e}_\alpha|\le2(1+2\rho)\P_G(B)+4c_\alpha Q^{-1/2},\qquad\rho\le\tfrac12 .
\]
For $G\in\G$, $\P_G(B)\le2L\,\Gamma(\tfrac\beta2+1)(8/n)^{\beta/2}$.

(c) As $Q\to\infty$, $|\mathcal C^{\mathrm e}_\alpha|$ converges in probability to $2-2(\P_G(A)-\rho\P_G(B))_+-2(\P_G(C)-\rho\P_G(B))_+$. If both brackets are positive, this limit is $2(1+2\rho)\P_G(B)$.
\end{theorem}
\begin{proof}
(a) By Proposition~\ref{prop:J:limit}(a) and reflection, $\ell_{\alpha/2}(N_A,N_B)\le G(Z<0)$ and $\ell_{\alpha/2}(N_C,N_B)\le G(Z>0)$ hold together with probability at least $1-\alpha$. As $G(Z<0)+G(Z>0)\le1$, then $2\ell_{\alpha/2}(N_C,N_B)-1\le2G(Z>0)-1\le\theta(G)\le1-2G(Z<0)\le1-2\ell_{\alpha/2}(N_A,N_B)$. The endpoints never cross. For $\nu\ge a/Q$ the choice $y=0$ in \eqref{eq:J:pi} gives $\pi(\nu,\{\tilde T\ge\tilde T(a,b)\})\ge\P(\Bin(Q,\nu)\ge a)\ge\frac12>\alpha/2$. Hence $\ell_{\alpha/2}(a,b)\le a/Q$, and the two limits add up to at most $1$.

(b) As $x+y\le1$, the expression under the root in $T$ is the variance of a variable with values in $\{1,-\rho,0\}$, so it is at most $(1+\rho)^2/4$. Hence $\hat\mu-(1+\rho)Q^{-1/2}\le T\le\hat\mu$. As $\hat\mu$ is nondecreasing in $a$ and nonincreasing in $b$, the same bounds hold for $\tilde T$. Let $t$ be the observed value of $\tilde T$, $h:=(1+\rho)(\log(2/\alpha)/(2Q))^{1/2}$ and $\nu:=t-h$, and suppose that $\nu>0$. Under $(p_A,p_B)=(\nu+\rho y,y)$ the variable $\hat\mu$ is an average of $Q$ independent variables with values in $[-\rho,1]$ and mean $\nu$. By Hoeffding's inequality $\P(\tilde T\ge t)\le\P(\hat\mu\ge\nu+h)\le\alpha/2$ for every $y$. So $\pi(\nu,\{\tilde T\ge t\})\le\alpha/2$ and
\begin{equation}\label{eq:J:low}
 \ell_{\alpha/2}\ge t-h\ge\hat\mu-(1+\rho)\bigl(1+(\tfrac12\log\tfrac2\alpha)^{1/2}\bigr)Q^{-1/2}.
\end{equation}
This also holds if $\nu\le0$. We insert \eqref{eq:J:low} and its reflection in \eqref{eq:J:CI} and take expectations. The first bound follows from $2-2(\P_G(A)-\rho\P_G(B))-2(\P_G(C)-\rho\P_G(B))=2(1+2\rho)\P_G(B)$ and $\rho\le\frac12$. The latter is equivalent to $b_0\ge\frac12$. This holds because a sum of $n$ independent random signs is at most $\sqrt n$ in absolute value with probability at least $\frac12$ \citep{kellerklein2022}.

If $|z|\ge2/\sqrt n$ and $S\in B$, then $|2S/n-1|\le1/\sqrt n\le|z|/2$, so $|2S/n-1-z|\ge|z|/2$. Hoeffding's inequality gives $\P_z(B)\le2e^{-nz^2/8}$. For $|z|<2/\sqrt n$ the right side exceeds $1$. For $G\in\G$ we have $G(|Z|\le t)\le Lt^\beta$ for all $t\ge0$, so
\[
 \int e^{-nz^2/8}\,dG=\int_0^1G\bigl(e^{-nZ^2/8}>u\bigr)du\le L\int_0^1\Bigl(\frac{8\log(1/u)}n\Bigr)^{\beta/2}du=L\,\Gamma(\tfrac\beta2+1)\Bigl(\frac8n\Bigr)^{\beta/2}.
\]

(c) Let $\nu\ge t+c'Q^{-1/2}$ with a constant $c'$ and $\nu\le1$. Under $(\nu+\rho y,y)$ the variable $\hat\mu$ has mean $\nu$, and $\tilde T\ge\hat\mu-(1+\rho)Q^{-1/2}$. By Hoeffding's inequality $\P(\tilde T\ge t)>\alpha/2$ for every $y$ if $c'=c'(\alpha)$ is large. So $\ell_{\alpha/2}\le(t+c'Q^{-1/2})_+\le(\hat\mu+c'Q^{-1/2})_+$. Together with \eqref{eq:J:low} and the law of large numbers this proves (c).
\end{proof}

\paragraph{Computation.} We divide $[0,b_0]$ into $400$ cells, which are finer near $0$. For given $\nu$ the cell that contains $(1-\nu)b_0$ is cut off there. If $y$ lies in a cell $[y_0,y_1]$ with $y_1\le(1-\nu)b_0$, then $f_E(\nu+\rho y,y)\le f_E(\min\{\nu+\rho y_1,1-y_0\},y_0)$ by the monotonicity of $f_E$. The largest of these values bounds $\pi(\nu,E)$ from above. Bisection over $\nu$ returns a point at which this bound is at most $\alpha/2$, up to $2^{-13}$. The reported limit is therefore never above \eqref{eq:J:limit}, and the coverage holds for the computed interval. No random numbers are used.

\subsection{Comparison with other valid intervals}\label{app:J:cmp}

\paragraph{The other intervals.} All intervals have level $95\%$ and concern $\theta(G)$ for the law $G$ of the questions. The first five are valid for every $G\in\mathcal P$.
\begin{itemize}
\item \emph{Two tails.} Let $k\le n/2$, $a_k:=\P_0(S<k)$ and $\rho_k:=a_k/(1-2a_k)$. Let $\underline a$ and $\underline c$ be the lower \citet{clopperpearson1934} limits at level $1-\alpha/2$ for $\P_G(S<k)$ and $\P_G(S>n-k)$. The lower limit for $\P(Z<0)$ is the maximum of $(1+\rho_k)\underline a+\rho_k\underline c-\rho_k$, $(\underline a-a_k)/(1-a_k)$ and $0$. This is the smallest value of $G(Z<0)$ over all laws with $\P_G(S<k)\ge\underline a$ and $\P_G(S>n-k)\ge\underline c$. It is the version for random questions of the interval from two tail counts in \citet{ye2026}. We use $k=4$ for $n=10$, $k=8$ for $n=20$ and, for $n=40$, $k=16$ if $Q\le198$ and $k=17$ if $Q=1000$.
\item \emph{One tail.} The lower limit for $\P(Z<0)$ is $\max\{(\underline a-a_k)/(1-a_k),0\}$, with $k=3$, $7$, $15$ for $n=10$, $20$, $40$. Limits of this form are in \citet{ye2026}, and they correspond to the tests of \citet{basu2026} for one tail.
\item \emph{All tails.} One-sided Clopper--Pearson limits at level $1-\alpha/n$ for the $n$ probabilities $\P_G(S\ge k)$, $1\le k\le n$, upper ones for $k\le n/2$ and lower ones otherwise. The endpoints are the extreme values of $\theta$ over the compatible laws.
\item \emph{DKW.} The interval of Section~\ref{app:I:dkw} from the Dvoretzky--Kiefer--Wolfowitz band \citep[as in][]{ignatiadis2022}.
\item \emph{BJ.} The same with the band obtained by inverting the test statistic of \citet{berkjones1979}. Its critical value is a quantile of $2\cdot10^4$ simulated values.
\item \emph{Count.} The majority count $\pm1.96$ standard errors. It has no guarantee for $\theta$.
\end{itemize}
For the first two intervals $k$ minimizes, among all admissible values, the length of the normal approximation under the uniform law. For the last three valid intervals we use the linear programs of the package \texttt{valoc} of \citet{ye2026} (commit \texttt{db407a1c}, MIT license), without its constraints for a fixed benchmark.

\paragraph{Settings.} There are ten laws from the stored answers and five synthetic ones. For a language model $G$ is the empirical distribution of $2\hat p_j-1$ (Section~\ref{app:H:llm}), and $Q$ is the number of its questions. The synthetic laws are the uniform law, the laws with densities proportional to $|z|$ and to $z^2$, the law ``spikes'' and the law ``atoms''. The first three are discretized on $4001$ equally spaced points. ``Spikes'' has mass $0.24$ at $-1$, $0.56$ at $1$ and $0.2$ spread uniformly. ``Atoms'' has masses $0.2$, $0.3$, $0.5$ at $-1$, $0.05$, $1$. The synthetic laws were also used while the method was developed; the sizes, the groups $A,B,C$ and all rules were fixed before the formal run. In each setting all intervals are computed from the same draws: $1000$ draws for $Q\le198$ and $400$ for $Q=1000$, and the first $100$ of them for the three intervals that need linear programs.

\begin{table}[!htbp]
\caption{Confidence intervals for $\theta$ at level $95\%$: ranges over the ten models. Length: mean length of $\mathcal C^{\mathrm e}_{0.05}$; ratio: to the shortest of five other valid intervals; count: majority count $\pm1.96$ standard errors (coverage in \%).}\label{tab:ciu}
\centering\small\setlength{\tabcolsep}{4pt}
\begin{tabular}{rcccc}\toprule
 & & \multicolumn{2}{c}{Ratio} & Count\\\cmidrule(lr){3-4}
$n$ & Length & range & median & coverage\\\midrule
10 & 0.37--0.83 & 0.79--0.96 & 0.87 & 88--95\\
20 & 0.31--0.70 & 0.82--0.95 & 0.88 & 85--95\\
40 & 0.27--0.61 & 0.86--0.92 & 0.89 & 83--96\\
 \bottomrule\end{tabular}
\end{table}

\paragraph{Results.} Table~\ref{tab:ciu} summarizes the settings of the ten models, and Tables~\ref{tab:J1} and~\ref{tab:J2} give all $60$ settings. In each of them, and for each of the five valid intervals, the mean difference of the lengths over the common draws exceeds $1.96$ of its standard errors in favor of $\mathcal C^{\mathrm e}_{0.05}$. The ratio in the tables divides the mean length of $\mathcal C^{\mathrm e}_{0.05}$ by the smallest mean length of the five, both over the common draws. It is between $0.770$ and $0.985$ for the synthetic laws (median $0.865$) and between $0.791$ and $0.965$ for the models (median $0.878$). The shortest of the five is the one from two tails in $55$ settings and the one from all tails in the other five, which belong to ``atoms''. After the formal run we also chose $k$ for the intervals from one and two tails in hindsight, so that their mean length over the draws is smallest in each setting. The new interval is still shorter than both in all $30$ settings of the models, with a ratio to the shorter of the two between $0.845$ and $0.965$, and in $25$ of the $30$ synthetic ones. In the other five, which belong to ``atoms'', it is at most $4\%$ longer. No linear program failed and no region was empty.

The two columns ``Limit'' give the length as $Q\to\infty$. For the new interval this is Theorem~\ref{thm:J}(c). The other limit is $2-2\sup_k\frac{(\P_G(S<k)-\P_0(S<k))_+}{1-\P_0(S<k)}-2\sup_k\frac{(\P_G(S>n-k)-\P_0(S<k))_+}{1-\P_0(S<k)}$ with $1\le k\le n$. It is the length that intervals with one tail per side approach if the best tail for $G$ is known. The limit of the new interval is smaller than this one in all $60$ settings. Except for $n=40$ with $Q\le198$, the interval from two tails uses the same groups $A,B,C$. The first term of its lower limit equals $\underline a-\rho_k(1-\underline a-\underline c)$, so its limit as $Q\to\infty$ is at most that of the new interval. The new interval is shorter there because its allowance for the sampling error is smaller. For the models the limit of the new interval is between $0.09$ and $0.53$, and the difference between the mean length and the limit is the sampling error, of order $Q^{-1/2}$.

\newcommand{\ciuhead}{ & & & \multicolumn{2}{c}{New interval} & \multicolumn{5}{c}{Length of the other valid intervals} & & \multicolumn{2}{c}{Limit} & \multicolumn{2}{c}{Count}\\\cmidrule(lr){4-5}\cmidrule(lr){6-10}\cmidrule(lr){12-13}\cmidrule(lr){14-15}
Law & $n$ & $Q$ & length & cov. & 2 tails & 1 tail & all tails & DKW & BJ & Ratio & new & 1 tail & length & cov.\\\midrule}
\begin{table}[!htbp]\centering\footnotesize\setlength{\tabcolsep}{3.2pt}
\caption{Intervals for $\theta$ at level $95\%$ for the laws of the ten language models. New interval: $\mathcal C^{\mathrm e}_{0.05}$. Lengths are means over the draws, cov.\ is the share of draws in which the interval contains $\theta(G)$. Ratio and limits: see text. Top: MATH; bottom: GPQA-Diamond. The length for $\Acc_\infty$ is half the length for $\theta$.}\label{tab:J1}
\begin{tabular}{lrrcccccccccccc}\toprule \ciuhead
Llama-3-8B-Instruct & 10 & 128 & 0.715 & 1.000 & 0.843 & 0.908 & 0.877 & 0.988 & 0.972 & 0.848 & 0.390 & 0.553 & 0.285 & 0.939\\
 & 20 & 128 & 0.589 & 1.000 & 0.685 & 0.751 & 0.770 & 0.846 & 0.828 & 0.860 & 0.279 & 0.406 & 0.288 & 0.939\\
 & 40 & 128 & 0.494 & 0.998 & 0.563 & 0.626 & 0.695 & 0.735 & 0.720 & 0.876 & 0.188 & 0.300 & 0.289 & 0.959\\
\addlinespace[2pt]
Llama-3-70B-Instruct & 10 & 128 & 0.763 & 0.999 & 0.924 & 0.951 & 0.976 & 1.026 & 1.087 & 0.826 & 0.392 & 0.592 & 0.339 & 0.948\\
 & 20 & 128 & 0.654 & 1.000 & 0.770 & 0.815 & 0.874 & 0.872 & 0.944 & 0.849 & 0.293 & 0.448 & 0.342 & 0.944\\
 & 40 & 128 & 0.564 & 0.999 & 0.648 & 0.702 & 0.815 & 0.770 & 0.847 & 0.870 & 0.204 & 0.330 & 0.345 & 0.953\\
\addlinespace[2pt]
Llama-3-8B & 10 & 128 & 0.568 & 1.000 & 0.590 & 0.648 & 0.637 & 0.690 & 0.697 & 0.963 & 0.355 & 0.385 & 0.197 & 0.895\\
 & 20 & 128 & 0.504 & 1.000 & 0.536 & 0.562 & 0.586 & 0.626 & 0.622 & 0.941 & 0.281 & 0.317 & 0.196 & 0.923\\
 & 40 & 128 & 0.426 & 1.000 & 0.470 & 0.500 & 0.546 & 0.575 & 0.558 & 0.906 & 0.206 & 0.250 & 0.192 & 0.926\\
\addlinespace[2pt]
Gemma-2B & 10 & 128 & 0.367 & 1.000 & 0.380 & 0.431 & 0.424 & 0.513 & 0.474 & 0.965 & 0.205 & 0.208 & 0.145 & 0.902\\
 & 20 & 128 & 0.313 & 1.000 & 0.330 & 0.349 & 0.376 & 0.450 & 0.401 & 0.947 & 0.154 & 0.171 & 0.144 & 0.851\\
 & 40 & 128 & 0.272 & 0.997 & 0.294 & 0.305 & 0.369 & 0.425 & 0.376 & 0.924 & 0.108 & 0.139 & 0.142 & 0.833\\
\addlinespace[2pt]
Gemma-7B & 10 & 128 & 0.644 & 1.000 & 0.733 & 0.777 & 0.771 & 0.822 & 0.844 & 0.879 & 0.358 & 0.490 & 0.250 & 0.877\\
 & 20 & 128 & 0.540 & 0.998 & 0.621 & 0.665 & 0.701 & 0.758 & 0.748 & 0.870 & 0.270 & 0.382 & 0.255 & 0.885\\
 & 40 & 128 & 0.481 & 0.998 & 0.534 & 0.588 & 0.642 & 0.696 & 0.662 & 0.900 & 0.205 & 0.295 & 0.259 & 0.903\\
\addlinespace[2pt]
MetaStone-S1-32B & 10 & 198 & 0.647 & 1.000 & 0.767 & 0.816 & 0.819 & 0.883 & 0.914 & 0.844 & 0.366 & 0.546 & 0.256 & 0.947\\
 & 20 & 198 & 0.555 & 1.000 & 0.641 & 0.708 & 0.728 & 0.751 & 0.790 & 0.866 & 0.280 & 0.415 & 0.258 & 0.949\\
 & 40 & 198 & 0.477 & 0.997 & 0.538 & 0.597 & 0.661 & 0.647 & 0.693 & 0.888 & 0.207 & 0.309 & 0.259 & 0.954\\
\addlinespace[2pt]
Nemotron-Nano-9B-v2 & 10 & 198 & 0.830 & 1.000 & 0.949 & 1.012 & 1.012 & 1.063 & 1.114 & 0.875 & 0.532 & 0.736 & 0.267 & 0.928\\
 & 20 & 198 & 0.695 & 1.000 & 0.781 & 0.857 & 0.892 & 0.900 & 0.958 & 0.889 & 0.411 & 0.573 & 0.271 & 0.938\\
 & 40 & 198 & 0.587 & 1.000 & 0.658 & 0.727 & 0.808 & 0.776 & 0.843 & 0.891 & 0.297 & 0.440 & 0.274 & 0.933\\
\addlinespace[2pt]
Phi-4-reasoning & 10 & 198 & 0.748 & 1.000 & 0.863 & 0.936 & 0.925 & 0.997 & 1.022 & 0.867 & 0.464 & 0.669 & 0.255 & 0.934\\
 & 20 & 198 & 0.621 & 1.000 & 0.704 & 0.782 & 0.800 & 0.826 & 0.864 & 0.881 & 0.349 & 0.506 & 0.259 & 0.939\\
 & 40 & 198 & 0.516 & 0.999 & 0.584 & 0.653 & 0.712 & 0.699 & 0.746 & 0.884 & 0.245 & 0.376 & 0.261 & 0.956\\
\addlinespace[2pt]
Qwen3-30B-A3B-Thinking & 10 & 198 & 0.463 & 0.999 & 0.585 & 0.632 & 0.626 & 0.694 & 0.719 & 0.791 & 0.197 & 0.365 & 0.246 & 0.940\\
 & 20 & 198 & 0.400 & 0.999 & 0.488 & 0.553 & 0.569 & 0.598 & 0.628 & 0.820 & 0.139 & 0.247 & 0.249 & 0.948\\
 & 40 & 198 & 0.350 & 0.994 & 0.408 & 0.466 & 0.526 & 0.528 & 0.556 & 0.859 & 0.092 & 0.173 & 0.249 & 0.949\\
\addlinespace[2pt]
gpt-oss-20b & 10 & 198 & 0.810 & 1.000 & 0.924 & 0.991 & 0.990 & 1.063 & 1.086 & 0.877 & 0.524 & 0.723 & 0.256 & 0.898\\
 & 20 & 198 & 0.698 & 1.000 & 0.780 & 0.846 & 0.866 & 0.892 & 0.929 & 0.895 & 0.420 & 0.562 & 0.261 & 0.902\\
 & 40 & 198 & 0.609 & 0.999 & 0.672 & 0.730 & 0.801 & 0.790 & 0.834 & 0.905 & 0.330 & 0.452 & 0.263 & 0.923\\
 \bottomrule\end{tabular}
\end{table}
\begin{table}[!htbp]\centering\footnotesize\setlength{\tabcolsep}{3.2pt}
\caption{As Table~\ref{tab:J1}, for the synthetic laws.}\label{tab:J2}
\begin{tabular}{lrrcccccccccccc}\toprule \ciuhead
uniform & 10 & 198 & 1.129 & 1.000 & 1.237 & 1.331 & 1.316 & 1.384 & 1.422 & 0.913 & 0.831 & 1.074 & 0.266 & 0.936\\
 & 10 & 1\,000 & 0.968 & 1.000 & 1.014 & 1.192 & 1.071 & 1.094 & 1.140 & 0.955 & 0.831 & 1.074 & 0.118 & 0.960\\
 & 20 & 198 & 0.932 & 1.000 & 1.012 & 1.105 & 1.128 & 1.143 & 1.195 & 0.921 & 0.646 & 0.830 & 0.272 & 0.951\\
 & 20 & 1\,000 & 0.774 & 1.000 & 0.807 & 0.953 & 0.876 & 0.874 & 0.923 & 0.959 & 0.646 & 0.830 & 0.121 & 0.948\\
 & 40 & 198 & 0.760 & 1.000 & 0.844 & 0.923 & 0.982 & 0.952 & 1.018 & 0.901 & 0.466 & 0.642 & 0.275 & 0.951\\
 & 40 & 1\,000 & 0.597 & 1.000 & 0.634 & 0.768 & 0.719 & 0.697 & 0.748 & 0.942 & 0.466 & 0.642 & 0.122 & 0.940\\
\addlinespace[2pt]
$|z|$ & 10 & 198 & 0.715 & 1.000 & 0.842 & 0.968 & 0.942 & 0.981 & 1.060 & 0.849 & 0.416 & 0.686 & 0.273 & 0.949\\
 & 10 & 1\,000 & 0.552 & 1.000 & 0.606 & 0.813 & 0.668 & 0.681 & 0.742 & 0.911 & 0.416 & 0.686 & 0.121 & 0.932\\
 & 20 & 198 & 0.543 & 1.000 & 0.636 & 0.735 & 0.758 & 0.747 & 0.830 & 0.853 & 0.255 & 0.440 & 0.276 & 0.957\\
 & 20 & 1\,000 & 0.385 & 1.000 & 0.425 & 0.571 & 0.494 & 0.486 & 0.542 & 0.907 & 0.255 & 0.440 & 0.123 & 0.963\\
 & 40 & 198 & 0.424 & 0.994 & 0.500 & 0.574 & 0.650 & 0.604 & 0.687 & 0.848 & 0.135 & 0.279 & 0.278 & 0.947\\
 & 40 & 1\,000 & 0.263 & 1.000 & 0.306 & 0.409 & 0.386 & 0.361 & 0.414 & 0.861 & 0.135 & 0.279 & 0.124 & 0.948\\
\addlinespace[2pt]
$z^2$ & 10 & 198 & 0.529 & 1.000 & 0.666 & 0.777 & 0.761 & 0.790 & 0.876 & 0.795 & 0.234 & 0.485 & 0.276 & 0.953\\
 & 10 & 1\,000 & 0.366 & 1.000 & 0.424 & 0.618 & 0.484 & 0.495 & 0.559 & 0.863 & 0.234 & 0.485 & 0.123 & 0.968\\
 & 20 & 198 & 0.401 & 0.992 & 0.500 & 0.583 & 0.612 & 0.597 & 0.682 & 0.802 & 0.115 & 0.282 & 0.278 & 0.945\\
 & 20 & 1\,000 & 0.243 & 1.000 & 0.285 & 0.414 & 0.352 & 0.343 & 0.398 & 0.853 & 0.115 & 0.282 & 0.124 & 0.948\\
 & 40 & 198 & 0.332 & 0.969 & 0.398 & 0.458 & 0.534 & 0.486 & 0.569 & 0.834 & 0.045 & 0.144 & 0.278 & 0.942\\
 & 40 & 1\,000 & 0.172 & 0.995 & 0.217 & 0.291 & 0.284 & 0.260 & 0.309 & 0.795 & 0.045 & 0.144 & 0.124 & 0.940\\
\addlinespace[2pt]
spikes & 10 & 198 & 0.443 & 0.998 & 0.575 & 0.590 & 0.579 & 0.624 & 0.673 & 0.770 & 0.166 & 0.278 & 0.261 & 0.950\\
 & 10 & 1\,000 & 0.289 & 1.000 & 0.345 & 0.432 & 0.378 & 0.399 & 0.433 & 0.837 & 0.166 & 0.278 & 0.116 & 0.963\\
 & 20 & 198 & 0.403 & 0.995 & 0.496 & 0.550 & 0.566 & 0.574 & 0.628 & 0.812 & 0.129 & 0.215 & 0.262 & 0.939\\
 & 20 & 1\,000 & 0.252 & 1.000 & 0.291 & 0.391 & 0.342 & 0.346 & 0.380 & 0.865 & 0.129 & 0.215 & 0.117 & 0.955\\
 & 40 & 198 & 0.365 & 0.997 & 0.422 & 0.476 & 0.540 & 0.519 & 0.572 & 0.864 & 0.093 & 0.163 & 0.263 & 0.957\\
 & 40 & 1\,000 & 0.216 & 1.000 & 0.256 & 0.320 & 0.310 & 0.300 & 0.333 & 0.841 & 0.093 & 0.163 & 0.117 & 0.958\\
\addlinespace[2pt]
atoms & 10 & 198 & 0.879 & 0.991 & 0.988 & 0.944 & 0.912 & 0.979 & 0.992 & 0.957 & 0.594 & 0.601 & 0.251 & 0.019\\
 & 10 & 1\,000 & 0.724 & 0.993 & 0.770 & 0.796 & 0.736 & 0.765 & 0.784 & 0.985 & 0.594 & 0.601 & 0.112 & 0.000\\
 & 20 & 198 & 0.862 & 0.990 & 0.937 & 0.945 & 0.926 & 0.965 & 0.980 & 0.928 & 0.590 & 0.599 & 0.253 & 0.014\\
 & 20 & 1\,000 & 0.714 & 0.995 & 0.745 & 0.800 & 0.736 & 0.753 & 0.772 & 0.971 & 0.590 & 0.599 & 0.113 & 0.000\\
 & 40 & 198 & 0.851 & 0.990 & 0.884 & 0.912 & 0.938 & 0.951 & 0.967 & 0.962 & 0.581 & 0.594 & 0.253 & 0.052\\
 & 40 & 1\,000 & 0.703 & 1.000 & 0.735 & 0.765 & 0.728 & 0.733 & 0.753 & 0.972 & 0.581 & 0.594 & 0.113 & 0.000\\
 \bottomrule\end{tabular}
\end{table}

\section{Piecewise polynomial functionals}\label{app:K}

\subsection{Setting and result}\label{app:K:set}

Let $f$ be piecewise polynomial on $[-1,1]$ with breakpoints $c_1,\dots,c_M\in(-1,1)$, $M\ge1$, and let $\Theta_f(G):=\int f\,dG$. The difference of the two polynomials that meet at $c_i$ can be expanded in powers of $z-c_i$. Hence there are a polynomial $q$ and coefficients $b_{i,a}$ with
\begin{equation}\label{eq:K:f}
 f(z)=q(z)+\sum_{i=1}^M\sum_{a\ge a_i}b_{i,a}(z-c_i)^a\sgn(z-c_i),\qquad b_{i,a_i}\ne0,
\end{equation}
where the sums are finite and \eqref{eq:K:f} holds for all $z$ that are not breakpoints. We call $a_i\ge0$ the order of the singularity at $c_i$: $a_i=0$ is a jump and $a_i=1$ a kink. Let $\beta_i\ge0$ with $a_i+\beta_i>0$, let $L\ge1$, and let $\mathcal G_f$ be the set of laws on $[-1,1]$ with
\begin{equation}\label{eq:K:margin}
 G([c_i-t,c_i+t])\le Lt^{\beta_i}\qquad\text{for all }0<t\le1\text{ and all }i .
\end{equation}
For $\beta_i=0$ there is no condition at $c_i$. Then $a_i\ge1$, and we let $f(c_i)$ be the limit of $f$ at $c_i$, so that \eqref{eq:K:f} also holds there. For $\beta_i>0$ there is no atom at $c_i$ and the value $f(c_i)$ is irrelevant. Put
\[
 \alpha_*:=\min_i(a_i+\beta_i)>0,\qquad \ell:=\min\{\log(eQ),n\},\qquad
 \risk^f_{Q,n}:=\max\bigl\{Q^{-1/2},\,(n\ell)^{-\alpha_*/2}\bigr\}.
\]
For the lower bound the class must not be degenerate. For $0\le L_0<L$ let $\mathcal G_f(L_0)$ be the set of laws $G$ with $G([c_i-t,c_i+t])\le L_0t^{\beta_i}$ for all $0<t<1$ and all $i$ with $\beta_i>0$.
\begin{equation}\label{eq:K:slack}
 \text{There is }L_0<L\text{ with }\mathcal G_f(L_0)\ne\emptyset .
\end{equation}

\begin{theorem}\label{thm:K}
Let $f$, $(\beta_i)$ and $L\ge1$ be as above.

(a) There is an estimator that depends only on $f$, $n$, $Q$ and the counts, and not on $(\beta_i)$ or $L$, with
\[
 \sup_{G\in\mathcal G_f}\E_G|\hat\Theta-\Theta_f(G)|\le C\,\risk^f_{Q,n}\qquad\text{for all }n,Q\ge1 .
\]

(b) Under \eqref{eq:K:slack}, for all $n,Q\ge1$,
\[
 \inf_{\hat\Theta}\sup_{G\in\mathcal G_f}\E_G|\hat\Theta-\Theta_f(G)|\ge c\,\risk^f_{Q,n} .
\]
The constants $C,c>0$ depend only on $f$, $(\beta_i)$ and $L$, and $c$ also on $L_0$.
\end{theorem}

\begin{remark}\label{rem:K:slack}
(i) If $M=1$, then \eqref{eq:K:slack} holds for every $L\ge1$ with $L_0=0$: take the point mass at the endpoint farther from $c_1$, whose distance from $c_1$ is at least $1$. (ii) For $M\ge2$ some condition is needed. For $c_{1,2}=\pm\frac12$ and $\beta_1=\beta_2=\beta$, \eqref{eq:K:margin} at $t=\frac12$ gives $1\le2^{1-\beta}L$, so $\mathcal G_f=\emptyset$ if $L<2^{\beta-1}$. If there is a point $z_0$ with $\min_{i:\beta_i>0}|z_0-c_i|^{\beta_i}>1/L$, then \eqref{eq:K:slack} holds. (iii) For $f=\sgn(\cdot-c)$ and $\beta_1=\beta>0$ the theorem gives the rate of Theorem~\ref{m:main} at every fixed threshold $\tau\in(0,1)$, for all $\beta>0$ and $L\ge1$. (iv) For $f=|z-c|$ without any condition on $G$ ($a_1=1$, $\beta_1=0$) the rate is $\max\{Q^{-1/2},(n\log(eQ))^{-1/2}\}$ for $\log(eQ)\le n$, and $\max\{Q^{-1/2},n^{-1}\}\asymp n^{-1}$ for $\log(eQ)\ge n$. In the ranges covered there, these are the orders known for estimating $G$ in Wasserstein distance \citep{tian2017,vinayak2019}.
\end{remark}

\subsection{Upper bound}\label{app:K:upper}

\begin{proof}[Proof of Theorem~\ref{thm:K}(a)]
The constants $C$ depend on $f$, $(\beta_i)$ and $L$ and may change from line to line.

\emph{Trivial cases.} Let $\mathsf a:=\max\{1,\text{the largest }a\text{ with some }b_{i,a}\ne0\}$, $n_0:=\max\{10,\deg q\}$ and $Q_0:=e^{8\mathsf a}$. If $n<n_0$ or $Q<Q_0$, use the estimator $0$. Its risk is at most $\|f\|_\infty$, which is at most $C\risk^f_{Q,n}$, because $\risk^f_{Q,n}\ge n^{-\alpha_*}$ and $\risk^f_{Q,n}\ge Q^{-1/2}$. If $Q>e^n$, use only the first $Q':=\lfloor e^n\rfloor$ questions. As $\log(eQ')\ge n$, the bound for $Q'$ is at most $C\max\{e^{-n/2},n^{-\alpha_*}\}\le Cn^{-\alpha_*}\le C\risk^f_{Q,n}$. So let $n\ge n_0$ and $Q_0\le Q\le e^n$.

\emph{Reduction to one term.} The number $\int q\,dG$ has an unbiased estimator that is an average of $Q$ i.i.d.\ bounded variables, namely averages of $\Us_k$ computed from all $n\ge\deg q$ answers. Its risk is at most $CQ^{-1/2}$. By \eqref{eq:K:f} and the triangle inequality it remains to estimate $\int g_a(z-c)\,dG$ with $g_a(x):=x^a\sgn x$ for $c=c_i$ and each $a$ with $a_i\le a\le\mathsf a$ and $b_{i,a}\neq0$. We show the bound $C\max\{Q^{-1/2},(n\log Q)^{-\alpha/2}\}$ with $\alpha:=a+\beta$, $\beta:=\beta_i$. Since $\alpha\ge\alpha_*$, $n\log Q\ge1$ and $\log(eQ)\le2\log Q$, this suffices. The windows for different terms never interact.

\emph{Estimator.} Keep the split, $n'$, $N$, $\delta=\sqrt{3\log Q/(2n)}$ and $K=\lceil\frac18\log Q\rceil$ of Section~\ref{app:S:est}, and let $P^*_K(x)=\sum_{k\le K}p_kx^k$ be the polynomial of Lemma~\ref{lem:allr}. As in the proof of Proposition~\ref{prop:tau} let $x:=z-c$, $\hat X^1:=\hat Z^1-c$, $\Win:=\{|\hat X^1|\le2\delta\}$ and $\Us_k:=e_k(\xi_1-c,\dots,\xi_N-c)/\binom Nk$. Then for $0\le k\le N$
\begin{equation}\label{eq:K:Us}
 \E[\Us_k\mid z]=x^k,\qquad\E[\Us_k^2\mid z]\le\Bigl(x^2+\frac{4k}N\Bigr)^k .
\end{equation}
Since $a\le\mathsf a\le\frac18\log Q$, $K+a\le\frac14\log Q+1\le\frac n4+1\le N$. Let
\[
 Y:=\sum_{k\le K}p_k(4\delta)^{-k}\Us_{k+a},\qquad T:=\ind_\Win Y+\ind_{\Win^c}\sgn(\hat X^1)\,\Us_a ,
\]
where $\Us_0=1$. Here $Y$ and $\Us_a$ use the second half only, $\E[Y\mid z]=x^aP^*_K(x/(4\delta))$ and $\E[\Us_a\mid z]=x^a$. The estimator is $Q^{-1}\sum_jT_j$. It does not depend on $\beta$ or $L$.

\emph{Second moment of $Y$.} Let $\rho^2:=(x^2+4(K+a)/N)/(16\delta^2)$ and $\bar\rho:=\max\{\rho,1\}$. By Minkowski's inequality, \eqref{eq:K:Us} and Lemma~\ref{lem:coef}, whose proof uses only that the polynomial is odd, of degree at most $K$ and bounded by $1$,
\[
 \sqrt{\E[Y^2\mid z]}\le\sum_k|p_k|(4\delta)^{-k}(4\delta\rho)^{k+a}\le(4\delta)^a\bar\rho^{\,a}\,\tfrac{1+\sqrt2}2\lambda(\bar\rho)^K .
\]
As $K+a\le\frac38\log Q$, $u:=4(K+a)/(16N\delta^2)\le\frac18$. Let $\gamma:=\frac18[2\log(1+\sqrt2)+\log\frac98]<0.2351$. If $|x|\le4\delta$, then $\bar\rho^2\le\frac98$ and
\begin{equation}\label{eq:K:in}
 \E[Y^2\mid z]\le C\delta^{2a}Q^\gamma .
\end{equation}
If $|x|>4\delta$ and $y:=x^2/(16\delta^2)>1$, then $\bar\rho^2\le\frac98y$, $\lambda(\bar\rho)\le(1+\sqrt2)\bar\rho$ and $y^{K+a}\le y^{(3/8)\log Q}$. With Lemma~\ref{lem:loc}(a), which holds with $x$ in place of $z$, and $\pi(z):=\P(\Win\mid z)$,
\begin{equation}\label{eq:K:off}
 \pi(z)\E[Y^2\mid z]\le CQ^\gamma\exp\bigl(\log Q\,[-1.35y+\tfrac38\log y]\bigr)\le CQ^{\gamma-1.35},
\end{equation}
because $\delta\le\sqrt{3/2}$ and the bracket decreases on $y\ge1$.

\emph{Bias.} The halves are independent given $z$, so
\[
 \E[T\mid z]-g_a(x)=\pi(z)\,x^a\bigl(P^*_K(\tfrac x{4\delta})-\sgn x\bigr)+x^a\,\E\bigl[(\sgn\hat X^1-\sgn x)\ind_{\Win^c}\mid z\bigr].
\]
If $x=0$, both sides vanish for $a\ge1$; for $a=0$ we have $\beta>0$ and $G(\{c\})=0$. For $x\ne0$ the last term is at most $CQ^{-1.35}$ by Lemma~\ref{lem:loc}(b). For $|x|>4\delta$ the first term is at most $(\pi\E[Y^2\mid z])^{1/2}+C\pi\le CQ^{-1/2}$ by \eqref{eq:K:off} and Lemma~\ref{lem:loc}(a). For $|x|\le4\delta$ let $h:=4\delta/K\le C(n\log Q)^{-1/2}$ and let $s$ be an integer with $2s-1>\alpha$. By Lemma~\ref{lem:allr} the first term is at most $C|x|^a(1+|x|/h)^{-(2s-1)}$. The set $\{|x|\le h\}$ has mass at most $Lh^\beta$ and the shell $\{2^jh<|x|\le2^{j+1}h\}$, $j\ge0$, at most $L2^{(j+1)\beta}h^\beta$; for $\beta=0$ this holds because $L\ge1$. The integral of the first term over the window is therefore at most
\[
 Ch^{\alpha}\Bigl(1+\sum_{j\ge0}2^{(j+1)\alpha-j(2s-1)}\Bigr)\le Ch^\alpha\le C(n\log Q)^{-\alpha/2}.
\]

\emph{Variance.} By \eqref{eq:K:Us} $\E[\Us_a^2\mid z]\le C$, so \eqref{eq:K:in}, \eqref{eq:K:off} and the mass bound $G(|x|\le4\delta)\le L(4\delta)^\beta$ give $\E T^2\le C+C\delta^{2a+\beta}Q^\gamma$. Hence the standard deviation of the average is at most $CQ^{-1/2}+CV$ with
\[
 V:=\Bigl(\frac{\log Q}n\Bigr)^{a/2+\beta/4}Q^{-1/2+\gamma/2}.
\]
Let $\eta:=\frac14-\frac\gamma2>0.13$. If $Q\ge n^\alpha$, then $n^{\beta/4}\le Q^{\beta/(4\alpha)}\le Q^{1/4}$ and
\[
 V(n\log Q)^{\alpha/2}=(\log Q)^{a+3\beta/4}\,n^{\beta/4}Q^{-1/2+\gamma/2}\le(\log Q)^{a+3\beta/4}Q^{-\eta}\le C .
\]
If $Q<n^\alpha$, then $n^{-(a/2+\beta/4)}<Q^{-(2a+\beta)/(4(a+\beta))}\le Q^{-1/4}$ and $V\le(\log Q)^{a/2+\beta/4}Q^{-1/2-\eta}\le CQ^{-1/2}$. In both cases $V\le C\max\{Q^{-1/2},(n\log Q)^{-\alpha/2}\}$.
\end{proof}

\subsection{A localized dual measure}\label{app:K:dual}

We write $\|\nu\|$ for the total variation of a signed measure, $\Pi_d$ for the polynomials of degree at most $d$, and $\|P\|_E:=\max_E|P|$. Bernstein's inequality states $|P'(z)|\le d(1-z^2)^{-1/2}\|P\|_{[-1,1]}$ for $P\in\Pi_d$ and $|z|<1$ \citep[Section~5.1]{borwein1995}. Let $i_*$ attain the minimum $\alpha_*$, and put $c:=c_{i_*}$, $a:=a_{i_*}$, $\beta:=\beta_{i_*}$, so $\alpha_*=a+\beta$. Let $\beta_{\max}:=\max_i\beta_i$ and let $\rho_*>0$ be a quarter of the smallest distance between two different points of $\{-1,1,c_1,\dots,c_M\}$. Finally, fix an integer $r\ge1$ with $2r\ge\max\{a,\beta_{\max}\}$.

\begin{lemma}\label{lem:K:dual}
There are $d_0\ge1$ and $\kappa_0,\kappa_1,C_0>0$, depending only on $f$ and $(\beta_i)$, such that for every $d\ge d_0$ there are a signed measure $\nu$ and a positive measure $\rho_0$ on $[-1,1]$ with $|\nu|\le\rho_0$ and

(i) $\int P\,d\nu=0$ for all $P\in\Pi_d$;\qquad (ii) $\int f\,d\nu\ge\kappa_0d^{-\alpha_*}$;

(iii) $\rho_0([-1,1])\le C_0$, and $\rho_0([c_i-t,c_i+t])\le C_0t^{\beta_i}$ for all $0<t\le1$ and all $i$; and $\rho_0$ vanishes on $\{|z-c_i|<\kappa_1/d\}$ for all $i$.
\end{lemma}
\begin{proof}
In this proof $C$ depends only on $f$ and $(\beta_i)$, and not on $d$ or on the number $\epsilon_0\in(0,1]$, which is chosen at the end. Let $\varepsilon:=\epsilon_0/d$, and let $d_0\ge r$ be so large that $\varepsilon\le\rho_*$ and $d_0\ge\deg p_0$ for the polynomial $p_0$ below.

\emph{Local form of $f$.} By \eqref{eq:K:f} there is a polynomial $p_0$ such that $F:=f-p_0$ satisfies, with $b:=b_{i_*,a}\ne0$,
\begin{equation}\label{eq:K:F}
 |F(c+x)-b\,x^a\sgn x|\le C|x|^{a+1}\ (0<|x|\le\rho_*),\qquad|F(z)|\le C|z-c|^a\ (z\in[-1,1]\setminus\{c_1,\dots,c_M\}).
\end{equation}
Indeed, near $c$ all terms with $i\ne i_*$ are polynomials; $p_0$ is $q$ plus these polynomials. The second bound follows from the first for $|z-c|\le\rho_*$ and from the boundedness of $F$ elsewhere. We may assume $b>0$, since otherwise $\nu$ is replaced by $-\nu$.

\emph{Derivatives.} Bernstein's inequality at the midpoint of an interval of half-length $\rho_*/j$, applied $j$ times to $P\in\Pi_{2d}$, gives
\begin{equation}\label{eq:K:bern}
 |P^{(j)}(z)|\le C_jd^j\|P\|_{[-1,1]}\qquad\text{for }|z-c_i|\le\rho_*,\ 1\le i\le M .
\end{equation}
Let $E:=\{z\in[-1,1]:|z-c_i|\ge\varepsilon/2\text{ for all }i\}$. If $|P|$ attains its maximum outside $E$, then the distance from that point to $E$ is at most $\varepsilon/2$, and \eqref{eq:K:bern} gives $\|P\|_{[-1,1]}\le\|P\|_E+\frac{C_1\epsilon_0}2\|P\|_{[-1,1]}$. For $\epsilon_0\le1/C_1$ we get $\|P\|_{[-1,1]}\le2\|P\|_E$.

\emph{A local functional.} The functions $1,x,\dots,x^a,x^a\sgn x$ are linearly independent on $\{\frac12\le|x|\le1\}$. Hence there is a signed measure $\mu_a$ with finite support in this set, depending only on $a$, with $\int x^j\,d\mu_a=0$ for $0\le j\le a$ and $\int x^a\sgn x\,d\mu_a=1$. Let $\Phi(P):=\int P(c+\varepsilon x)\,d\mu_a(x)$. Taylor's formula at $c$ and \eqref{eq:K:bern} with $j=a+1$ give, for $P\in\Pi_{2d}$,
\[
 |\Phi(P)|\le\|\mu_a\|\,\varepsilon^{a+1}\,C_{a+1}d^{a+1}\|P\|_{[-1,1]}\le C\epsilon_0^{a+1}\|P\|_E .
\]
By the Hahn--Banach and Riesz theorems there is a signed measure $\sigma$ on $E$ with $\|\sigma\|\le C\epsilon_0^{a+1}$ and $\int P\,d\sigma=\Phi(P)$ for all $P\in\Pi_{2d}$. Let $\mu_{a,\varepsilon}$ be the image of $\mu_a$ under $x\mapsto c+\varepsilon x$. It is supported on $E$, and $\mu_{a,\varepsilon}-\sigma$ annihilates $\Pi_{2d}$.

\emph{Localization.} Recall that $2r\ge\max\{a,\beta_{\max}\}$ and $d\ge d_0\ge r$. Let $q_d:=1+\lfloor d/r\rfloor$ and $J(u):=\bigl(\frac{\sin(q_du/2)}{q_d\sin(u/2)}\bigr)^{2r}$. This is a nonnegative even trigonometric polynomial of degree at most $d$ with $J(0)=1$ and $J(u)\le\min\{1,(\pi/(q_d|u|))^{2r}\}$ for $|u|\le\pi$. With $c=\cos\vartheta_0$, define
\[
 R(\cos\vartheta):=\frac{J(\vartheta-\vartheta_0)+J(\vartheta+\vartheta_0)}{1+J(2\vartheta_0)} .
\]
The numerator is even in $\vartheta$, so $R\in\Pi_d$. Moreover $R(c)=1$. For $\vartheta\in[0,\pi]$ the distances of $\vartheta\pm\vartheta_0$ from $2\pi\mathbb Z$ are at least $|\vartheta-\vartheta_0|\ge|z-c|$, where $z=\cos\vartheta$. As $q_d\ge d/r$,
\begin{equation}\label{eq:K:R}
 0\le R(z)\le C(1+d|z-c|)^{-2r},\qquad z\in[-1,1].
\end{equation}
Put
\[
 \nu:=\varepsilon^\beta R\,(\mu_{a,\varepsilon}-\sigma),\qquad\rho_0:=\varepsilon^\beta R\,(|\mu_{a,\varepsilon}|+|\sigma|).
\]
Then $|\nu|\le\rho_0$. For $P\in\Pi_d$ we have $PR\in\Pi_{2d}$, which gives (i).

\emph{(ii).} Since $d\ge\deg p_0$, (i) gives $\int f\,d\nu=\int F\,d\nu$. By \eqref{eq:K:R} and \eqref{eq:K:bern}, $|R(c+\varepsilon x)-1|\le C\epsilon_0$ for $|x|\le1$. With \eqref{eq:K:F},
\[
 \int FR\,d\mu_{a,\varepsilon}\ge b\varepsilon^a-C\varepsilon^a(\varepsilon+\epsilon_0).
\]
By \eqref{eq:K:F}, \eqref{eq:K:R} and $2r\ge a$, $|FR|\le Cd^{-a}=C\epsilon_0^{-a}\varepsilon^a$ on $E$, so $|\int FR\,d\sigma|\le C\epsilon_0^{a+1}\epsilon_0^{-a}\varepsilon^a=C\epsilon_0\varepsilon^a$. This step covers the singularities of $f$ at all other breakpoints. Now fix $\epsilon_0$ small and then $d_0$ large, so that the sum of the errors is at most $\frac b2\varepsilon^a$. Then $\int f\,d\nu\ge\frac b2\varepsilon^{a+\beta}=\frac b2\epsilon_0^{\alpha_*}d^{-\alpha_*}$.

\emph{(iii).} The measure $\rho_0$ lives on $E$, so the last claim holds with $\kappa_1:=\epsilon_0/2$, and the masses in question vanish for $t<\varepsilon/2$. The total mass is at most $C\varepsilon^\beta\le C$. Let $t\ge\varepsilon/2$. At $c$, $\rho_0([c-t,c+t])\le C\varepsilon^\beta\le C2^\beta t^\beta$. Let $c_i\ne c$. For $t\le\rho_*$ we have $|z-c|\ge\rho_*$ on $[c_i-t,c_i+t]$, so \eqref{eq:K:R} and $2r\ge\beta_i$ bound the mass by $Cd^{-2r}\le Cd^{-\beta_i}=C\epsilon_0^{-\beta_i}\varepsilon^{\beta_i}\le Ct^{\beta_i}$, where $\epsilon_0$ is now fixed. For $t>\rho_*$ the mass is at most $C\le C\rho_*^{-\beta_i}t^{\beta_i}$.
\end{proof}

\subsection{Lower bound}\label{app:K:lower}

The scheme is that of \citet[Sections~4 and~6.1, Appendices~E and~G]{anchor}. Two laws in the class differ by a signed measure that annihilates polynomials of a given degree, and the Hellinger distance of the counts is bounded through a reference mixture and the spectrum of the binomial channel. Lemma~\ref{lem:K:chan} is their Lemma~G.1 combined with their bound~(147), stated for signed measures instead of integrable densities. For $f=\sgn$ the bounds $Q^{-1/2}$ and $n^{-\beta}$ for all $\beta$, and the bound with the logarithm for $\beta\le1$, are theirs (Appendix~\ref{app:A}). Two parts are new. The localized dual measure of Lemma~\ref{lem:K:dual} satisfies the margin conditions at all breakpoints. The background law of Lemma~\ref{lem:K:count} gives every count a probability of at least a power of $1/n$, for all exponents.

\begin{lemma}\label{lem:K:count}
For $n\ge1$ let $t_n:=(2M(n+1))^{-1}$, and let $\rho_1$ have the density $t_n^{\beta_{\max}}$ on $\{z\in[-1,1]:|z-c_i|\ge t_n\text{ for all }i\}$ and $0$ elsewhere. Then $\rho_1([c_i-t,c_i+t])\le2t^{\beta_i}$ for all $0<t\le1$ and all $i$, and
\[
 \int b_{k,n}\bigl(\tfrac{1+z}2\bigr)\,d\rho_1(z)\ge\frac{t_n^{\beta_{\max}}}{n+1},\qquad0\le k\le n .
\]
\end{lemma}
\begin{proof}
The mass of $[c_i-t,c_i+t]$ is $0$ for $t<t_n$. For $t_n\le t\le1$ it is at most $2t\,t_n^{\beta_{\max}}\le2t_n^{\beta_i}\le2t^{\beta_i}$. Let $U\sim\mathrm{Beta}(k+1,n-k+1)$. Its density is $(n+1)b_{k,n}\le n+1$, so $\P(|2U-1-c_i|<t_n\text{ for some }i)\le M(n+1)t_n=\frac12$. The integral equals $\frac2{n+1}t_n^{\beta_{\max}}\P(|2U-1-c_i|\ge t_n\text{ for all }i)$.
\end{proof}

\begin{lemma}\label{lem:K:chan}
Let $d\ge0$, and let $\nu$ be a signed measure on $[-1,1]$ with $\int P\,d\nu=0$ for all $P\in\Pi_d$. Put $u(k):=\int b_{k,n}(\frac{1+z}2)\,d\nu(z)$. If $d\ge n$, then $u=0$. If $d<n$, then $\sum_ku(k)^2\le(n+1)\lambda_{d+1,n}\|\nu\|^2$.
\end{lemma}
\begin{proof}
The first claim holds because $b_{k,n}$ has degree $n$. For the second, \eqref{eq:parseval} is equivalent to the identity
$(n+1)\sum_kb_{k,n}(p)b_{k,n}(p')=\sum_{j\le n}\lambda_{j,n}L_j(p)L_j(p')$ between polynomials. Integrate it with respect to $\nu\otimes\nu$. The terms with $j\le d$ vanish, $\lambda_{j,n}$ decreases in $j$, and $|L_j|\le\sqrt{2j+1}$, so $(n+1)\sum_ku(k)^2\le\lambda_{d+1,n}\|\nu\|^2\sum_{j\le n}(2j+1)=(n+1)^2\lambda_{d+1,n}\|\nu\|^2$.
\end{proof}

No density of $\nu$ is needed here. The factors that are polynomial in $n$ are lost, and the exponentially small $\lambda_{d+1,n}$ absorbs them.

\begin{proof}[Proof of Theorem~\ref{thm:K}(b)]
As in Section~\ref{app:D:known}, two laws $G_\pm\in\mathcal G_f$ with count laws $P_\pm$ and $\sqrt Q\,h(P_+,P_-)\le\frac12$ show that the minimax risk is at least $\frac14|\Theta_f(G_+)-\Theta_f(G_-)|$. Let $G_0\in\mathcal G_f(L_0)$. At $t=1$ condition \eqref{eq:K:margin} holds for every law, because $L\ge1$. So only $0<t<1$ and $\beta_i>0$ have to be checked below.

\emph{The term $Q^{-1/2}$.} As $f$ is not constant off the breakpoints, there are $z_1,z_2$ in $[-1,1]\setminus\{c_1,\dots,c_M\}$ with $f(z_1)\ne f(z_2)$. For small $\omega\in(0,1]$, not depending on $n$ and $Q$, the laws
$G_\pm:=(1-\omega)G_0+\omega(\frac{1\pm v}2\delta_{z_1}+\frac{1\mp v}2\delta_{z_2})$ belong to $\mathcal G_f$ for all $v\in[0,1]$, since $z_1$ and $z_2$ have a positive distance from all $c_i$ and $L_0<L$. The squared Hellinger distance is jointly convex and does not increase under the channel, so $h^2(P_+,P_-)\le\omega(2-2\sqrt{1-v^2})\le2v^2$. With $v:=(8Q)^{-1/2}$ the risk is at least $\frac14\omega|f(z_1)-f(z_2)|(8Q)^{-1/2}$.

\emph{The other term.} If $Q\le n^{\alpha_*}$, then $(n\ell)^{-\alpha_*/2}\le n^{-\alpha_*/2}\le Q^{-1/2}$ and there is nothing left to prove. Let $Q>n^{\alpha_*}$. For $d\ge d_0$ take $\nu$ and $\rho_0$ from Lemma~\ref{lem:K:dual} and $\rho_1$ from Lemma~\ref{lem:K:count}. For a small $\kappa\in(0,1]$ let $m:=\kappa(\rho_0+\rho_1)([-1,1])$ and
\begin{equation}\label{eq:K:hyp}
 G_\pm:=(1-m)G_0+\kappa(\rho_0+\rho_1\pm\nu).
\end{equation}
Since $\nu([-1,1])=0$ and $|\nu|\le\rho_0$, these are probability measures if $m\le1$. For $0<t<1$,
\[
 G_\pm([c_i-t,c_i+t])\le L_0t^{\beta_i}+\kappa(2C_0+2)t^{\beta_i}\le Lt^{\beta_i}
\]
if $\kappa$ is small. Fix such a $\kappa$, depending only on $f$, $(\beta_i)$, $L$ and $L_0$. All margin conditions then hold at the same time, and $\Theta_f(G_+)-\Theta_f(G_-)=2\kappa\int f\,d\nu\ge2\kappa\kappa_0d^{-\alpha_*}$.

Write $P_\pm=\tilde q\pm\kappa u$ with $u$ as in Lemma~\ref{lem:K:chan}. Here $|\kappa u|\le\tilde q$, and $\tilde q\ge\kappa t_n^{\beta_{\max}}/(n+1)$ by Lemma~\ref{lem:K:count}. As $(\sqrt{x+y}-\sqrt{x-y})^2\le2y^2/x$ for $|y|\le x$, $x>0$, we have $h(P_+,P_-)=0$ if $d\ge n$, and for $d<n$
\[
 h^2(P_+,P_-)\le2\sum_k\frac{\kappa^2u(k)^2}{\tilde q(k)}\le\frac{2\kappa(n+1)}{t_n^{\beta_{\max}}}(n+1)\lambda_{d+1,n}\|\nu\|^2\le C_2(n+1)^{2+\beta_{\max}}\lambda_{d+1,n},
\]
where $C_2:=\max\{1,2C_0^2(2M)^{\beta_{\max}}\}$. Let
\[
 \Lambda:=\tfrac12\log\bigl(4C_2(n+1)^{2+\beta_{\max}}Q\bigr)>1,\qquad d:=\max\bigl\{d_0,\min\{n,\lceil\sqrt{8n\Lambda}\,\rceil\}\bigr\}.
\]
If $d<n$, then $d\ge\sqrt{8n\Lambda}$, and \eqref{eq:lam} gives $\lambda_{d+1,n}\le e^{-(d+1)^2/(4n)}\le e^{-2\Lambda}$. In all cases $\sqrt Q\,h(P_+,P_-)\le\frac12$. Finally, $n+1\le2n$ and $\log n\le\alpha_*^{-1}\log Q$ give $\Lambda\le C\log(eQ)$. Hence $d^2\le C\min\{n^2,n\log(eQ)\}=Cn\ell$, and the risk is at least $\frac12\kappa\kappa_0d^{-\alpha_*}\ge c(n\ell)^{-\alpha_*/2}$.
\end{proof}

The proof has no condition on $n$ or $Q$. If $d\ge n$, for instance when $\log(eQ)\ge n$, the two count laws coincide, and the bound is of order $n^{-\alpha_*}$. All $\beta_i\ge0$ are treated in the same way, and no weighted inverse theorem for polynomial approximation is needed.

\begin{remark}\label{rem:K:local}
Part (b) uses only two properties of $f$. It is bounded and Borel, and at one point $c\in(-1,1)$ it satisfies $f(c+x)=p_0(c+x)+b\,x^a\sgn x+O(|x|^{a+1})$ as $x\to0$ for some polynomial $p_0$ and some $b\ne0$. Here $\beta\ge0$ is the margin exponent at $c$, with $\beta=0$ if there is no condition, and $a+\beta>0$. Then \eqref{eq:K:F} holds and the lower bound follows with $(a,\beta)$ at this point. Part (a) uses the exact polynomial form of the pieces. For pieces that are not polynomials the plug-in value off the window has to be replaced by a bias-corrected one; we have not carried this out.
\end{remark}

\subsection{Deciding the sign of \texorpdfstring{$\Theta_f$}{Theta}}\label{app:K:dec}

Let $\Rdec_{Q,n}(f)$ be the minimax decision risk with $\Theta_f$ in place of $\theta$ and $\mathcal G_f$ in place of $\G$. It is at most the estimation risk, so Theorem~\ref{thm:K}(a) applies.

\begin{proposition}\label{prop:K:dec}
(a) If $\Theta_f$ does not take both signs on $\mathcal G_f$, then $\Rdec_{Q,n}(f)=0$ for all $n,Q$.

(b) If for some $L_0<L$ there are $G^+,G^-\in\mathcal G_f(L_0)$ with $\Theta_f(G^-)<0<\Theta_f(G^+)$, then $\Rdec_{Q,n}(f)\ge c\,\risk^f_{Q,n}$ for all $n,Q\ge1$, where $c>0$ depends only on $f$, $(\beta_i)$, $L$, $L_0$ and $\Theta_f(G^\pm)$.
\end{proposition}
\begin{proof}
(a) A constant guess has loss $0$ on the whole class. (b) The set $\mathcal G_f(L_0)$ is convex. So there is $G_0$ in it with $\Theta_f(G_0)=0$, and mixing one of $G^\pm$ with $G_0$ we may assume $\Theta_f(G^\pm)=\pm\zeta_0$, $\zeta_0>0$. Two laws in $\mathcal G_f$ with values $\pm\zeta$ and $\sqrt Q\,h(P_+,P_-)\le\frac12$ give $\Rdec_{Q,n}(f)\ge\frac14\zeta$, as in \eqref{eq:twopoint}.

For the term $Q^{-1/2}$ take $\frac{1\pm v}2G^++\frac{1\mp v}2G^-$ with $v=(8Q)^{-1/2}$. The values are $\pm v\zeta_0$ and $h^2\le2v^2$. For the other term let $\zeta:=\kappa\int f\,d(\rho_0+\rho_1)$, so $|\zeta|\le m\|f\|_\infty$. Let $G':=G^-$ if $\zeta\ge0$ and $G':=G^+$ otherwise, and $m':=|\zeta|/\zeta_0$. For small $\kappa$ we have $m+m'\le1$. Replace \eqref{eq:K:hyp} by
\[
 G_\pm:=(1-m-m')G_0+m'G'+\kappa(\rho_0+\rho_1\pm\nu).
\]
Now $\Theta_f(G_\pm)=\pm\kappa\int f\,d\nu$. The margin conditions, the lower bound on $\tilde q$ and the rest of the proof of Theorem~\ref{thm:K}(b) are unchanged.
\end{proof}

If \eqref{eq:K:slack} holds, the condition in (b) says that $\Theta_f$ takes both signs on $\mathcal G_f$, so (a) and (b) cover all cases. Indeed, let $G',G''\in\mathcal G_f$ with $\Theta_f(G')<0<\Theta_f(G'')$ and let $G_1\in\mathcal G_f(L_1)$ with $L_1<L$. For small $\omega>0$ the laws $(1-\omega)G'+\omega G_1$ and $(1-\omega)G''+\omega G_1$ have values of the same signs and belong to $\mathcal G_f(L_0)$ with $L_0:=(1-\omega)L+\omega L_1<L$. Without \eqref{eq:K:slack} we make no statement if neither (a) nor (b) applies.

For $f=\sgn$, $G^\pm=\delta_{\pm1}$ and $L_0=0$, part (b) is the lower bound of Theorem~\ref{thm:main} for all $\beta>0$ and $L\ge1$.

\begin{corollary}[thresholds]\label{cor:K:tau}
Let $\tau\in(0,1)$, $c:=2\tau-1$, $\beta>0$, $L\ge1$ and $D:=1-|c|=2\min\{\tau,1-\tau\}$. For the class $\mathcal G^\tau_{\beta,L}$ and the target $\theta_\tau$:

(a) the minimax estimation risk is of the order $\risk_{Q,n}$ for all $n,Q\ge1$, with constants depending on $(\beta,L,\tau)$;

(b) if $2LD^\beta\le1$, the minimax decision risk is $0$ for all $n,Q$; if $2LD^\beta>1$, it is of the order $\risk_{Q,n}$ for all $n,Q\ge1$, with constants depending on $(\beta,L,\tau)$.
\end{corollary}
\begin{proof}
(a) is Theorem~\ref{thm:K} with $f=\sgn(\cdot-c)$ and Remark~\ref{rem:K:slack}(i). For (b) let $c\ge0$; the case $c<0$ follows by reflection. Every $G$ in the class satisfies $G((c,1])\le G([c-D,c+D])\le LD^\beta$ and $G(\{c\})=0$, so $\theta_\tau(G)\le2LD^\beta-1$. If this is at most $0$, Proposition~\ref{prop:K:dec}(a) applies. Otherwise choose $L_0<L$ and $w\in(\frac12,1]$ with $w\le L_0D^\beta$. Then $w\delta_1+(1-w)\delta_{-1}$ and $\delta_{-1}$ belong to $\mathcal G_f(L_0)$, because $-1$ has distance $1+c\ge1$ from $c$, and $\theta_\tau$ is $2w-1>0$ at the first law and $-1$ at the second.
\end{proof}

For $L=\beta=1$ and $\tau$ outside $(\frac14,\frac34)$ the margin condition alone thus determines the sign of $\theta_\tau$, and the decision problem at $\tau$ is trivial.

\subsection{Confidence interval at other thresholds}\label{app:K:CI}

\begin{proposition}\label{prop:K:CI}
Let $0<\alpha<1$, $\tau\in(0,1)$, $c=2\tau-1$ and $\theta_\tau(G)=\int\sgn(z-c)\,dG$ with $\sgn0=0$. There is an interval $\mathcal C^\tau_\alpha\subseteq[-1,1]$, computable from $n$, $Q$, $\alpha$, $\tau$ and the counts, such that

(a) $\P_G(\theta_\tau(G)\in\mathcal C^\tau_\alpha)\ge1-\alpha$ for all $n,Q\ge1$ and every law $G$ on $[-1,1]$;

(b) $\sup_{G\in\mathcal G^\tau_{\beta,L}}\E_G|\mathcal C^\tau_\alpha|\le C(\beta,L,\alpha)\,\risk_{Q,n}$ for all $\beta>0$, $L\ge1$, $n,Q\ge1$, with $C$ not depending on $\tau$;

(c) if $\alpha<\frac12$, every interval with coverage at least $1-\alpha$ on $\mathcal G^\tau_{\beta,L}$ has a largest expected length of at least $c(\beta,L,\tau)(1-2\alpha)^2\risk_{Q,n}$ on this class.
\end{proposition}
\begin{proof}
We follow the proof of Theorem~\ref{thm:CI} with $x=z-c$, $\hat X^1$, $\Win$ and $\Us_k$ as in Section~\ref{app:K:upper}, and list every change.

\emph{Construction.} Let $n\ge10$ and $e^8\le Q\le e^n$. Let $U$ and $V$ be the unbiased estimates, built from the $\Us_k$, of $p:=P^*_K(x/(4\delta))$ and $1-p^2$, let $T^\pm:=\ind_\Win(U\pm V)+\ind_{\Win^c}\sgn(\hat X^1)$ and $T^0:=\ind\{|\hat X^1|\le6\delta\}$, and define $\phi^\pm$, $\phi^0$ and their averages as before. The relation $\phi^-(s)=-\phi^+(n-s)$ is lost for $c\ne0$; both functions are computed separately. Put
\[
 \varepsilon_Q:=34\,Q^{-1.119},\qquad\hat v:=1.3+155\,Q^{0.48}\Bigl(2\bar\phi^0+\frac{8\log(3/\alpha)}Q\Bigr),\qquad\hat t:=\sqrt{\frac{3\hat v}{\alpha Q}},
\]
and define $\mathcal C^\tau_\alpha$ from these as in Appendix~\ref{app:I}, with the same conventions for the other $n$ and $Q$.

\emph{Moments.} The proof of Proposition~\ref{prop:tau} gives $\E[U^2\mid z]\le9.21Q^{\gamma'}$ for $|x|\le4\delta$ and $\pi\E[U^2\mid z]\le18.42Q^{\gamma'-1.35}$ for $|x|>4\delta$, with $\gamma'<0.2304$. For $V$, of degree $2K\le N$, \eqref{eq:K:Us} replaces $u'$ in Lemma~\ref{lem:Vmoment} by $4\cdot2K/(16N\delta^2)\le\frac16$. With $\gamma_2':=\frac14[2\log(1+\sqrt2)+\log\frac76]<0.4793$ and $\frac{(1+\sqrt2)^6}4(\frac76)^2\le67.4$, the same proof gives $\E[V^2\mid z]\le67.4Q^{\gamma_2'}$ for $|x|\le4\delta$ and $\pi\E[V^2\mid z]\le134.8Q^{\gamma_2'-1.35}$ for $|x|>4\delta$. With $p_G:=G([c-4\delta,c+4\delta])$,
\[
 \E_G(T^\pm)^2\le1+153.3\,Q^{0.48}p_G+36.9\,Q^{\gamma'-1.35}+269.6\,Q^{\gamma_2'-1.35}\le1.3+153.3\,Q^{0.48}p_G .
\]
It matters here that $\gamma_2'<\frac12$.

\emph{One-sided bias.} Let $\mu(z):=\E[(\sgn\hat X^1-\sgn x)\ind_{\Win^c}\mid z]$. For $x\ne0$, $|\mu(z)|\le4Q^{-1.35}$ as before. For $x=0$ the law of $\hat X^1$ is in general not symmetric, and $\mu$ need not vanish. But $|\mu|\le\P(|\hat Z^1-c|>2\delta\mid z=c)\le2Q^{-1.35}$ by Hoeffding's inequality. Reflection does not map $T^+$ to $-T^-$ with the same $c$, so we treat both. In the window, \eqref{eq:sandwich} gives $p-(1-p^2)\le\sgn x\le p+(1-p^2)$. Off the window, $p+1-p^2-\sgn x\ge p-p^2$ and $p-1+p^2-\sgn x\le p+p^2$, and $|p|+p^2\le\frac12(1+3p^2)$. As $p^2\le\E[U^2\mid z]$, the deficit is in both cases at most $Q^{-1.35}+27.7Q^{\gamma'-1.35}+4Q^{-1.35}\le\varepsilon_Q$. So $\E[T^-\mid z]-\varepsilon_Q\le\sgn x\le\E[T^+\mid z]+\varepsilon_Q$ for all $z\in[-1,1]$.

\emph{Coverage and length.} The rest of the proof of (a) is unchanged, with $1.001\cdot153.3\le155$. In (b) all bounds use only the masses $G([c-t,c+t])\le Lt^\beta$ and Lemma~\ref{lem:allr}; the exponent $\eta_2$ becomes $\frac12(\frac12-0.48)=0.01$. The constants do not depend on $\tau$.

\emph{(c).} The proof of Theorem~\ref{thm:K}(b) gives, for all $n,Q$, laws $G_\pm\in\mathcal G^\tau_{\beta,L}$ with $\theta_\tau(G_\pm)=\bar\theta\pm\theta_0$, $\theta_0\ge c\,\risk_{Q,n}$ and $\sqrt Q\,h(P_+,P_-)\le\frac12$. The value $\bar\theta$ is not $0$ in general. The mixtures $G_{\pm s}$ of Theorem~\ref{thm:CI}(c) have the values $\bar\theta\pm s\theta_0$, the class is convex, and the interval contains both values with probability at least $1-2\alpha-s/\sqrt2$ under $G_s$. The rest is unchanged.
\end{proof}

\section{Further related work}\label{app:related}

\begin{table}[!htbp]
\caption{Minimax results for binomial counts with $n$ answers on each of $Q$ questions (trials and units in the general model). In the third row $N$ is the number of future attempts in $\mathrm{pass}@N$; $c$ and $\eta$ are positive constants. Rates are up to constants and ordered from few to many questions $Q$. Ranges are those of the cited papers.}\label{tab:related}
\centering\small\setlength{\tabcolsep}{5pt}
\begin{tabular}{llll}
\toprule
Work & Target & Assumption on $G$ & Result\\
\midrule
\citet{vinayak2019} & $G$ in $W_1$ & none & $(n\log Q)^{-1/2}$ if $c\log Q\le n\le Q^{2/9-\eta}$; $n^{-1}$ if $n<c\log Q$\\
\citet{leekennedy2026} & density at a point & $s$-H\"older density & $Q^{-s/(2s+1)}$; $(n[1+\log(Q/n^{s+1/2})])^{-s/2}$; $n^{-s}$\\
\citet{zwc2026} & $\E(1-p)^N$ & none & consistent if and only if $N=o(\min\{n^2,n\log Q\})$\\
\citet{anchor} & $\theta$ and $\sgn\theta$ & margin $\beta$ & $Q^{-1/2}$; $(n\log Q)^{-\beta/2}$ if $\beta\le1$; $n^{-\beta}$; gaps between the regimes\\
This paper & $\theta$ and $\sgn\theta$ & margin $\beta$ & $\max\{Q^{-1/2},h_{Q,n}^{\,\beta}\}$ for all $n$, $Q$, $\beta$\\
\bottomrule
\end{tabular}
\end{table}

\paragraph{Minimax results for binomial counts.} Table~\ref{tab:related} compares minimax results for binomial counts. \citet{leekennedy2026} find a similar three-regime picture for the density of $G$ at a point, when the density is $s$-H\"older. The logarithm in their intermediate rate starts to grow only at a power of $n$, $Q=n^{s+1/2}$. The spectral formula has the same feature, whereas for $\theta$ the full $\log(eQ)$ is available.

\paragraph{Distribution functions in deconvolution.} The share of questions above a threshold is one minus a value of the distribution function of $p$. \citet{dattner2011} derive minimax rates for a distribution function at a point when the observations have additive measurement errors, and \citet{dattner2013} treat smoother error distributions. There the number of observations is the only sample size, and the rates depend on the smoothness of the density and on the decay of the characteristic function of the error. Here the noise is binomial and has its own parameter $n$, and the margin condition takes the place of smoothness.

\paragraph{Additive functionals.} \citet{fukuchi2018} characterize the minimax risk of estimating $\sum_i\varphi(p_i)$ from a sample of a discrete distribution $(p_i)$ by the divergence speed of $\varphi$. \citet{collier2019} study $\sum_iF(\theta_i)$ for a sparse mean vector in Gaussian noise, where the rate depends on how well $F$ is approximated by polynomials. In both problems the individual parameters are fixed and unknown. In ours they are drawn from a mixing law, which adds the term $Q^{-1/2}$ and lets the margin exponent enter the rate.

\end{document}